\documentclass{amsart}
\usepackage{amssymb,amsmath,amsthm,mathtools}
\usepackage{enumitem}
\usepackage{hyperref}
\hypersetup{
	colorlinks=true,
	linkcolor=blue,
	citecolor=blue,
	urlcolor=blue
}
\usepackage{booktabs}
\usepackage[margin=1.15in]{geometry}
\newcommand{\Cs}{\mathcal C}
\newcommand{\R}{\mathbb{R}}
\newcommand{\PV}{\mathrm{PV}}
\newcommand{\F}{\mathcal{F}}
\newcommand{\bs}{\beta^*}
\newcommand{\gs}{\gamma^*}
\newcommand{\Lt}{L^{p-1}_{sp}(\R^N)}
\newcommand{\diam}{\mathrm{diam}}
\newcommand{\Tail}{\mathrm{Tail}}
\newcommand{\I}{\mathcal{I}}
\newcommand{\Nn}{\mathcal{N}}
\newcommand{\proj}{\mathrm{P}}

\theoremstyle{plain}
\newtheorem{teo}{Theorem}[section]
\newtheorem{prop}[teo]{Proposition}
\newtheorem{lema}[teo]{Lemma}
\newtheorem{cor}[teo]{Corollary}
\newtheorem{mainteo}{Theorem}

\theoremstyle{definition}

\theoremstyle{remark}
\newtheorem{remark}[teo]{Remark}
\newtheorem*{remark*}{Remark}
\numberwithin{equation}{section}

\begin{document}

\title[Large harmonic functions for the fractional \(p\)-Laplacian]{Large harmonic functions for the fractional \(p\)-Laplacian}

\author[L. M. Del Pezzo]{Leandro M. Del Pezzo}
\address{IESTA -- Departamento de M\'etodos Cuantitativos, Facultad de Ciencias Econ\'omicas y de Administraci\'on, Universidad de la Rep\'ublica, Av. Gonzalo Ram\'irez 1926, 11200 Montevideo, Uruguay}
\email{leandro.delpezzo@fcea.edu.uy}

\author[A. Quaas]{Alexander Quaas}
\address{Departamento de Matem\'atica, Universidad T\'ecnica Federico Santa Mar\'ia, Casilla V-110, Avda. Espa\~na 1680, Valpara\'iso, Chile}
\email{alexander.quaas@usm.cl}

\date{}

\begin{abstract}
	We study large harmonic functions for the fractional \(p\)-Laplacian in bounded \(C^2\) domains, that is, solutions of
	\[
		(-\Delta_p)^su=0\quad\text{in }\Omega,\qquad u=0\quad\text{in }\R^N\setminus\Omega,
	\]
	that blow up at \(\partial\Omega\). Their natural boundary scale is \(d^{\bs}\), where \(d(x)=\mathrm{dist}(x,\partial\Omega)\) and \(\bs=\bs(s,p)<0\) is the exponent for which \((x_N)_+^{\bs}\) is \((s,p)\)-harmonic in the half space. Every solution which is \(o(d^{\bs})\) at the boundary vanishes identically. For every strictly positive \(h\in C(\partial\Omega)\) we construct a unique solution with \(d^{-\bs}u\to h\) uniformly. For nonnegative \(h\) we construct a maximal solution, and for \(p>2/(2-s)\) a solution for every \(h\in C(\partial\Omega)\). We also show that \(\bs\) is smaller than, equal to or larger than \(-1/p\) according as \(sp<1\), \(sp=1\) or \(sp>1\), so that the solutions with \(\min|h|>0\) belong to \(L^p(\Omega)\) if and only if \(sp>1\). Under interior \(C^{1,\alpha}\) estimates we obtain sharp gradient asymptotics. The main tool is a one-dimensional folding lemma that replaces superposition in the construction of boundary barriers.
\end{abstract}

\maketitle

%=====================================================================
\section{Introduction}
	
	Harmonic functions of a nonlocal operator can vanish outside a domain and still blow up at its boundary. For the fractional Laplacian these \emph{large harmonic functions} behave like \(\mathrm{dist}(x,\partial\Omega)^{s-1}\), and they are parametrized by a singular boundary trace, see for instance \cite{aba,grubb}. Every approach we know relies on linearity, either through Green and Martin kernels or by adding barriers. When the operator is an \(\inf\sup\) of linear operators, the barriers are added at the level of these linear pieces. In this paper we study the same problem for the fractional \(p\)-Laplacian, \(p>1\),
	\begin{equation}\label{eq:op}
		(-\Delta_p)^su(x)\coloneqq2\,\PV\!\int_{\R^N}\frac{J_p(u(x)-u(y))}{|x-y|^{N+sp}}\,dy,\qquad J_p(t)\coloneqq|t|^{p-2}t,
	\end{equation}
	in a bounded \(C^2\) domain \(\Omega\subset\R^N\). Throughout the paper \(d(x)\coloneqq\mathrm{dist}(x,\partial\Omega)\). The operator \eqref{eq:op} is degenerate or singular where the gradient vanishes, and it is not of the form considered in \cite{DQTH}, an \(\inf\sup\) of uniformly elliptic linear \(2s\)-stable operators. In particular, no linear Green or Martin representation and no superposition principle are available for it. The nonlinearity also changes the blow-up rate. Instead of \(s-1\), the rate is given by the exponent \(\bs\) of the sharp fractional Hardy inequality in the half space, see \cite{BBZ}, and our main task is to show that this is still the right rate in \(\Omega\).
	
	\smallskip
	
	In the linear case \(p=2\), the operator \eqref{eq:op} is the fractional Laplacian \((-\Delta)^s\). It is well known that
	\begin{equation}\label{eq:largeLap}
		(-\Delta)^su=0\ \text{ in }\Omega,\qquad u=0\ \text{ in }\R^N\setminus\Omega,
	\end{equation}
	has nontrivial solutions, and that these solutions are necessarily unbounded near \(\partial\Omega\). 
	For the classical Laplacian nothing similar happens. These \emph{large \(s\)-harmonic functions} were studied independently by Abatangelo and by Grubb. In \cite{aba}, Abatangelo proved existence and uniqueness for the boundary condition \(\lim\mathbb M u=h\), where \(\mathbb M\sim d^{1-s}\) is defined through the Green function and the Martin kernel. In \cite{grubb,grubb1}, Grubb worked in smooth domains with \(\mu\)-transmission pseudodifferential operators, and obtained \(\lim d^{1-s}u=h\) together with sharp regularity. For the potential theoretic background and singular boundary problems we refer to \cite{Bbook,Bogdan,AGCV}, for large solutions of Keller--Osserman type to \cite{FQ12,CFQ,abaKO}, and for fractional Hamilton--Jacobi equations to \cite{DQTe}.
	
	\smallskip

	The second author, together with D\'avila and Topp, developed in \cite{DQTH} a viscosity approach for Bellman--Isaacs operators 
	\[
		\I u=\inf_i\sup_jL_{ij}u,
	\] 
	where each \(L_{ij}\) is a linear \(2s\)-stable operator. For every \(h\in C(\partial\Omega)\), they construct a unique solution with 
	\(\lim d^{1-s}u=h\), and they show that \(|Du|\) is comparable to \(d^{s-2}\) wherever \(h\neq0\). Their barriers start from \(d^{s-1}\). This function satisfies 
	\[
		L_{ij}d^\tau=d^{\tau-2s}(c_{ij}(\tau)+O(d^s))
	\] 
	with \(c_{ij}(s-1)=c_{ij}(s)=0\), see \cite{CFQ,DQTe,DQT}, and the construction combines the argument of \cite{CDLP} with a correction added by superposition. The operator \(\I\) is nonlinear, but each \(L_{ij}\) is linear and all of them share the exponent \(s-1\), and this is what makes superposition work. For other kernels the exponent changes, see \cite{FQ,Duke}.
	
	\medskip
	
	For the fractional \(p\)-Laplacian, comparison, regularity, Harnack inequalities, the Hopf lemma, Perron's method and viscosity solutions are treated, for example, in \cite{LL,DKP14,DKP16,Ian,DPQ,KKP,KKL,BM}. Higher regularity is studied in \cite{BLS,BDLMS,BT,GJS}, and fundamental solutions in \(\R^N\) and in cones in \cite{DPQfund,NPQ,BQcone}. By \cite{IMS} the function \((x_N)_+^s\) is \((s,p)\)-harmonic in the half space, and solutions of \((-\Delta_p)^su=f\) with bounded \(f\) that vanish outside \(\Omega\) behave like \(d^s\), as in the linear case \cite{RS,IMS20,IM24}.
	
	\smallskip

	In this article the question is whether large \((s,p)\)-harmonic functions exist and how they blow up. We do not know of previous work on this question 
	for nonlocal operators that are not built from linear ones. In \cite{DPQfund}, we found the exponents \(\beta\) for which \(|x|^\beta\) is 
	\((s,p)\)-harmonic in \(\R^N\setminus\{0\}\). Cones are treated in \cite{BQcone}. There one solution vanishes at the vertex and the other is singular 
	there, and both vanish like \(d^s\) on the lateral boundary. The profile \((x_N)_+^{\bs}\) blows up on the whole boundary, so it is of a different 
	nature. Power profiles of this kind appear in connection with Hardy type inequalities, see \cite{FS,BBZ}. For the radial powers \(|x|^{-\gamma}\) in \(\R^N\), the corresponding function, called the homogeneity function, is studied in \cite{BMu}, where it is used to obtain optimal decay exponents for critical Hardy--Sobolev equations.
	
	We face two difficulties. The first is the lack of superposition: the sum of two supersolutions is in general not a supersolution. The second is that 
	for \(p=2\) the exponent \(s-1\) comes from the symmetry \(\tau\mapsto2s-1-\tau\) of the problem on the half line, which pairs it with the 
	exponent \(s\). For \(p\neq2\) this symmetry is lost, and in general the rate is not \(d^{s-1}\).
	
	We show that large \((s,p)\)-harmonic functions exist, that they blow up like \(d^{\bs}\), and that, at least for strictly positive or strictly negative data, they are
	parametrized by a singular trace \(h=\lim d^{-\bs}u\). The main replacement for linearity is a one-dimensional lemma, Lemma \ref{lem:fold}, which
	provides the sign information needed to build barriers from perturbations of \(t^{\bs}\) by lower order powers.

	The word \emph{folding} refers to two different steps in this paper, and only the second one is new. The first is the \emph{folding identity}, Lemma \ref{lem:foldid}. The inversion \(r\mapsto1/r\) maps \((1,\infty)\) onto \((0,1)\) and pairs the points \(q\) and \(1/q\), which are symmetric with respect to \(1\) to first order. This turns the principal value into an absolutely convergent integral over \((0,1)\). The device is classical, see \cite{FS,BBZ,FV}, and we used it in \cite{DPQfund} for the radial powers \(|x|^\beta\) in \(\R^N\setminus\{0\}\). There the folded integrand contains the factor \(\rho^{N-1}-\rho^{sp-1-\beta(p-1)}\), and the two zeros \(\beta=0\) and \(\beta=\frac{sp-N}{p-1}\) can be read off directly. In the half line the function vanishes on \((-\infty,0)\), and this region produces the extra term \(\frac1{sp}\) in \eqref{eq:Cfold}. The folded integrand still factorizes as \(J_p(1-q^\tau)(1-q^{\gamma(\tau)})\), which gives the sign of \(\Cs\) on most of \(I_{s,p}\) and, through an explicit primitive, the comparison of \(\bs\) with \(-\frac1p\) in Theorem \ref{thm:A}. For integer \(p\) the folded formula is a finite sum of Beta functions, see Remark \ref{rem:gamma}. However, because of the term \(\frac1{sp}\), the zero \(\bs\) is not explicit in general.

	The second step is the \emph{folding lemma}, Lemma \ref{lem:fold}, and this is the main new tool. We apply the folding identity to perturbations \(t^{\bs}+\sum_i\varepsilon_it^{b_i}\) with \(b_i\in(\bs,0]\), and subtract the harmonic part using \(\Cs(\bs)=0\). The increment of the perturbation seen from the inner point \(q\) and the one seen from the outer point \(1/q\) are then compared by the factorization \eqref{eq:keyineq}, which says that the first one is larger. Since \(\gs>0\), this gives a pointwise sign in \(q\), for perturbations of arbitrary size. What is new is therefore neither the exponent, which comes from \cite{BBZ}, nor the change of variables \(t\mapsto1/t\), but this factorization.
	
\subsection*{The boundary exponent}

	For \(\tau\in\R\) let \(\Cs(\tau)\in[-\infty,\infty)\) be the value of \((-\Delta_p)^s(x_N)_+^\tau\) at the point \(e_N\), whenever the principal value converges or diverges to \(-\infty\), see \eqref{eq:defC} for the precise definition. Since \((x_N)_+^\tau\) depends only on \(x_N\) and is homogeneous of degree \(\tau\), a scaling argument gives
	\[
		(-\Delta_p)^s(x_N)_+^\tau=\Cs(\tau)\,(x_N)_+^{\tau(p-1)-sp}\qquad\text{in }\{x_N>0\},
	\]
	whenever \(\Cs(\tau)\) is finite. By Theorem \ref{thm:A} this happens exactly when \(\tau\in I_{s,p}\coloneqq(-\tfrac1{p-1},\tfrac{sp}{p-1})\). An explicit formula for \(\Cs\) is given in \eqref{eq:Cfold}.

	\subsection*{Main results}

	We first collect the properties of \(\Cs\) and \(\bs\) that will be used throughout the paper.

	\medskip

	\begin{mainteo}\label{thm:A}
		Let \(s\in(0,1)\) and \(p>1\). Then the following holds.
		\begin{enumerate}[label=\textup{(\arabic*)}]
			\item \(\Cs(\tau)\) is finite if and only if \(\tau\in I_{s,p}\). It is continuous there and tends to \(-\infty\) at both endpoints.
			\item There is a unique \(\bs=\bs(s,p)\in\left(-\tfrac1{p-1},\ \min\left\{0,\tfrac{sp-1}{p-1}\right\}\right)\) such that 
			\(\Cs(\bs)=0.\)
			Moreover \(\Cs<0\) on \((-\tfrac1{p-1},\bs)\cup(s,\tfrac{sp}{p-1})\) and \(\Cs>0\) on \((\bs,s)\). In particular, \(\bs\) and \(s\) are the only exponents \(\tau\) for which \((x_N)_+^\tau\) is \((s,p)\)-harmonic in the half space.
			\item \(\bs(s,2)=s-1\). Moreover,
			\[
				\bs< -\frac1p \quad\text{if }sp<1,\qquad
				\bs=-\frac1p \quad\text{if }sp=1,\qquad
				\bs> -\frac1p \quad\text{if }sp>1.
			\]
		\end{enumerate}
	\end{mainteo}

	In \cite{BBZ}, Bianchi, Brasco and Zagati studied the function \(\Cs\) in connection with the sharp fractional Hardy inequality, see also \cite{FS}. They consider the powers \(t^\tau\) on the half line, in our notation. They proved the integral formula \eqref{eq:Cfold}, the monotonicity of \(\Cs\) on each side of \(\frac{sp-1}{p}\), which is the exponent of the optimal Hardy supersolution, and the existence and uniqueness of a zero \(\bs<\frac{sp-1}{p}\), together with the explicit values \(\bs=s-1\) for \(p=2\) and \(\bs=-\frac1p\) for \(sp=1\), see \cite[Propositions 4.3, 4.4 and Remark 4.5]{BBZ}. In their work the power \(t^{\bs}\) appears as the endpoint of the range of Hardy supersolutions. Here \(\bs\) will instead determine the boundary blow-up rate of large harmonic functions. Parts (1) and (2) of Theorem \ref{thm:A} are therefore essentially contained in \cite{BBZ}. The new information is the bound \(\bs<\min\{0,\frac{sp-1}{p-1}\}\), which never exceeds \(\frac{sp-1}p\) and improves it when \(sp\neq1\), and the strict inequalities in part (3). We include short proofs to keep the paper self-contained.

	\smallskip

	Part (3) has a simple meaning. Since \(d^{\tau}\) belongs to \(L^p\) near \(\partial\Omega\) exactly when \(\tau>-\frac1p\), a large solution comparable to \(d^{\bs}\) near \(\partial\Omega\), as the solutions of Theorem \ref{thm:B} below, belongs to \(L^p(\Omega)\) if and only if \(sp>1\). Such solutions never belong to \(W^{s,p}(\R^N)\), see Section \ref{sec:comp}. Theorem \ref{thm:A} also gives
		\begin{equation}\label{eq:gammastar}
		\gs\coloneqq sp-1-\bs(p-1)>0,
		\end{equation}
	and this inequality will be used repeatedly. 
	
	\smallskip

	Solutions are understood in the weak sense, see Section \ref{sec:prelim}. Our main result is the following.

	\begin{mainteo}\label{thm:B}
		Let \(h\in C(\partial\Omega)\) with
		\(
			\min\limits_{\partial\Omega}h>0.
		\)
		Then there exists a unique weak solution
		\[
		u\in W^{s,p}_{loc}(\Omega)\cap C(\Omega)\cap\Lt
		\]
		of
		\begin{equation}\label{eq:mainproblem}
			\begin{cases}
				(-\Delta_p)^su=0 & \text{in }\Omega,\\
				u=0 & \text{in }\R^N\setminus\Omega,\\
				\displaystyle\lim_{x\to x_0}d(x)^{-\bs}u(x)=h(x_0)
				& \text{for all }x_0\in\partial\Omega.
			\end{cases}
		\end{equation}
		The boundary limit is uniform and \(u>0\) in \(\Omega\).
		
		If \(h\equiv\lambda>0\), then \(u=\lambda u_1\), where \(u_1\) is the solution with \(h\equiv1\), and there exists \(\delta_0=\delta_0(s,p)>0\) such that, for every \(\delta\in(0,\delta_0)\),
		\[
			\left|d^{-\bs}u_1-1\right|\le C d^\delta
			\qquad\text{near }\partial\Omega.
		\]
	\end{mainteo}
	
	The value of \(\delta_0\) is given in \eqref{eq:delta0}. We do not claim that it is sharp. The condition \(u\in\Lt\) is automatic when \(|u|\le Cd^{\bs}\), by Lemma \ref{lem:tail}. By oddness, Theorem \ref{thm:B} also gives the corresponding result for strictly negative data.

	\smallskip

	When the datum has no strict sign, our comparison argument breaks down. We still obtain existence, but we do not claim uniqueness.

	\begin{mainteo}\label{thm:exist}
		Let \(h\in C(\partial\Omega)\).

		If \(h\ge0\), then \eqref{eq:mainproblem} has a weak solution \(u\in W^{s,p}_{loc}(\Omega)\cap C(\Omega)\cap\Lt\) which is maximal among all weak solutions in \(W^{s,p}_{loc}(\Omega)\cap\Lt\) with the same datum. That is, every such weak solution \(w\) of \eqref{eq:mainproblem} satisfies \(0\le w\le u\) in \(\Omega\). If \(h\not\equiv0\), then \(u>0\) in \(\Omega\).

		If \(p>\tfrac2{2-s}\), then \eqref{eq:mainproblem} has a weak solution \(u\in W^{s,p}_{loc}(\Omega)\cap C(\Omega)\cap\Lt\) for every \(h\in C(\partial\Omega)\), including sign-changing data.

		In both cases the boundary limit in \eqref{eq:mainproblem} is uniform. Uniqueness is not asserted in either case.
	\end{mainteo}

	When \(h\ge0\) vanishes somewhere, the approximation by the data \(h+\frac1n\) selects the maximal solution, and whether it is the only solution is an open question, see Section \ref{sec:final}. Notice also that \(p>\tfrac{2}{2-s}\) holds, in particular, for every \(p\ge2\).

	\medskip

	\begin{remark*}
		For \(p=2\), uniqueness holds for every \(h\in C(\partial\Omega)\), by linearity, since the difference of two solutions with the same datum is \(s\)-harmonic and \(o(d^{s-1})\), and hence vanishes by Theorem \ref{thm:rigidity}. For \(p\neq2\), our uniqueness argument compares \(u\) with \(\lambda v\), which requires \(h\) to have a strict sign. The restriction \(p>\frac2{2-s}\) in Theorem \ref{thm:exist} comes from a critical point of the profile used in the construction of barriers, see the last subsection of Section \ref{sec:exist}. It is a limitation of our method, and we do not claim that existence fails for \(p\le\frac2{2-s}\).
	\end{remark*}

	\smallskip

	The next theorem shows that \(d^{\bs}\) is the critical boundary scale. A harmonic function that vanishes outside \(\Omega\) and is \(o(d^{\bs})\) at \(\partial\Omega\) is identically zero, so the rate \(d^{\bs}\) is not an artifact of our barriers. This is a Phragm\'en--Lindel\"of type principle.

	\begin{mainteo}\label{thm:rigidity}
		Let \(u\in W^{s,p}_{loc}(\Omega)\cap\Lt\) be a weak subsolution of \((-\Delta_p)^su=0\) in \(\Omega\) such that \(u\le0\) in \(\R^N\setminus\Omega\) and
		\[
			\limsup_{d(x)\to0}d(x)^{-\bs}u(x)\le0.
		\]
		Then \(u\le0\) in \(\Omega\). In particular, every \((s,p)\)-harmonic function in \(\Omega\) that vanishes outside \(\Omega\) and satisfies \(u=o(d^{\bs})\) at \(\partial\Omega\) is identically zero. This applies to every bounded solution.
	\end{mainteo}

	Finally we study the behaviour of the gradient. Here we need interior \(C^{1,\alpha}\) estimates, in the following form:
	\begin{itemize}
		\item[(H)]\phantomsection\label{ass:H} there are \(\alpha\in(0,1)\) and \(C_H>0\) such that every weak solution \(v\in L^\infty(B_2)\cap\Lt\) of
		\[
			(-\Delta_p)^sv=0\qquad\text{in }B_2
		\]
		satisfies
		\[
			\|v\|_{C^{1,\alpha}(B_1)}\le C_H\left(\|v\|_{L^\infty(B_2)}+\Tail(v;0,2)\right).
		\]
	\end{itemize}
	
	By the recent work of Giovagnoli, Jesus and Silvestre \cite{GJS}, (\hyperref[ass:H]{H}) holds for \(2\le p<\frac2{1-s}\), which includes \(p=2\). In \cite[Theorem 1.1]{GJS} the estimate is stated with the tail \(\left(\int_{\R^N\setminus B_2}|v(y)|^{p-1}|y|^{-N-sp}\,dy\right)^{1/(p-1)}\), without the factor \(R^{sp}\) of our definition. For \(R=2\) the two tails differ by the factor \(2^{sp/(p-1)}\), so the estimate has exactly the form (\hyperref[ass:H]{H}).
	
	\smallskip

	We denote by \(\proj(x)\) the projection of \(x\) onto \(\partial\Omega\), which is well defined near \(\partial\Omega\), and by \(\nu\) the inner unit normal. 
	
	\begin{mainteo}\label{thm:gradient}
		Assume (\hyperref[ass:H]{H}). Let \(u\) be a weak solution of
		\[
			(-\Delta_p)^su=0\quad\text{in }\Omega,\qquad u=0\quad\text{in }\R^N\setminus\Omega,
		\]
		such that
		\[
			d^{-\bs}u-h\circ\proj\to0\qquad\text{at }\partial\Omega
		\]
		for some \(h\in C(\partial\Omega)\). Then \(u\in C^1(\Omega)\), \(|\nabla u|\le C d^{\bs-1}\) near \(\partial\Omega\), and
		\[
			\lim_{d(x)\to0}\left|d(x)^{1-\bs}\,\nabla u(x)-\bs\,h(\proj(x))\,\nu(\proj(x))\right|=0 .
		\]
		In particular, if \(h(x_0)\neq0\), there are \(r,c>0\) such that \(c\,d^{\bs-1}\le|\nabla u|\le C\,d^{\bs-1}\) in \(\Omega\cap B_r(x_0)\), and if \(\min|h|>0\) the same holds in \(\Omega_r\).
	\end{mainteo}

	In Theorem \ref{thm:gradient} the function \(h\) may change sign or vanish. The proof is local and uses only \(|u|\le Cd^{\bs}\), the interior estimates and the boundary trace, which identifies the blow-up limit as \(h(x_0)(x_N)_+^{\bs}\).

	For \(p=2\), Theorems \ref{thm:B} and \ref{thm:gradient} recover, for positive data, the case of the fractional Laplacian in \cite[Theorems 1.1 and 1.2]{DQTH}. Theorem \ref{thm:gradient} also gives the convergence of \(d^{2-s}\nabla u\) to \((s-1)h\nu\), which for smooth domains and data is contained in the expansion \(u=d^{s-1}(\gamma_0+O(d))\) of Grubb \cite{grubb}.

\subsection*{About the proofs}

	The proof has three main ingredients. The first is the one-dimensional folding lemma, Lemma \ref{lem:fold}. After the inversion \(t\mapsto1/t\), the identity \(\Cs(\bs)=0\) turns the operator of
	\[
		\Psi(t)=t_+^{\bs}+\sum_i\varepsilon_i t_+^{b_i},
	\]
	with \(b_i\in(\bs,0]\), into an integral whose sign is pointwise. This gives super- and subsolutions for coefficients of arbitrary size and replaces the superposition principle used in the linear theory.

	The second ingredient is a uniform transfer from the half line to the distance function. Propositions \ref{prop:dist} and \ref{prop:product} show that the operator of \(\Psi(d)\), and of its products with slowly varying coefficients, is given by the corresponding one-dimensional operator up to a lower-order error. The estimates are uniform in the coefficients, which is essential in the barrier construction.

	Finally, the barriers are combined with a comparison principle adapted to large solutions. Since the solutions do not have finite global energy, comparison is applied on compact subsets after multiplying one of the functions by \(\lambda>1\). The strict inequality between the boundary traces then forces the correct ordering near \(\partial\Omega\). This yields existence, uniqueness for data of strict sign, and the rigidity theorem. The sign-changing construction uses a profile with a critical point and therefore requires
	\(
		p>\tfrac2{2-s}.
	\)
	The gradient asymptotics follow by rescaling and interior \(C^{1,\alpha}\) compactness.

	\subsection*{Organization of the paper}

	In Section \ref{sec:prelim} we introduce the notation and recall the facts that we use about \((-\Delta_p)^s\). Section \ref{sec:1d} is devoted to the half line: we compute \(\Cs(\tau)\), prove Theorem \ref{thm:A} and prove the folding lemma. In Section \ref{sec:dist} we obtain the expansions near the boundary, and in Section \ref{sec:barriers} we construct barriers with the exact rate \(d^{\bs}\). Section \ref{sec:comp} contains the comparison principle for large solutions and the proof of Theorem \ref{thm:rigidity}. Theorem \ref{thm:B} is proved in Section \ref{sec:exist}, first for constant data and then for general positive data. In the same section we prove Theorem \ref{thm:exist}, that is, we construct maximal solutions for nonnegative data and we treat data that change sign. Theorem \ref{thm:gradient} is proved in Section \ref{sec:grad}, and Section \ref{sec:final} contains some remarks and open problems.

%=====================================================================
\section{Preliminaries}\label{sec:prelim}

\subsection{Notation}
	Throughout, \(s\in(0,1)\) and \(p>1\). We use the following elementary facts about \(J_p\):
	\begin{equation}\label{eq:Jp}
		|J_p(a)-J_p(b)|\le
		\begin{cases}
			(p-1)|a-b|(|a|+|b|)^{p-2} & p\ge2,\\
			2^{2-p}|a-b|^{p-1} & 1<p<2.
		\end{cases}
	\end{equation}

	The domain \(\Omega\subset\R^N\) is bounded with \(C^2\) boundary, and \(\Omega_\delta\coloneqq\{x\in\Omega:d(x)<\delta\}\). We fix 
	\(\delta_\Omega\in(0,1]\) such that \(d\in C^2(\overline{\Omega_{3\delta_\Omega}})\) and every \(x\in\Omega_{3\delta_\Omega}\) has a unique nearest 
	point \(\proj(x)\in\partial\Omega.\) Then \(\proj\in C^1(\Omega_{3\delta_\Omega})\) and \(\nabla d(x)=\nu(\proj(x)),\)
	see \cite[Lemma 14.16]{GT}. For \(\tau\in\R\) we write \(d_+^\tau\coloneqq d^\tau\) in \(\Omega\) and \(d_+^\tau=0\) in \(\R^N\setminus\Omega\).
	
	\smallskip
	
	We use the following geometric fact from \cite[Lemma 3.1]{CFQ}, also used in \cite{DQTH}. After a rigid motion taking \(x_0\in\partial\Omega\) to the 
	origin with inner normal \(e_N\), there are \(\ell_\Omega>0\) and \(C_\Omega>0\), depending only on \(\Omega\), such that, with 
	\(Q_\ell=B'_\ell\times(-\ell,\ell)\),
	\begin{equation}\label{eq:CFQ}
		\Omega\cap Q_\ell=\{y\in Q_\ell:y_N>\psi(y')\},\qquad |\psi(y')|\le C_\Omega|y'|^2,
	\end{equation}
	\[
		(y_N-\psi(y'))(1-C_\Omega|y'|^2)\le d(y)\le y_N-\psi(y'),\qquad y\in\Omega\cap Q_\ell,
	\]
	for all \(\ell\le\ell_\Omega\).

	\smallskip

	The tail space is
	\[
		\Lt=\left\{u:\R^N\to\R\ \text{measurable}:\ \int_{\R^N}\frac{|u(y)|^{p-1}}{(1+|y|)^{N+sp}}\,dy<\infty\right\},
	\]
	and for a ball \(B_R(x_0)\) we set
	\[
		\Tail(u;x_0,R)\coloneqq\left(R^{sp}\int_{\R^N\setminus B_R(x_0)}\frac{|u(y)|^{p-1}}{|y-x_0|^{N+sp}}\,dy\right)^{\frac1{p-1}} .
	\]

\subsection{Notions of solution}
	Let \(D\subset\R^N\) be open. A function \(u\in W^{s,p}_{loc}(D)\cap\Lt\) is a \emph{weak supersolution} of 
	\begin{equation}
		 \label{eq:harm}
			(-\Delta_p)^su=0\text{ in }D
	\end{equation} 
	if
	\[
		\iint_{\R^{2N}}\frac{J_p(u(x)-u(y))(\varphi(x)-\varphi(y))}{|x-y|^{N+sp}}\,dx\,dy\ \ge0
	\]
	for every nonnegative \(\varphi\in C_c^\infty(D)\). Weak subsolutions are defined with the reverse inequality, and a \emph{weak solution} is both. Viscosity solutions in the sense of \cite{KKL} will be used only through (\hyperref[F2]{F2}) below.

	We shall use the following facts.

	\smallskip
	
	\noindent(F1) \emph{Comparison principle.}\label{F1} 
	We refer to \cite{LL,IMS,KKP}, and to \cite[Section 2, (K2)]{BQcone} for a proof under exactly the assumptions below, with semicontinuous functions and 
	tails in \(\Lt\). Let \(D\subset\subset D'\) be bounded open sets, and \(u,v\in W^{s,p}(D')\cap\Lt\) 
	be, respectively, a weak sub- and supersolution of \eqref{eq:harm}, 
	with \(u\le v\) a.e. in \(\R^N\setminus D\). Then \(u\le v\) a.e. in \(D\).
	
	\smallskip
	
	\noindent(F2) \emph{From viscosity to weak solutions.}\label{F2} 
	We refer to \cite{KKL,KKP,BM}. Let \(v\in\Lt\cap L^\infty_{loc}(D)\) be lower semicontinuous. 
	Assume \(v\) is a viscosity supersolution of \eqref{eq:harm} in the sense of \cite{KKL}. For \(p\le\frac2{2-s}\) this involves a restricted class of test 
	functions at critical points. Then \(v\) is \((s,p)\)-superharmonic in \(D\), see \cite[Theorem 1.1]{KKL}. If in addition \(v\in W^{s,p}_{loc}(D)\), 
	then \(v\) is a weak supersolution of \eqref{eq:harm}, see \cite[Theorem 1.2]{KKL}. The analogous statements hold for subsolutions.

	In practice we verify the viscosity inequality pointwise. Suppose that, at a point \(x\), the principal value \eqref{eq:op} of \(v\) converges and 
	\((-\Delta_p)^sv(x)\ge0\), and that \(v\) is \(C^2\) near \(x\). If \(\varphi\) touches \(v\) from below at \(x\) in \(B_r(x)\), then 
	\(\varphi(x)-\varphi(y)\ge v(x)-v(y)\) in \(B_r(x)\). Monotonicity of \(J_p\), after cancelling the common first-order term in the principal value, 
	gives 
	\[
		(-\Delta_p)^s\varphi_r(x)\ge(-\Delta_p)^sv(x)\ge0,
	\] where \(\varphi_r=\varphi\) in \(B_r(x)\) and \(\varphi_r=v\) outside. This argument works for every test function that touches \(v\) from below. In particular, for \(p\le\frac2{2-s}\) the class of test functions in \cite{KKL} is smaller, so the condition to be verified is weaker, and the argument applies to every admissible test function at every point where the principal value of \(v\) converges. Minima and maxima of such functions are treated in (\hyperref[F6]{F6}) below. All our barriers are locally 
	Lipschitz in \(\Omega\), hence in \(W^{s,p}_{loc}(\Omega)\).

	\smallskip
	
	\noindent(F3) \emph{Dirichlet problem.}\label{F3} 
	We refer to \cite{KKP,IMS}. If \(D\) is a bounded \(C^2\) domain and \(g\in\Lt\) is locally Lipschitz in a 
	neighbourhood of \(\overline D\), there is a unique weak solution \(w\) of \eqref{eq:harm} with \(w-g\in W^{s,p}_0(D)\), that is, \(w=g\) in 
	\(\R^N\setminus D\). In particular \(w\in W^{s,p}(D')\) for every bounded open \(D'\supset\supset D\) such that \(g\) is locally Lipschitz on 
	\(\overline{D'}\).

	\smallskip

	\noindent(F4) \emph{Interior estimates and stability.}\label{F4} 
	We refer to \cite{DKP14,DKP16} for the estimates and to \cite{KKP} for the stability. Let \(u_k\) be 
	weak solutions of \eqref{eq:harm} with
	\[
		\sup_k\|u_k\|_{L^\infty(B_{2R}(x_0))}+\sup_k\Tail(u_k;x_0,2R)<\infty
	\]
	for every \(B_{2R}(x_0)\subset\subset D\). Then the \(u_k\) are equi-H\"older continuous on compact subsets of \(D\). Any locally uniform limit, along 
	a subsequence, which is in \(\Lt\) and is the a.e. limit of the \(u_k\) with \(|u_k|\le G\in\Lt\), is a weak solution of \eqref{eq:harm}.

	\smallskip

	\noindent(F5) \emph{Positivity.}\label{F5} 
	Let \(D\) be a domain and \(v\in W^{s,p}_{loc}(D)\cap\Lt\) a weak supersolution of \eqref{eq:harm} 
	with \(v\ge0\) in \(\R^N\) 
	and \(v\not\equiv0\) in \(D\). Then \(v>0\) in \(D\). This follows from the weak Harnack inequality of \cite{DKP14} on balls \(B\subset\subset D\) and 
	a chaining argument, see also \cite{DPQ}.

	\smallskip

	\noindent(F6) \emph{Minima and maxima of barriers.}\label{F6} 
	Let \(W_1,W_2\in\Lt\) be locally Lipschitz in \(D\), and  \(W\coloneqq\min\{W_1,W_2\}\). Assume that for every \(x\in D\) there is an active index \(i\), that is, an index with \(W(x)=W_i(x)\), such that \(W_i\) satisfies the viscosity supersolution inequality at \(x\). Then \(W\) is a weak supersolution in \(D\). The analogous statement holds for the maximum of two functions with the subsolution inequality.

	Indeed, let \(\varphi\) touch \(W\) from below at \(x\) in \(B_r(x)\). Since \(W\le W_i\) and \(W(x)=W_i(x)\), \(\varphi\) also touches \(W_i\) from below at \(x\). The exterior part is frozen as in (\hyperref[F2]{F2}): if \(\varphi_r^W\) and \(\varphi_r^{W_i}\) equal \(\varphi\) in \(B_r(x)\) and \(W\), respectively \(W_i\), outside, then \(\varphi(x)-W(y)\ge\varphi(x)-W_i(y)\) for every \(y\), and the monotonicity of \(J_p\) gives \((-\Delta_p)^s\varphi_r^W(x)\ge(-\Delta_p)^s\varphi_r^{W_i}(x)\ge0\). Hence \(W\) is a viscosity supersolution in \(D\). It is locally Lipschitz, so it belongs to \(W^{s,p}_{loc}(D)\), and (\hyperref[F2]{F2}) shows that it is a weak supersolution.

	\medskip
	
	In all our applications of (\hyperref[F1]{F1})--(\hyperref[F4]{F4}), \(D\subset\subset D'\subset\subset\Omega\), the functions involved are continuous 
	and locally bounded in \(\Omega\), they vanish outside \(\Omega\), and they are dominated by a fixed multiple of \(d_+^{\bs}\). By Lemma \ref{lem:tail} below, such functions belong to \(\Lt\) and have uniformly bounded tails on every ball \(B_{2R}(x_0)\subset\subset\Omega\). In particular their possible blow-up at \(\partial\Omega\) only enters through the tails.

	\smallskip
	
	We shall also use the invariances of the equation. If \(u\) solves \eqref{eq:harm}, then so do \(\lambda u\) for \(\lambda\in\R\), 
	\(u(\mathcal R\,\cdot+x_0)\) for rotations \(\mathcal R\), and \(u(r\,\cdot)\) for \(r>0\), in the transformed domains. More precisely,
	\begin{equation}\label{eq:homog}
		(-\Delta_p)^s(\lambda u)=J_p(\lambda)(-\Delta_p)^su,\qquad (-\Delta_p)^s[u(r\,\cdot)](x)=r^{sp}\left[(-\Delta_p)^su\right](rx).
	\end{equation}

\subsection{Elementary estimates}

	We record a dyadic estimate that will be used several times. Its purpose is to avoid repeating the same splitting at the scale where a Lipschitz perturbation becomes of order one.

	\begin{lema}\label{lem:dyadic}
		Let \(a,b>0\) and \(t\in(0,1]\). Then
		\[
			\sum_{j\ge0}\min\{t2^j,1\}^a2^{-jb}
			\le C t^{\min\{a,b\}}(1+|\log t|),
		\]
		where \(C=C(a,b)\). The logarithm is needed only when \(a=b\).
	\end{lema}

	\begin{proof}
		Choose \(j_0\) so that \(2^{j_0}t\le1<2^{j_0+1}t\). Then
		\[
			\sum_{j\ge0}\min\{t2^j,1\}^a2^{-jb}
			=t^a\sum_{j\le j_0}2^{j(a-b)}+\sum_{j>j_0}2^{-jb}.
		\]
		The conclusion follows by summing the two geometric series. If \(a=b\), the first sum has \(j_0+1\) terms and gives the logarithmic factor.
	\end{proof}

	The next estimate controls the tails of functions that blow up at \(\partial\Omega\) like a negative power of \(d\). It is used in every passage to the limit and in the blow-up argument of Section \ref{sec:grad}.

	\medskip

	\begin{lema}[Tails]\label{lem:tail}
		Let \(b\in(-\frac1{p-1},0]\), and let \(u\colon\R^N\to\R\) be measurable with \(u=0\) in \(\R^N\setminus\Omega\) and \(|u|\le C_0d^{b}\) in \(\Omega\). Then \(u\in\Lt\) and, for every \(x\in\Omega\) and every \(r\in(0,d(x)]\),
		\[
			\int_{\R^N\setminus B_r(x)}\frac{|u(y)|^{p-1}}{|x-y|^{N+sp}}\,dy\le C\,C_0^{p-1}\,d(x)^{b(p-1)}\,r^{-sp}.
		\]
		Equivalently, \(\Tail(u;x,r)\le C\,C_0\,d(x)^{b}\). Here \(C\) depends only on \(N\), \(s\), \(p\), \(b\) and \(\Omega\).
	\end{lema}

	\begin{proof}
		Let \(\rho\coloneqq d(x)\) and \(a\coloneqq b(p-1)\in(-1,0]\). Since \(u=0\) outside \(\Omega\), we split \(\Omega\setminus B_r(x)\) into three sets.

		\medskip

		\noindent\emph{The set \(\{d\ge\rho/2\}\).} There \(|u|^{p-1}\le2^{-a}C_0^{p-1}\rho^{a}\), and the integral of \(|x-y|^{-N-sp}\) over \(\R^N\setminus B_r(x)\) equals \(Cr^{-sp}\).

		\medskip

		\noindent\emph{The set \(\{\delta_\Omega\le d<\rho/2\}\).} It is empty unless \(\rho>2\delta_\Omega\). On it \(|u|^{p-1}\le C_0^{p-1}\delta_\Omega^{a}\le CC_0^{p-1}\rho^a\), because \(\rho\le\diam(\Omega)\) and \(a\le0\). Since \(d\) is \(1\)-Lipschitz, \(|x-y|\ge\rho/2\ge r/2\) there, and the contribution is at most \(CC_0^{p-1}\rho^ar^{-sp}\).

		\medskip

		\noindent\emph{The set \(\Omega_{\rho'}\) with \(\rho'\coloneqq\min\{\rho/2,\delta_\Omega\}\).} Again \(|x-y|\ge\rho/2\) there. We use the coordinates \(y=z+t\nu(z)\), with \(z\in\partial\Omega\) and \(t\in(0,\rho')\), whose Jacobian is bounded above and below. If \(y\in\Omega_{\rho'}\cap B_R(x)\) with \(R\ge\rho/2\), then \(|z-x|\le t+R\le2R\). Since \(\mathcal H^{N-1}(\partial\Omega\cap B_{2R}(x))\le CR^{N-1}\) for every \(R>0\),
		\[
			\int_{\Omega_{\rho'}\cap B_R(x)}d(y)^a\,dy\le CR^{N-1}\int_0^{\rho}t^a\,dt=CR^{N-1}\rho^{1+a}.
		\]
		Decomposing into the dyadic annuli \(\{2^{j-1}\rho\le|x-y|<2^j\rho\}\), \(j\ge0\), the contribution of \(\Omega_{\rho'}\) is at most
		\[
			CC_0^{p-1}\sum_{j\ge0}(2^j\rho)^{-N-sp}(2^j\rho)^{N-1}\rho^{1+a}
			=CC_0^{p-1}\rho^{a-sp}\sum_{j\ge0}2^{-j(1+sp)}
			\le CC_0^{p-1}\rho^ar^{-sp},
		\]
		where we used \(r\le\rho\) in the last step.

		\smallskip

		This proves the estimate. Finally, take any \(x\in\Omega\) and \(r=d(x)/2\). Then \(u\) is bounded in \(B_r(x)\), and \((1+|y|)^{-N-sp}\le C|x-y|^{-N-sp}\) outside \(B_r(x)\). Hence \(u\in\Lt\).
	\end{proof}

	The existence of the principal value defining the fractional \(p\)-Laplacian of a \(C^2\) function is standard under suitable assumptions. For 
	\(p\ge2\), a direct proof based on symmetrization is given in \cite[Lemma 2.1]{BS}, see also \cite[Section 3]{KKL} and \cite[Appendix A]{dTGCV} for 
	related estimates. Here we need a quantitative version of this argument, namely an estimate for the difference of the principal values corresponding to 
	two \(C^2\) functions. For \(1<p<2\), the possible degeneracy of \(J_p'\) at the origin requires some additional care.

	\medskip
	
	\begin{lema}\label{lem:local}
		Let \(F_1,F_2\in C^2(B_{1/2})\) with
		\[
			0<g_0\le |\nabla F_i(0)|\le M,
			\qquad
			\|D^2F_i\|_{L^\infty(B_{1/2})}\le M,
		\]
		and
		\[
			|\nabla F_1(0)-\nabla F_2(0)|
			+\|D^2(F_1-F_2)\|_{L^\infty(B_{1/2})}
			\le\varepsilon\le1 .
		\]
		Then the principal values below exist, and
		\[
			\left|\PV\!\int_{B_{1/2}}
			\frac{J_p(F_1(0)-F_1(z))-J_p(F_2(0)-F_2(z))}
			{|z|^{N+sp}}\,dz\right|
			\le C\varepsilon^{\kappa_1},
		\]
		where \(\kappa_1=\kappa_1(s,p)>0\) is given by \eqref{eq:kappa1} and
		\(C=C(N,s,p,g_0,M)\). If
		\(\nabla F_1(0)=\nabla F_2(0),\)
		the same holds with \(\kappa_0=\min\{1,p-1\}\) in place of \(\kappa_1\). If
		\(p>\tfrac2{2-s},\)
		the lower bound \(|\nabla F_i(0)|\ge g_0\) is not needed, the estimate holds with the exponent \(\kappa_1'=\kappa_1'(s,p)>0\) given by \eqref{eq:kappa1} in place of \(\kappa_1\), and \(C\) does not depend on \(g_0\).
	\end{lema}
	\begin{proof}
		Set
		\[
			g_i=\nabla F_i(0),
			\qquad
			F_i(0)-F_i(z)=-g_i\cdot z-R_i(z),
		\]
		so that
		\[
			|R_i(z)|\le C M|z|^2.
		\]
		We use throughout
		\[
			\kappa_0\coloneqq\min\{1,p-1\}.
		\]

		\medskip

		\noindent\emph{Step 1: Existence of the principal values.}
		By oddness of \(J_p\), the symmetrized numerator is
		\[
			\Theta_i(z)
			=J_p(a_i-R_i(z))-J_p(a_i+R_i(-z)),
			\qquad
			a_i=-g_i\cdot z.
		\]
		If \(p\ge2\), then \eqref{eq:Jp} gives
		\[
			|\Theta_i(z)|\le C|z|^p.
		\]
		Assume now \(1<p<2\) and \(|g_i|\ge g_0\). For \(0<r\le1/2\), write
		\[
			A_i(r)=\{\omega\in S^{N-1}:|g_i\cdot\omega|<4Mr\}.
		\]
		The spherical slab estimate gives
		\[
			|A_i(r)|\le C\frac{M}{g_0}r.
		\]
		On its complement, with \(z=r\omega\),
		\[
			|a_i\pm R_i(\pm z)|\ge\frac12|g_i\cdot z|,
		\]
		and therefore
		\[
			|\Theta_i(z)|\le C|z|^2|g_i\cdot z|^{p-2}.
		\]
		On the slab we use the \((p-1)\)-Hölder continuity of \(J_p\):
		\[
			|\Theta_i(z)|\le C|z|^{2(p-1)}.
		\]
		Since \(p-2>-1\),
		\[
			\int_{S^{N-1}}|\widehat g_i\cdot\omega|^{p-2}\,d\omega<\infty.
		\]
		Consequently,
		\begin{equation}\label{eq:locsym}
			\int_{B_r}\frac{|\Theta_i(z)|}{|z|^{N+sp}}\,dz
			\le C\left(r^{p-sp}+r^{2p-1-sp}\right).
		\end{equation}
		Both powers are positive because
		\[
			p-sp=p(1-s)>0,
			\qquad\text{ and }\qquad
			2p-1-sp=p(2-s)-1>0.
		\]
		This proves existence of each principal value under the nondegeneracy assumption.

		If \(p>2/(2-s)\), no lower bound for \(|g_i|\) is needed. Indeed, for \(1<p<2\),
		\[
			|\Theta_i(z)|\le C|z|^{2(p-1)},
		\]
		and hence
		\begin{equation}\label{eq:locsym-critical}
			\int_{B_r}\frac{|\Theta_i(z)|}{|z|^{N+sp}}\,dz
			\le Cr^{2p-2-sp}.
		\end{equation}
		The exponent is positive precisely when
		\[
			2(p-1)-sp>0
			\quad\Longleftrightarrow\quad
			p>\frac2{2-s}.
		\]
		For \(p\ge2\) the estimate \(|\Theta_i(z)|\le C|z|^p\) already has no dependence on \(g_i\).

		\medskip

		\noindent\emph{Step 2: Equal gradients.}
		Assume \(g_1=g_2=g\). Then
		\[
			|R_1(z)-R_2(z)|\le C\varepsilon|z|^2.
		\]
		For \(p\ge2\), \eqref{eq:Jp} gives directly
		\[
			|J_p(-g\cdot z-R_1(z))-J_p(-g\cdot z-R_2(z))|
			\le C\varepsilon|z|^p.
		\]
		For \(1<p<2\) and \(|g|\ge g_0\), we use the same spherical decomposition as above. Off the slab,
		\[
			|J_p(-g\cdot z-R_1)-J_p(-g\cdot z-R_2)|
			\le C\varepsilon|z|^2|g\cdot z|^{p-2},
		\]
		whereas on the slab
		\[
			|J_p(-g\cdot z-R_1)-J_p(-g\cdot z-R_2)|
			\le C\varepsilon^{p-1}|z|^{2(p-1)}.
		\]
		The preceding integration gives
		\[
			\left|\PV\!\int_{B_{1/2}}
			\frac{J_p(F_1(0)-F_1(z))-J_p(F_2(0)-F_2(z))}{|z|^{N+sp}}\,dz\right|
			\le C\varepsilon^{\kappa_0}.
		\]
		If \(p>2/(2-s)\), the same conclusion holds without the lower bound on \(|g|\): for \(1<p<2\) we simply use
		\[
			|J_p(-g\cdot z-R_1)-J_p(-g\cdot z-R_2)|
			\le C\varepsilon^{p-1}|z|^{2(p-1)},
		\]
		which is integrable by \eqref{eq:locsym-critical}.

		\medskip

		\noindent\emph{Step 3: Different gradients.}
		Let \(\mathcal D\) denote the difference of the principal values. For \(r\in(0,1/2]\), write
		\[
			\mathcal D=\mathcal D_1+\mathcal D_2,
		\]
		where \(\mathcal D_1\) is the contribution of \(B_r\) and \(\mathcal D_2\) the contribution of \(B_{1/2}\setminus B_r\).

		Under the nondegeneracy assumption, \eqref{eq:locsym} gives
		\[
			|\mathcal D_1|\le Cr^\alpha,
			\qquad
			\alpha\coloneqq p-sp.
		\]
		If \(p>2/(2-s)\) and no lower bound on the gradients is assumed, the same estimate holds with \(\alpha\) replaced by
		\[
			\alpha'\coloneqq\min\{p-sp,2p-2-sp\}>0,
		\]
		by \eqref{eq:locsym-critical} when \(p<2\), and by the \(p\ge2\) estimate above otherwise.

		On \(B_{1/2}\setminus B_r\),
		\[
			|(g_1-g_2)\cdot z+R_1(z)-R_2(z)|\le C\varepsilon|z|.
		\]
		Thus \eqref{eq:Jp} yields
		\[
			|J_p(F_1(0)-F_1(z))-J_p(F_2(0)-F_2(z))|
			\le C(\varepsilon|z|)^{\kappa_0}|z|^{(p-2)_+}.
		\]
		In polar coordinates \(z=\rho\omega\), the integrand of \(\mathcal D_2\) is therefore bounded by \(C\varepsilon^{\kappa_0}\rho^{\kappa_0+(p-2)_+-1-sp}\), and \(\kappa_0+(p-2)_+=p-1\) both for \(1<p<2\) and for \(p\ge2\). So the radial exponent is \(p-2-sp\) in both regimes, and it is integrable at \(\rho=0\) exactly when \(sp<p-1\). Set
		\[
			\sigma\coloneqq(sp-p+1)_+.
		\]
		Then
		\[
			|\mathcal D_2|
			\le C\varepsilon^{\kappa_0}
			\int_r^{1/2}\rho^{p-2-sp}\,d\rho
			\le C\varepsilon^{\kappa_0}r^{-\sigma}(1+|\log r|).
		\]
		The constant here depends only on \(N\), \(s\), \(p\) and \(M\), and not on a lower bound for the gradients. Choose
		\[
			\iota=\begin{cases}
			\frac12,&\sigma=0,\\[2mm]
			\min\left\{\frac12,\frac{\kappa_0}{2\sigma}\right\},&\sigma>0,
			\end{cases}
			\qquad
			r=\frac12\varepsilon^\iota.
		\]
		Then
		\[
			r^{-\sigma}\le C\varepsilon^{-\kappa_0/2}
		\]
		when \(\sigma>0\), while for \(\sigma=0\) this factor is absent. Therefore
		\[
			|\mathcal D|
			\le C\left(\varepsilon^{\iota\alpha}
			+\varepsilon^{\kappa_0/2}(1+|\log\varepsilon|)\right)
			\le C\varepsilon^{\kappa_1},
		\]
		and, in the case without a lower bound on the gradients, the same with \(\alpha'\) and \(\kappa_1'\), where
		\begin{equation}\label{eq:kappa1}
			\kappa_1\coloneqq\frac14\min\{\iota\alpha,\kappa_0\},
			\qquad
			\kappa_1'\coloneqq\frac14\min\{\iota\alpha',\kappa_0\}.
		\end{equation}
		This proves the result. The constants in the case \(p>\tfrac{2}{2-s}\) depend only on \(N,s,p,M\), because the proof in that regime never uses a lower bound for the gradients.

		\smallskip

		We summarize the exponents. Under the nondegeneracy assumption, \(\alpha=p(1-s)>0\). Without it, \(\alpha'=\min\{p-sp,2p-2-sp\}\), and \(\alpha'>0\) is exactly the condition \(2(p-1)-sp>0\), which makes the symmetrized integrand integrable at a critical point. Since \(\iota\in(0,\frac12]\), both \(\kappa_1\) and \(\kappa_1'\) are positive and depend only on \(s\) and \(p\). The exponent \(\kappa_1\) enters the definition of \(\theta_1\) in Proposition \ref{prop:product}, and \(\kappa_1'\) is used only in Lemma \ref{lem:subsign}. If \(p>\frac2{2-s}\), the constants of the symmetrized estimate \eqref{eq:locsym-critical} and of the annular estimate depend only on \(N,s,p,M\), so they remain bounded as \(|\nabla F_i(0)|\to0\). Thus \(p>\frac2{2-s}\) is the integrability threshold of the symmetrized integrand at a critical point of a \(C^2\) function. It is a restriction of this estimate, and not of the problem, see the end of Section \ref{sec:exist}.
	\end{proof}

%=====================================================================
\section{The half line}\label{sec:1d}

\subsection{Reduction to one dimension}
	For \(f:(0,\infty)\to\R\), let \(f_+\) denote its extension by zero to \(\R\). In particular, for \(\beta\in\R\),
	\[
		t_+^\beta\coloneqq
		\begin{cases}
			t^\beta,& t>0,\\
			0,& t\le0.
		\end{cases}
	\]
	We define
	\[
		\F[f](t)\coloneqq2\,\PV\!\int_\R\frac{J_p(f(t)-f_+(r))}{|t-r|^{1+sp}}\,dr,\qquad t>0,
	\]
	whenever it makes sense. Let
	\begin{equation}\label{eq:kappa}
		\kappa=\kappa_{N,s,p}\coloneqq\int_{\R^{N-1}}\frac{dw}{(1+|w|^2)^{\frac{N+sp}2}}=\pi^{\frac{N-1}2}\frac{\Gamma\left(\frac{1+sp}2\right)}{\Gamma\left(\frac{N+sp}2\right)},
	\end{equation}
	with \(\kappa=1\) if \(N=1\).

	The next lemma reduces the computation of \((-\Delta_p)^s\) on functions of \(x_N\) to a one-dimensional integral.

	\medskip

	\begin{lema}\label{lem:reduction}
		Let \(f\in L^{p-1}((0,\infty),(1+r)^{-1-sp}\,dr)\), and let \(t>0\) be such that \(f\) is \(C^2\) near \(t\) with either \(f'(t)\neq0\), or \(f\) constant near \(t\), or \(p>\frac2{2-s}\). Let \(u(x)\coloneqq f_+(x_N)\). Then, for every \(x\) with \(x_N=t\), the principal value defining \((-\Delta_p)^su(x)\) exists and
		\[
			(-\Delta_p)^su(x)=\kappa\,\F[f](t).
		\]
	\end{lema}

	\begin{proof}
		Since \(t>0\), we have \(u(x)=f_+(t)=f(t)\). For \(\varepsilon\in(0,t)\), let \(S_\varepsilon\coloneqq\{y:|y_N-x_N|<\varepsilon\}\), and notice that \(u(y)=f(y_N)\) for \(y\in S_\varepsilon\).
		By Fubini and the substitution \(y'-x'=|y_N-x_N|w\),
		\[
			2\int_{\R^N\setminus S_\varepsilon}\frac{J_p(u(x)-u(y))}{|x-y|^{N+sp}}\,dy=2\int_{|r-t|\ge\varepsilon}J_p(f(t)-f_+(r))\int_{\R^{N-1}}\frac{dy'}{(|y'-x'|^2+|r-t|^2)^{\frac{N+sp}2}}\,dr ,
		\]
		and the inner integral equals \(\kappa|r-t|^{-1-sp}\). It remains to check that excising \(S_\varepsilon\) or \(B_\varepsilon(x)\) gives the same limit. The region \(S_\varepsilon\setminus B_\varepsilon(x)\) is symmetric with respect to \(x\). The symmetrization used in Lemma \ref{lem:local}, applied here to the one-dimensional Taylor expansion
		\[
			|f(t)-f(t+h_N)+f'(t)h_N|\le Ch_N^2,
		\]
		gives a bound by \(C|h_N|^p\) when \(p\ge2\) or \(f'(t)\ne0\), and by \(C|h_N|^{2(p-1)}\) when
		\(\tfrac2{2-s}<p<2.\)
		Writing \(y=x+h\), the region \(S_\varepsilon\setminus B_\varepsilon(x)\) is \(\{|h_N|<\varepsilon,\ |h|\ge\varepsilon\}\), and for \(|h_N|<\varepsilon\)
		\[
			\int_{\{h'\in\R^{N-1}:\,|h|\ge\varepsilon\}}\frac{dh'}{|h|^{N+sp}}\le C\varepsilon^{-1-sp}.
		\]
		Hence the symmetrized contribution of \(S_\varepsilon\setminus B_\varepsilon(x)\) is at most
		\[
			C\varepsilon^{-1-sp}\int_{-\varepsilon}^{\varepsilon}|h_N|^p\,dh_N=C\varepsilon^{p-sp}
		\]
		in the first case, and by \(C\varepsilon^{2(p-1)-sp}\) in the second. Both tend to zero because \(p-sp>0\) and, in the second case, \(2(p-1)-sp>0\). If \(f\) is constant near \(t\), the symmetrized integrand vanishes identically. Thus the two truncations give the same principal value.
	\end{proof}

	For \(\tau\in\R\) we define
	\begin{equation}\label{eq:defC}
		\Cs(\tau)\coloneqq\kappa\,\F[t^\tau](1)\in[-\infty,\infty),
	\end{equation}
	whenever the integral defining \(\F[t^\tau](1)\) converges or diverges to \(-\infty\). By homogeneity, 
	\[
		\F[t^\tau](t)=t^{\tau(p-1)-sp}\F[t^\tau](1),
	\] 
	hence
	\begin{equation}\label{eq:powerformula}
		(-\Delta_p)^s(x_N)_+^\tau=\Cs(\tau)\,(x_N)_+^{\tau(p-1)-sp}\qquad\text{in }\{x_N>0\}.
	\end{equation}

\subsection{The folding identity}
	All the one-dimensional computations in this paper rest on the following identity, which comes from the change of variables 
	\(t=\frac1q\) on 
	\((1,\infty)\). This change of variables is standard in the computation of fractional operators on powers and on radial functions, see for instance 
	\cite{FS,BBZ,FV}, and \cite{DPQfund} for the radial powers \(|x|^\beta\).

	\begin{lema}[Folding identity]\label{lem:foldid}
		Let \(\Psi(t)\coloneqq\sum\limits_{i=0}^mc_it_+^{b_i}\), with \(b_i\in I_{s,p}\). Assume that \(\Psi'(1)\neq0\), or that \(\Psi\) is constant on \((0,\infty)\), or
		\(p>\frac2{2-s}.\)
		Let \(K(q)\coloneqq(1-q)^{-1-sp}\). Then
		\begin{equation}\label{eq:foldid}
			\tfrac12\F[\Psi](1)=\frac{J_p(\Psi(1))}{sp}+\lim_{\sigma\to0}\int_0^{1-\sigma}\left[J_p\left(\Psi(1)-\Psi(q)\right)
			+q^{sp-1}J_p\left(\Psi(1)-\Psi\left(\tfrac1q\right)\right)\right]K(q)\,dq,
		\end{equation}
		where each integral over \((0,1-\sigma)\) converges absolutely.
	\end{lema}
	
	\begin{proof}
		By Lemma \ref{lem:reduction} with \(N=1\), the principal value exists under the assumptions of the lemma. Hence
		\[
			\tfrac12\F[\Psi](1)
			=
			J_p(\Psi(1))\int_{-\infty}^0\frac{dr}{(1-r)^{1+sp}}
			+
			\lim_{\sigma\to0}
			\left(
			\int_0^{1-\sigma}
			+
			\int_{1+\sigma}^\infty
			\right)
			\frac{J_p(\Psi(1)-\Psi(r))}{|1-r|^{1+sp}}\,dr.
		\]
		The first integral equals
		\(\tfrac1{sp}.\)
		
		\smallskip
		
		\noindent\emph{Absolute convergence.}
		Since
		\[
			|\Psi(r)|\le C\sum_i r^{b_i},
		\]
		we have
		\[
			|J_p(\Psi(1)-\Psi(r))|
			\le
			C\left(1+\sum_i r^{b_i(p-1)}\right).
		\]
		This is integrable near \(0\) because
		\(b_i(p-1)>-1,\)
		and integrable near \(\infty\) against \(r^{-1-sp}\) because
		\(
			b_i(p-1)<sp.
		\)
		
		\smallskip
		
		\noindent\emph{Change of variables.}
		The change of variables
		\(r=\frac1q\) gives
		\[
			\int_{1+\sigma}^\infty
			\frac{J_p(\Psi(1)-\Psi(r))}{(r-1)^{1+sp}}\,dr
			=
			\int_0^{\frac1{1+\sigma}}
			J_p\left(\Psi(1)-\Psi\left(\tfrac1q\right)\right)
			q^{sp-1}K(q)\,dq.
		\]
		Finally,
		\[
			\frac1{1+\sigma}-(1-\sigma)
			=
			\frac{\sigma^2}{1+\sigma}.
		\]
		On this interval,
		\[
			\left|
			J_p\left(\Psi(1)-\Psi\left(\tfrac1q\right)\right)
			\right|
			\le C\sigma^{p-1}, \quad\text{and}\quad
			K(q)\le C\sigma^{-1-sp}.
		\]
		Therefore replacing the upper limit \(\frac1{1+\sigma}\) by \(1-\sigma\) produces an error bounded by
		\[
			C\sigma^{p-1}\sigma^{-1-sp}\sigma^2
			=
			C\sigma^{p-sp}
			=
			C\sigma^{p(1-s)}
			\longrightarrow0.
		\]
		This proves \eqref{eq:foldid}.
	\end{proof}

	Let us see what \eqref{eq:foldid} means in the linear case.

	\medskip

	\begin{remark}
		For \(p=2\) we have \(\gamma(\tau)=2s-1-\tau\) in Proposition \ref{prop:Cformula} below, and the formula \eqref{eq:Cfold} that follows from \eqref{eq:foldid} is invariant under \(\tau\mapsto2s-1-\tau\). This is the Kelvin-type symmetry of the half line used in the proof of Theorem \ref{thm:A}. For \(p\neq2\) the two terms in the bracket are no longer related by linearity, but they remain related by homogeneity, and this is all we use.
	\end{remark}

\subsection{The function \texorpdfstring{$\Cs(\tau)$}{C()}}

	Applying Lemma \ref{lem:foldid} to a single power, we obtain a formula for \(\Cs\) as an integral over \((0,1)\), without principal value.

	\medskip

	\begin{prop}\label{prop:Cformula}
		For \(\tau\in I_{s,p}\),
		\begin{equation}\label{eq:Cfold}
			\Cs(\tau)=2\kappa\left[\frac1{sp}+\int_0^1J_p(1-q^\tau)\,\left(1-q^{\gamma(\tau)}\right)\,\frac{dq}{(1-q)^{1+sp}}\right],\qquad \gamma(\tau)\coloneqq sp-1-\tau(p-1),
		\end{equation}
		where the integral converges absolutely. If \(\tau\le-\frac1{p-1}\) or \(\tau\ge\frac{sp}{p-1}\), then \(\F[t^\tau](1)=-\infty\).
	\end{prop}

	\begin{proof}
		For \(\Psi(t)=t_+^\tau,\) 
		we have 
		\[	
			\Psi(1)-\Psi\left(\tfrac1q\right)=1-q^{-\tau}=-q^{-\tau}(1-q^\tau),
		\] 
		hence
		\[
			q^{sp-1}J_p\left(\Psi(1)-\Psi\left(\tfrac1q\right)\right)=-q^{sp-1-\tau(p-1)}J_p(1-q^\tau),
		\]
		and \eqref{eq:foldid} becomes \eqref{eq:Cfold}, with the integral understood as a limit.

		\medskip

		\noindent\emph{Absolute convergence.} Near \(q=1\) we have \(|J_p(1-q^\tau)|\le C(1-q)^{p-1}\) and \(|1-q^{\gamma}|\le C(1-q)\), so the integrand is \(O((1-q)^{p-1-sp})\), which is integrable since \(p(1-s)>0\). Near \(q=0\) the integrand is bounded by \(C(1+q^{\tau(p-1)})(1+q^{\gamma})\), and the exponents \(\tau(p-1)\), \(\gamma\) and \(\tau(p-1)+\gamma=sp-1\) are greater than 
		\(-1\) whenever \(\tau\in I_{s,p}\).

		\medskip

		\noindent\emph{Outside \(I_{s,p}\).} If \(\tau\le-\frac1{p-1}\), then \(J_p(1-r^\tau)\sim-r^{\tau(p-1)}\) as \(r\to0\), which is not integrable, while all other contributions are bounded above. If \(\tau\ge\frac{sp}{p-1}\), then \(J_p(1-r^\tau)|1-r|^{-1-sp}\sim-r^{\tau(p-1)-1-sp}\) as \(r\to\infty\), which is not integrable. In both cases \(\F[t^\tau](1)=-\infty\).
	\end{proof}

	From \eqref{eq:Cfold} we also obtain the behaviour of \(\Cs\) inside \(I_{s,p}\) and at its endpoints.

	\medskip

	\begin{lema}\label{lem:Ccont}
		\(\Cs\) is continuous on \(I_{s,p}\), and \(\Cs(\tau)\to-\infty\) as \(\tau\downarrow-\frac1{p-1}\) and as \(\tau\uparrow\frac{sp}{p-1}\).
	\end{lema}
	
	\begin{proof}
		On compact subsets of \(I_{s,p}\) the integrand of \eqref{eq:Cfold} is dominated by \(C(1+q^{\tau_1(p-1)}+q^{\gamma(\tau_2)}+q^{sp-1})\) on \((0,\frac12]\) and by \(C(1-q)^{p-1-sp}\) on \([\frac12,1)\), which gives continuity. As \(\tau\downarrow-\frac1{p-1}\), the integrand is nonpositive and, on \((0,\frac12]\), at most
		\(
		-(1-2^\tau)^{p-1}(1-2^{-\gamma})q^{\tau(p-1)},
		\)
		whose integral tends to \(-\infty\). As \(\tau\uparrow\frac{sp}{p-1}\), \(\gamma\downarrow-1\) and the integrand is at most \(-c(q^\gamma-1)\) on \((0,\frac12]\) and bounded by \(C(1-q)^{p-1-sp}\) on \([\frac12,1)\).
	\end{proof}

\subsection{Existence and uniqueness of \texorpdfstring{$\bs$}{beta*}}
	The results of this subsection are essentially \cite[Proposition 4.4]{BBZ}. We include the argument for the bound \(\bs<\min\{0,\frac{sp-1}{p-1}\}\), which is used below in the form \eqref{eq:gammastar}.

	\medskip

	\begin{prop}[Monotonicity on the negative side]\label{prop:mono}
		Let \(\tau_0\coloneqq\min\{0,\frac{sp-1}{p-1}\}\). Then \(\Cs\) is strictly increasing on \((-\frac1{p-1},\tau_0]\), \(\Cs(\tau)\to-\infty\) as \(\tau\downarrow-\frac1{p-1}\), and \(\Cs(\tau_0)=\frac{2\kappa}{sp}>0\).
	\end{prop}

	\begin{proof}
		For \(a=-\tau\in[-\tau_0,\frac1{p-1})\) the integrand of \eqref{eq:Cfold} is \(-P_aT_aK\), with \(P_a=(q^{-a}-1)^{p-1}\) and \(T_a=1-q^{sp-1+a(p-1)}\). Both factors are nonnegative: 
		\(P_a\) is strictly increasing in \(a\), and \(T_a\) is nondecreasing in \(a\) and positive for \(a>-\tau_0\). Hence, for \(a_1<a_2\),
		\[
			P_{a_2}T_{a_2}-P_{a_1}T_{a_1}\ge(P_{a_2}-P_{a_1})T_{a_2}>0,
		\]
		and \(\Cs(-a_1)>\Cs(-a_2)\). At \(\tau_0\) either \(P\equiv0\) or \(T\equiv0\), so \(\Cs(\tau_0)=\frac{2\kappa}{sp}\). The behaviour at \(-\frac1{p-1}\) is Lemma \ref{lem:Ccont}.
	\end{proof}

	To the right of \(\tau_0\) the sign of \(\Cs\) changes only at \(\tau=s\).

	\medskip

	\begin{prop}\label{prop:pos}
		\(\Cs>0\) on \((\tau_0,s)\) and \(\Cs<0\) on \((s,\frac{sp}{p-1})\).
	\end{prop}

	\begin{proof}
		Between \(\frac{sp-1}{p-1}\) and \(0\) the two factors \(J_p(1-q^\tau)\) and \(1-q^{\gamma(\tau)}\) of the integrand of \eqref{eq:Cfold} have the same sign, so \(\Cs\ge\frac{2\kappa}{sp}\) there. For \(\tau\ge\max\{0,\frac{sp-1}{p-1}\}\), \(f_\tau=J_p(1-q^\tau)\ge0\) is nondecreasing and \(g_\tau=1-q^{\gamma(\tau)}\le0\) is strictly decreasing in \(\tau\), so
		\[
			f_{\tau_2}g_{\tau_2}-f_{\tau_1}g_{\tau_1}\le f_{\tau_2}(g_{\tau_2}-g_{\tau_1})<0
		\]
		for \(\tau_1<\tau_2\), and \(\Cs\) is strictly decreasing. Finally \(\Cs(s)=\kappa\,\F[t^s](1)=0\), since \(t_+^s\) is \((s,p)\)-harmonic in \((0,\infty)\) by \cite{IMS}.
	\end{proof}
	
	For completeness, we give a proof of Theorem \ref{thm:A}, including the comparison of \(\bs\) with \(-1/p\).

	\begin{proof}[Proof of Theorem \ref{thm:A}]
		(1) is Proposition \ref{prop:Cformula} and Lemma \ref{lem:Ccont}. (2) follows from Propositions \ref{prop:mono} and \ref{prop:pos}, \eqref{eq:powerformula} and the intermediate value theorem. For (3), if \(p=2\), \eqref{eq:Cfold} is invariant under \(\tau\mapsto2s-1-\tau\), so \(\Cs(s-1)=\Cs(s)=0\) and \(\bs=s-1\).

		To compare \(\bs\) with \(-1/p\), we evaluate \eqref{eq:Cfold} at \(\tau=-1/p\). With the change of variables \(q=x^p\),
		\[
			\frac{\Cs(-1/p)}{2\kappa}
			=\frac1{sp}-p\int_0^1\frac{(1-x)^{p-1}(1-x^{sp^2-1})}{(1-x^p)^{1+sp}}\,dx.
		\]
		Set
		\[
			H(x)\coloneqq\frac{(1-x)^p}{(1-x^p)^{sp}}.
		\]
		Since \(sp<p\), we have \(H(0)=1\), \(H(1)=0\), and
		\[
			-H'(x)=p\frac{(1-x)^{p-1}}{(1-x^p)^{1+sp}}\left(1-spx^{p-1}+(sp-1)x^p\right).
		\]
		Since 
		\[
			\int_0^1(-H')\,dx=H(0)-H(1)=1,
		\] 
		we may write 
		\[
			\frac1{sp}=\frac1{sp}\int_0^1(-H')\,dx.
		\] 
		Substituting in the previous formula gives
		\[
			\frac{\Cs(-1/p)}{2\kappa}
			=p\int_0^1\frac{(1-x)^{p-1}}{(1-x^p)^{1+sp}}
			\left[x^{sp^2-1}-x^{p-1}+\frac{1-sp}{sp}(1-x^p)\right]\,dx.
		\]
		Both integrals that we combined converge absolutely, because the brackets \(1-x^{sp^2-1}\) and \(1-spx^{p-1}+(sp-1)x^p\) vanish at \(x=1\). For the same reason the last integral converges absolutely. Near \(x=1\) its integrand is \(O((1-x)^{p-1-sp})\), and near \(x=0\) it is \(O(1+x^{sp^2-1})\), with \(sp^2-1>-1\). For \(x\in(0,1)\), both terms in the bracket have the sign of \(1-sp\), since
		\[
			(sp^2-1)-(p-1)=p(sp-1).
		\]
		Therefore \(\Cs(-1/p)\) has the sign of \(1-sp\). The sign description in (2) now yields
		\[
			\bs< -\frac1p \quad\text{if }sp<1,\qquad
			\bs=-\frac1p \quad\text{if }sp=1,\qquad
			\bs> -\frac1p \quad\text{if }sp>1.
		\]
	\end{proof}

	\begin{remark}[Beta functions]\label{rem:gamma}
		Let \(p\ge2\) be an integer and \(\tau\in(-\frac1{p-1},0)\). Then \(J_p(1-q^\tau)=(-1)^p(1-q^\tau)^{p-1}\), and expanding the binomial in \eqref{eq:Cfold} gives
		\[
			\frac{\Cs(\tau)}{2\kappa}
			=\frac1{sp}+(-1)^p\sum_{k=0}^{p-1}(-1)^k\binom{p-1}k\Big[B\big(k\tau+1,-sp\big)-B\big(k\tau+\gamma(\tau)+1,-sp\big)\Big],
		\]
		where \(B(x,y)=\frac{\Gamma(x)\Gamma(y)}{\Gamma(x+y)}\) and \(sp\notin\mathbb N\). Indeed, with \(\tau\) and \(\gamma(\tau)\) fixed, both sides are analytic in \(\sigma=sp\) for \(\mathrm{Re}\,\sigma<p\) outside the nonnegative integers, and they coincide for \(\sigma<0\), where every term converges separately. This is how the folding identity yields an equation in Gamma functions for \(\bs\), in the spirit of the hypergeometric representation of \cite{DPQfund} for radial powers. For instance, for \(s=\frac45\) and \(\tau=-\frac15\) the right-hand side vanishes when \(p=4\), so that \(\bs(\frac45,4)=-\frac15=\bs(\frac45,2)\). On the other hand, a numerical evaluation of \eqref{eq:Cfold} gives \(\bs(\frac45,3)\approx-0.2184\). Hence \(p\mapsto\bs(\frac45,p)\) is not monotone on \([2,4]\), and \(\bs=s-1\) may hold for some \(p\neq2\). We do not use these formulas in the rest of the paper.
	\end{remark}

\subsection{The folding lemma}

	We now prove the main one-dimensional tool of the paper. It is not a superposition principle for \((-\Delta_p)^s\). It is a sign mechanism for perturbations of the harmonic power \(t^{\bs}\) by lower order powers, which rests on the inversion \(t\mapsto1/t\) and on the identity \(\Cs(\bs)=0\). In the construction of barriers it plays the role that superposition plays in the linear case. The key observation is that \(\gs=\gamma(\bs)>0\), and hence
	\(1-q^{\gs}>0\) for \(q\in(0,1).\)
	This positive factor will be crucial in the argument.

\begin{lema}[Folding lemma]\label{lem:fold}
	Let \(b_i\in(\bs,0]\), \(\delta_i=b_i-\bs\), and set
	\[
		X_q=1-q^{\bs},\qquad K(q)=\frac1{(1-q)^{1+sp}}.
	\]
	We have the following two estimates, one for each sign of the perturbation.
	
	\begin{enumerate}[label=\textup{(\alph*)}]
		\item Let \(\varepsilon_i\ge0\), not all zero, and set
		\[
			E\coloneqq1+\sum_i\varepsilon_i,\qquad
			\vartheta_i=\frac{\varepsilon_i}{E},\qquad
			\Psi(t)=t_+^{\bs}+\sum_i\varepsilon_i t_+^{b_i}.
		\]
		Then
		\begin{align*}
			\F[\Psi](1)
			&\ge
			2E^{p-1}\!\int_0^1(1-q^{\gs})
			\left[
			J_p\left(X_q+\sum_i\vartheta_i(q^{-\delta_i}-1)\right)
			-J_p(X_q)
			\right]K\,dq
			\ge c_+E^{p-1}\sum_i\vartheta_i>0.
		\end{align*}
		
		\item Let \(b\in(\bs,0]\), \(\delta=b-\bs\), \(\varepsilon>0\),
		\[
			\vartheta=\frac{\varepsilon}{1+\varepsilon},
			\qquad
			\Psi(t)=t_+^{\bs}-\varepsilon t_+^b.
		\]
		Assume that \(\Psi'(1)\neq0\), or that
		\(p>\frac2{2-s}.\)
		Then
		\begin{align*}
			\F[\Psi](1)
			&\le
			-2(1+\varepsilon)^{p-1}\!\int_0^1(1-q^{\gs})
			\left[
			J_p\left((1-2\vartheta)X_q\right)
			-J_p\left((1-2\vartheta)X_q-\vartheta(q^{-\delta}-1)\right)
			\right]K\,dq\\
			&\le-c_-(1+\varepsilon)^{p-1}\vartheta.
		\end{align*}
	\end{enumerate}
	
	Here \(c_\pm>0\) depend only on \(s,p\), the exponents \(b_i\), and their number \(m\). Consequently, by \eqref{eq:homog} and scaling,
	\[
	t_+^{\bs}+\sum_i\varepsilon_i t_+^{b_i}
	\]
	is a strict supersolution on the half-line, while
	\[
	t_+^{\bs}-\varepsilon t_+^b
	\]
	is a strict subsolution at every point where its derivative does not vanish. If \(p>\frac2{2-s}\), the latter conclusion also holds at its critical point.
\end{lema}

The endpoint \(b_i=\bs\) is excluded on purpose. A perturbation by a multiple of \(t^{\bs}\) only multiplies the harmonic profile, and it gives no strict sign.

\begin{proof}
	We first prove (a). For \(q\in(0,1)\) let
	\[
		S_1\coloneqq\sum_i\varepsilon_i\left(q^{\bs}-q^{b_i}\right),
		\qquad
		S_2\coloneqq\sum_i\varepsilon_i\left(q^{-\delta_i}-1\right).
	\]
	Since \(\Psi(1)=E\) and \(1-q^{b_i}=X_q+q^{\bs}-q^{b_i}\), we have
	\[
		\Psi(1)-\Psi(q)=EX_q+S_1.
	\]
	For the part of the integral over \((1,\infty)\) we use \(b_i-\delta_i=\bs\). This gives
	\[
		\Psi(1)-\Psi\left(\tfrac1q\right)
		=1-q^{-\bs}+\sum_i\varepsilon_i\left(1-q^{-b_i}\right)
		=-q^{-\bs}\left(EX_q+S_2\right).
	\]
	
	\smallskip
	
	Since
	\(q^{sp-1}q^{-\bs(p-1)}=q^{\gs},\)
	Lemma \ref{lem:foldid} gives
	\[
	\frac12\F[\Psi](1)
	=
	\frac{J_p(E)}{sp}
	+
	\lim_{\sigma\to0}
	\int_0^{1-\sigma}
	\left[
	J_p(EX_q+S_1)-q^{\gs}J_p(EX_q+S_2)
	\right]K\,dq.
	\]
	Now we use \(\Cs(\bs)=0\). By \eqref{eq:Cfold},
	\[
	\frac1{sp}
	=
	-\int_0^1J_p(X_q)(1-q^{\gs})K\,dq,
	\]
	and hence, by homogeneity,
	\[
	\frac{J_p(E)}{sp}
	=
	-\int_0^1J_p(EX_q)(1-q^{\gs})K\,dq.
	\]
	Therefore
	\begin{equation}\label{eq:foldform}
		\frac12\F[\Psi](1)
		=
		\lim_{\sigma\to0}
		\int_0^{1-\sigma}
		\left\{
		\left[J_p(EX_q+S_1)-J_p(EX_q)\right]
		-
		q^{\gs}
		\left[J_p(EX_q+S_2)-J_p(EX_q)\right]
		\right\}K\,dq.
	\end{equation}
	
	\medskip
	
	\noindent\emph{The key inequality.}
	For \(q\in(0,1)\) and each \(i\),
	\begin{equation}\label{eq:keyineq}
		\left(q^{\bs}-q^{b_i}\right)-\left(q^{-\delta_i}-1\right)
		=\left(q^{b_i}-1\right)\left(q^{-\delta_i}-1\right)\ge0,
	\end{equation}
	because \(q^{b_i}\ge1\) when \(b_i\le0\), and \(q^{-\delta_i}>1\). Hence \(S_1\ge S_2>0\). Since \(J_p\) is increasing,
	\[
		J_p(EX_q+S_1)-J_p(EX_q)
		\ge
		J_p(EX_q+S_2)-J_p(EX_q)>0,
	\]
	and, as \(0<q^{\gs}<1\), the integrand in \eqref{eq:foldform} is bounded below by
	\begin{equation}\label{eq:lowerint}
		(1-q^{\gs})
		\left[
		J_p(EX_q+S_2)-J_p(EX_q)
		\right]
		\ge0.
	\end{equation}
	
	\medskip
	
	\noindent\emph{Absolute integrability.}
	Near \(q=1\) we have
	\[
		EX_q+S_j=O(1-q),
		\qquad j=1,2,
	\]
	and both arguments are comparable to \(-(1-q)\), since \(\Psi'(1)=\bs+\sum_i\varepsilon_ib_i<0\). Moreover, by \eqref{eq:keyineq},
	\[
		S_1-S_2
		=
		\sum_i\varepsilon_i
		\left(q^{b_i}-1\right)\left(q^{-\delta_i}-1\right)
		=
		O((1-q)^2).
	\]
	Hence the first bracket minus the second in \eqref{eq:foldform} is \(O((1-q)^p)\), while the second bracket multiplied by \(1-q^{\gs}\) is also \(O((1-q)^p)\). Near \(q=0\) all terms are integrable as in Proposition \ref{prop:Cformula}. Thus the limit in \eqref{eq:foldform} is an absolutely convergent integral, and the first inequality in (a) follows from \eqref{eq:lowerint} after dividing the arguments by \(E\).
	
	\medskip
	
	\noindent\emph{The quantitative bound.}
	The middle integral in (a) is at least
	\[
		\max_i m_i(\vartheta_i),
	\]
	where
	\[
		m_i(t)
		=
		\int_0^1
		(1-q^{\gs})
		\left[
		J_p(X_q+t(q^{-\delta_i}-1))-J_p(X_q)
		\right]K\,dq,
		\qquad t\in[0,1].
	\]
	Each \(m_i\) is continuous, nondecreasing, and positive for \(t>0\). By Fatou's lemma,
	\[
		\liminf_{t\downarrow0}\frac{m_i(t)}t
		\ge
		\int_0^1
		(1-q^{\gs})J_p'(X_q)(q^{-\delta_i}-1)K\,dq
		>0.
	\]
	This integral is finite: near \(q=1\) the integrand is
	\(
		O((1-q)^{p-1-sp}),
	\)
	and near \(q=0\) it is
	\(
		O(q^{\bs(p-2)-\delta_i}),
	\)
	with
	\[
		\bs(p-2)-\delta_i\ge\bs(p-1)>-1.
	\]
	The first inequality is equivalent to \(\delta_i\le-\bs\), that is, to \(b_i\le0\). This is the second place where the sign condition on the exponents is used. Hence \(m_i(t)\ge c_i t\) on \([0,1]\), and therefore
	\[
		\max_i m_i(\vartheta_i)
		\ge
		\frac{\min_i c_i}{m}\sum_i\vartheta_i.
	\]
	This proves (a).
	
	\medskip
	
	We now prove (b). Set
	\[
		S_1'=\varepsilon(q^{\bs}-q^b),
		\qquad
		S_2'=\varepsilon(q^{-\delta}-1).
	\]
	By \eqref{eq:keyineq},
	\[
		S_1'\ge S_2'>0.
	\]
	Using
	\[
		\frac{J_p(1-\varepsilon)}{sp}
		=
		-\int_0^1
		J_p((1-\varepsilon)X_q)(1-q^{\gs})K\,dq
	\]
	as before, we obtain
	\begin{align*}
		\frac12\F[\Psi](1)
		=
		\int_0^1&
		\left\{
		\left[
		J_p((1-\varepsilon)X_q-S_1')
		-J_p((1-\varepsilon)X_q)
		\right]\right.\\
		&\left.
		-q^{\gs}
		\left[
		J_p((1-\varepsilon)X_q-S_2')
		-J_p((1-\varepsilon)X_q)
		\right]
		\right\}K\,dq.
	\end{align*}
	Here the limit in \eqref{eq:foldid} is an absolutely convergent integral. If \(\Psi'(1)\neq0\), this follows exactly as in (a). At a critical point it is discussed at the end of the proof. Both brackets are negative, and the first is larger in modulus. Hence the integrand is at most
	\[
		-(1-q^{\gs})
		\left[
		J_p((1-\varepsilon)X_q)
		-J_p((1-\varepsilon)X_q-S_2')
		\right].
	\]
	Dividing by \((1+\varepsilon)^{p-1}\) and using
	\[
		\frac{1-\varepsilon}{1+\varepsilon}=1-2\vartheta,
		\qquad
		\frac{S_2'}{1+\varepsilon}
		=
		\vartheta(q^{-\delta}-1),
	\]
	gives the first inequality in (b). Notice that the size of \(\varepsilon\) played no role.
	
	The resulting integral \(n(\vartheta)\) is positive on \((0,1)\). It is also continuous there: near \(q=1\) the two arguments of \(J_p\) are \(O(1-q)\), 
	so the bracket is 
	\(O((1-q)^{p-1})\) and the integrand is \(O((1-q)^{p-1-sp}),\)
	uniformly for \(\vartheta\) in compact subsets of \((0,1)\). Near \(q=0\) it is dominated as in Proposition \ref{prop:Cformula}. As \(\vartheta\to1\),
	\[
		n(\vartheta)
		\longrightarrow
		\int_0^1
		(1-q^{\gs})
		\left[
		J_p(-X_q)-J_p(-X_q-q^{-\delta}+1)
		\right]K\,dq
		>0.
	\]
	As in (a),
	\[
		\liminf_{\vartheta\to0}
		\frac{n(\vartheta)}{\vartheta}>0.
	\]
	Thus the quotient \(n(\vartheta)/\vartheta\) is continuous and positive on \((0,1)\), it has a positive lower limit at \(0\) and a positive limit at \(1\). By compactness of every interval \([\vartheta_1,\vartheta_2]\subset(0,1)\), it is bounded below by a positive constant, that is,
	\[
		n(\vartheta)\ge c\vartheta
		\qquad\text{on }(0,1).
	\]
	This proves the estimate in (b) whenever \(\Psi'(1)\neq0\).
	
	It remains to consider a critical point of the profile in (b). If \(b=0\), then
	\[
		\Psi'(t)=\bs t^{\bs-1}\neq0,
	\]
	so there is no critical point. If \(b<0\), a critical point occurs precisely when
	\[
		\varepsilon t^\delta=\frac{|\bs|}{|b|}.
	\]
	At such a point both arguments of \(J_p\) in \eqref{eq:foldid} are \(O((1-q)^2)\). Hence the integrand is
	\[
		O\left((1-q)^{2(p-1)-1-sp}\right),
	\]
	which is integrable exactly when
	\[
		2(p-1)-sp>0,
	\]
	or equivalently,
	\[
		p>\frac2{2-s}.
	\]
	Under this condition, Lemmas \ref{lem:reduction} and \ref{lem:foldid} apply also at the critical point, with absolutely convergent integrals. Thus the strict subsolution conclusion holds there as well.
\end{proof}

	We comment on the restriction \(b_i\le0\) in Lemma \ref{lem:fold}.

	\medskip

	\begin{remark}[Sharpness of the hypothesis \(b_i\le0\)]\label{rem:sharp}
		The proof uses \(b_i\le0\) in \eqref{eq:keyineq} and in the integrability of the lower derivative near \(q=0\). The factorization in \eqref{eq:keyineq} shows that the inequality \(S_1\ge S_2\) fails for every \(q\in(0,1)\) as soon as \(b_i>0\). For \(p=2\) the lemma follows from linearity and the sign of \(\Cs\) on \((\bs,s)\), for every \(b_i<s\). For \(p\ne2\) we do not know whether the lemma holds for exponents \(b_i\in(0,s)\). Exponents \(b_i\le0\), the constant \(b=0\) included, suffice for all our purposes.
	\end{remark}

%=====================================================================
\section{Expansions near the boundary}\label{sec:dist}

	In this section we compute \((-\Delta_p)^s\) on functions of the distance. For the linear operators \(L_K\) the corresponding estimate 
	\(L_Kd^\tau=d^{\tau-2s}(c_K(\tau)+O(d^s))\) is \cite[Proposition 3.1]{DQTe}, and it is the basis of \cite[Lemma 3.1]{DQTH}. Here we need a bit more: the estimate has to 
	be uniform over profiles which are sums of powers with arbitrary coefficients, since the margin given by Lemma \ref{lem:fold} is only of order \(d^\delta\), with 
	\(\delta>0\) small, and it has to beat the error terms.

	\smallskip

	From now on we use the following convention on constants. The letter \(C\) denotes a constant that may change from line to line. It depends only on \(N\), \(s\), \(p\), 
	\(\Omega\), the exponents \(b_i\) and their number \(m+1\), and the parameters fixed in each statement, such as \(g_0\), \(M_0\), \(\varpi_0\) and \(a^*\). It never 
	depends on the size of the coefficient vectors \(c\), \(c^1\) and \(c^2\). The dependence on \(m\) enters, for instance, through the elementary inequality 
	\[
		\left(\sum_{i=0}^mx_i\right)^{p-1}\le(m+1)^{(p-2)_+}\sum_{i=0}^mx_i^{p-1}\quad \text{ for } x_i\ge0,
	\] 
	which we use without further mention. This uniformity is essential, because the coefficients \(K_1\) and \(K_2\) in Section \ref{sec:exist} are large, and they are chosen after the other constants.

\subsection{Multi-power profiles}
	Fix exponents
	\[
		-\frac1{p-1}<b_0<b_1<\dots<b_m\le0,
	\]
	with the convention \(t^0=1\) for \(t>0\). For \(c\in\R^{m+1}\) put
	\[
		\Psi_c(t)=\sum_{i=0}^m c_i t_+^{b_i},\qquad
		\Nn_c(t)=\sum_{i=0}^m|c_i|t^{b_i},\qquad
		\Nn_c^\sharp(t)=\sum_{b_i<0}|c_i|t^{b_i},
		\qquad t>0.
	\]
	These satisfy the elementary bounds
	\begin{equation}\label{eq:Nprops}
		\begin{aligned}
			&\Nn_c\ \text{is nonincreasing},\qquad |t\Psi_c'(t)|\le|b_0|\Nn^\sharp_c(t),\\
			&\Nn_c(\lambda t)\le\lambda^{b_0}\Nn_c(t)\ (0<\lambda\le1),\qquad \Nn_c(t)\ge\textstyle\sum_i|c_i|\ (t\le1).
		\end{aligned}
	\end{equation}
	By homogeneity of \(\F\),
	\begin{equation}\label{eq:scaling}
		\F[\Psi_c](\rho)=\rho^{-sp}\Nn_c(\rho)^{p-1}\,\F[\Psi_{\hat c}](1),\qquad \hat c_i=\frac{c_i\rho^{b_i}}{\Nn_c(\rho)},\qquad \sum_i|\hat c_i|=1 .
	\end{equation}
	The normalized coefficients \(\hat c\) range over a compact set. For this reason the constants below are uniform.

	\medskip

	\begin{prop}[Expansion]\label{prop:dist}
		Let \(g_0>0\) and \(M_0\ge0\). 
		There are \(\rho_0\in(0,\delta_\Omega)\) depending only on \(\Omega\), \(\theta\in(0,1)\) depending only on \(s,p,b_0\), and 
		\(C>0\), independent of the size of \(c\), with the following property.
		Let \(c\neq0\), and let \(u:\R^N\to\R\) be measurable with
		\[
			u=\Psi_c(d)\ \text{in }\Omega_{\delta_\Omega},\qquad |u|\le M_0\textstyle\sum_i|c_i|\ \text{in }\Omega\setminus\Omega_{\delta_\Omega},\qquad u=0\ \text{in }\R^N\setminus\Omega .
		\]
		Let \(x\in\Omega_{\rho_0}\), \(\rho=d(x)\), and assume the nondegeneracy condition
		\[
			\rho|\Psi_c'(\rho)|\ge g_0\Nn_c^\sharp(\rho).
		\]
		Then \((-\Delta_p)^su(x)\) is well defined and
		\begin{equation}\label{eq:expansion}
			\left|(-\Delta_p)^su(x)-\kappa\,\F[\Psi_c](\rho)\right|\le C\rho^{\theta-sp}\Nn_c(\rho)^{p-1}.
		\end{equation}
		In particular, for \(\tau\in(-\frac1{p-1},0)\),
		\[
			(-\Delta_p)^sd_+^\tau=d^{\tau(p-1)-sp}(\Cs(\tau)+O(d^\theta))
		\]
		in \(\Omega_{\rho_0}\). If
		\(p>\frac2{2-s},\)
		the same conclusion holds without the nondegeneracy condition, and the constant is independent of \(g_0\).
	\end{prop}

	\begin{proof}
		The strategy is the following. Every error term below is bounded by \(C\rho^{-sp}\Nn_c(\rho)^{p-1}\rho^{\eta'}\), for some \(\eta'>0\) depending only on \(s\), \(p\) and \(b_0\), and with \(C\) independent of the size of \(c\). At the end we collect the exponents \(\eta'\) obtained in the individual steps and choose \(\theta\) accordingly.

		\smallskip

		Write \(\Psi\coloneqq\Psi_c\), \(\Nn=\Nn_c(\rho)\), and let \(x_0\coloneqq\proj(x)\). After a rigid motion, \(x_0=0\), \(x=\rho e_N\), and \eqref{eq:CFQ} holds in \(Q_\ell\) for some fixed \(\ell\le\min\{\ell_\Omega,\delta_\Omega/4\}\). Then \(Q_\ell\cap\Omega\subset\Omega_{\delta_\Omega}\). We take \(\rho_0=\ell/4\).

		\smallskip

		Let \(v(y)\coloneqq\Psi(y_N)\). Lemma \ref{lem:reduction} gives \((-\Delta_p)^sv(x)=\kappa\F[\Psi](\rho)\). Since \(u(x)=v(x)=\Psi(\rho)\), we must estimate
		\[
			\mathcal E=2\int_{\R^N}\left[J_p(\Psi(\rho)-u(y))-J_p(\Psi(\rho)-v(y))\right]\frac{dy}{|x-y|^{N+sp}},
		\]
		where the principal value is needed only in \(B_{\rho/2}(x)\). We split \(\R^N\) into \(B_{\rho/2}(x)\), \(Q_\ell\setminus B_{\rho/2}(x)\) and \(\R^N\setminus Q_\ell\).

		\smallskip
		\medskip

		\noindent\emph{Step 1.} The ball \(B_{\rho/2}(x)\). Set \(y\coloneqq x+\rho z\) with \(|z|<\frac12\) and \(d_\rho(z)=d(x+\rho z)/\rho\in(\frac12,\frac32)\). With \(\hat\Psi=\Psi_{\hat c}\),
		\[
			u(x+\rho z)=\Nn\,\hat\Psi(d_\rho(z)),\qquad v(x+\rho z)=\Nn\,\hat\Psi(1+z_N).
		\]
		The constant term of \(\hat\Psi\) cancels in all differences. Write the remaining part as \(\varpi\tilde\Psi\), 
		where 
		\[
			\varpi\coloneqq\sum\limits_{b_i<0}|\hat c_i|\in[0,1].
		\] 
		If \(\varpi=0\) this contribution vanishes. Otherwise, by \eqref{eq:homog} it equals
		\[
			2\Nn^{p-1}\varpi^{p-1}\rho^{-sp}\,\PV\!\int_{|z|<1/2}\frac{J_p(F_1(0)-F_1(z))-J_p(F_2(0)-F_2(z))}{|z|^{N+sp}}\,dz,
		\]
		with \(F_1=\tilde\Psi\circ d_\rho\) and \(F_2(z)=\tilde\Psi(1+z_N)\). Notice that \(\tilde\Psi\) has \(C^3([\frac12,\frac32])\)-norm bounded in terms of \((b_i)\). Under the nondegeneracy assumption,
		\[
			|\tilde\Psi'(1)|\ge g_0.
		\]
		Moreover, since \(\nabla d(x)=e_N\) and \(D^2d\) is bounded,
		\[
			d_\rho(z)=1+z_N+O(\rho|z|^2),
			\qquad
			\nabla d_\rho(z)=e_N+O(\rho|z|),
			\qquad
			D^2d_\rho=O(\rho).
		\]
		Hence
		\[
			F_1(0)=F_2(0),
			\qquad
			\nabla F_1(0)=\nabla F_2(0)=\tilde\Psi'(1)e_N,
			\qquad
			\|D^2(F_1-F_2)\|\le C\rho.
		\]
		The equal-gradient part of Lemma \ref{lem:local} therefore bounds this contribution by
		\(C\Nn^{p-1}\rho^{-sp}\rho^{\kappa_0}.\)
		If \(p>\tfrac2{2-s}\), the same argument applies without the nondegeneracy condition, because the equal-gradient estimate in Lemma \ref{lem:local} is then uniform even when \(\tilde\Psi'(1)=0\). Lemma \ref{lem:reduction} also applies at such critical points.

		\smallskip
		\medskip

		\noindent\emph{Step 2.} The cylinder \(Q_\ell\setminus B_{\rho/2}(x)\). Let \(K_0\coloneqq4C_\Omega+1\) and split \(Q_\ell\) into
		\[
			\mathcal Z=\{y_N<-K_0|y'|^2\},\qquad \mathcal T=\{|y_N|\le K_0|y'|^2\},\qquad \mathcal G=\{y_N>K_0|y'|^2\}.
		\]
		On \(\mathcal Z\) we have \(y\notin\Omega\) and \(y_N<0\), so \(u=v=0\) and there is no contribution.

		\medskip

		\noindent\emph{The good set \(\mathcal G\).} Here \(y\in\Omega\), and \eqref{eq:CFQ} gives \(d(y)=y_N(1+e(y))\) with
		\[
			|e(y)|\le C\left(\frac{|y'|^2}{y_N}+|y'|^2\right)\le\frac12,
		\]
		shrinking \(\ell\) if necessary. By \eqref{eq:Nprops},
		\[
			|u(y)-v(y)|=|\Psi(y_N(1+e))-\Psi(y_N)|\le C|e|\Nn_c(y_N),\qquad \Nn_c(y_N)\le \Nn\max\{1,(\rho/y_N)^{|b_0|}\}.
		\]
		With \(\kappa_0=\min\{1,p-1\}\), \eqref{eq:Jp} gives
		\[
			\left|J_p(\Psi(\rho)-u)-J_p(\Psi(\rho)-v)\right|\le C|e|^{\kappa_0}\Nn^{p-1}\max\left\{1,(\rho/y_N)^{|b_0|(p-1)}\right\}.
		\]
		After the scaling \(y=\rho z\) we have \(|e|\le C(\rho|z'|^2/z_N+\rho^2|z'|^2)\), \(|z|\le\ell/\rho\) and \(|z-e_N|\ge\frac12\). Fix
		\[
			\kappa'\coloneqq\frac12\min\left\{\kappa_0,\frac{1-|b_0|(p-1)}2,\frac{sp}2\right\}.
		\]
		This choice gives the four inequalities
		\[
			\kappa'<\kappa_0,\qquad \kappa'+|b_0|(p-1)<1,\qquad 2\kappa'<sp,\qquad 2\kappa'<1+sp,
		\]
		which are all that we use below. The second one holds because \(\kappa'+|b_0|(p-1)\le\frac{1-|b_0|(p-1)}4+|b_0|(p-1)<1\). Using \(|e|^{\kappa_0}\le|e|^{\kappa'}\), the contribution of \(\mathcal G\) is at most \(C\Nn^{p-1}\rho^{-sp}\) times the sum of three integrals, according to the three regions \(\{|z|\le2\}\), \(\{|z|>2,\ z_N\ge1\}\) and \(\{|z|>2,\ z_N<1\}\):
		\begin{align*}
			&\rho^{\kappa'}\int_0^2z_N^{-\kappa'-|b_0|(p-1)}dz_N\le C\rho^{\kappa'},\quad \int_2^{\ell/\rho}(\rho r^2)^{\kappa'}r^{-1-sp}\,dr\le C\rho^{\kappa'},\\
			&\rho^{\kappa'}\int_0^1z_N^{-\kappa'-|b_0|(p-1)}dz_N\int_{\{|z'|>1\}\subset\R^{N-1}}|z'|^{2\kappa'-N-sp}\,dz'\le C\rho^{\kappa'}.
		\end{align*}
		Here we used that \(|e|\le C\rho/z_N\) in the first region, \(|e|\le C\rho|z|^2\) in the second and \(|e|\le C\rho|z'|^2/z_N\) in the third. The kernel \(|z-e_N|^{-N-sp}\) is bounded in the first region and comparable to \(|z|^{-N-sp}\) in the other two, where also \(|z|\le C|z'|\) in the third one. The integrals in \(z_N\) converge because \(\kappa'+|b_0|(p-1)<1\), the integral in \(r\) because \(2\kappa'<sp\), and the integral in \(z'\) because \(2\kappa'<1+sp\). Finally \(\kappa'<\kappa_0\) and \(|e|\le\frac12\), so that \(|e|^{\kappa_0}\le|e|^{\kappa'}\).

		\medskip

		\noindent\emph{The thin set \(\mathcal T\).} We estimate the two terms separately. On \(\mathcal T\setminus B_{\rho/2}(x)\) we have \(|x-y|\ge c(\rho+|y'|)\). First,
		\[
			\Nn^{p-1}\int_{\mathcal T}\frac{dy}{|x-y|^{N+sp}}\le C\Nn^{p-1}\int_{B'_\ell}\frac{|y'|^2}{(\rho+|y'|)^{N+sp}}\,dy'\le C\Nn^{p-1}\rho^{-sp}\rho^{\min\{1,sp\}}|\log\rho| .
		\]
		This is the first factor in the row of the thin set in the table at the end of the proof. Next, for fixed \(y'\), the points of \(\mathcal T\cap\Omega\) satisfy \(d(y)\le C|y'|^2\) and \(\partial_{y_N}d\ge\frac12\). Hence
		\[
			\int_{\mathcal T\cap\Omega}\frac{|u|^{p-1}}{|x-y|^{N+sp}}\,dy\le C\sum_i|c_i|^{p-1}\int_{B'_\ell}\frac{|y'|^{a_i}}{(\rho+|y'|)^{N+sp}}\,dy',\qquad a_i=2+2b_i(p-1)\in(0,2].
		\]
		Integrating in polar coordinates in \(\R^{N-1}\),
		\[
			\int_{B'_\ell}\frac{|y'|^{a_i}}{(\rho+|y'|)^{N+sp}}\,dy'\le C
			\begin{cases}
				\rho^{a_i-1-sp}, & a_i<1+sp,\\
				|\log\rho|, & a_i=1+sp,\\
				1, & a_i>1+sp.
			\end{cases}
		\]
		We compare with the target scale \(\rho^{-sp}\Nn^{p-1}\). Since \(|c_i|\rho^{b_i}\le\Nn\), we have \(|c_i|^{p-1}\le\Nn^{p-1}\rho^{-b_i(p-1)}\). Using \(a_i-1-sp-b_i(p-1)=1+b_i(p-1)-sp\), the contribution of the index \(i\) is at most
		\[
			C\Nn^{p-1}\rho^{-sp}
			\begin{cases}
				\rho^{1+b_i(p-1)}, & a_i<1+sp,\\
				\rho^{sp-b_i(p-1)}|\log\rho|, & a_i=1+sp,\\
				\rho^{sp-b_i(p-1)}, & a_i>1+sp.
			\end{cases}
		\]
		The exponents satisfy \(1+b_i(p-1)\ge1+b_0(p-1)>0\) and \(sp-b_i(p-1)\ge sp\), uniformly for \(b_i\ge b_0\). Here the condition \(b_0(p-1)>-1\) is used in a geometric way. These are the other two factors in the row of the thin set in the table. The same bound holds for \(v\) on \(\mathcal T\cap\{y_N>0\}\).

		\smallskip
		\medskip

		\noindent\emph{Step 3.} Outside the cylinder. For \(y\notin Q_\ell\) we have \(|x-y|\ge\ell/2\). The term containing the value at \(x\) is estimated directly by
		\[
			|\Psi(\rho)|^{p-1}\int_{\R^N\setminus Q_\ell}\frac{dy}{|x-y|^{N+sp}}
			\le C\Nn^{p-1}.
		\]
		For the remaining terms, we have 
		\[
			|u|\le C\sum_i|c_i|\,d^{b_0}\quad\text{ in } \Omega\quad \text{ and }\quad  |x-y|\ge\frac\ell2.
		\] Since \(b_0(p-1)>-1\), the tubular coordinates used in the proof of Lemma \ref{lem:tail} give
		\[
			\int_{\R^N\setminus Q_\ell}
			\frac{|u(y)|^{p-1}}{|x-y|^{N+sp}}\,dy
			\le C\left(\sum_i|c_i|\right)^{p-1}.
		\]
		For \(v\), integration first in the tangential variables gives the analogous estimate in the half-space,
		\[
			\int_{\R^N\setminus Q_\ell}
			\frac{|v(y)|^{p-1}}{|x-y|^{N+sp}}\,dy
			\le C\left(\sum_i|c_i|\right)^{p-1},
		\]
		because the singularity \(y_N^{b_i(p-1)}\) is integrable at \(y_N=0\). Since \(\rho\le1\), \eqref{eq:Nprops} gives
		\[
			\sum_i|c_i|\le\Nn.
		\]
		Thus the whole exterior contribution is bounded by
		\[
			C\Nn^{p-1}=C\Nn^{p-1}\rho^{-sp}\rho^{sp}.
		\]

		\smallskip

		Collecting the three steps, every error term is bounded by \(C\Nn^{p-1}\rho^{-sp}\) times one of the following factors.
		\begin{center}
			\begin{tabular}{ll}
				\toprule
				Region & Factor\\
				\midrule
				Step 1, the ball \(B_{\rho/2}(x)\) & \(\rho^{\kappa_0}\)\\
				Step 2, the good set \(\mathcal G\) & \(\rho^{\kappa'}\)\\
				Step 2, the thin set \(\mathcal T\) & \(\rho^{\min\{1,sp\}}|\log\rho|\), \(\rho^{1+b_i(p-1)}\), \(\rho^{sp-b_i(p-1)}|\log\rho|\)\\
				Step 3, outside \(Q_\ell\) & \(\rho^{sp}\)\\
				\bottomrule
			\end{tabular}
		\end{center}
		Every exponent in the table is at least \(\kappa'\), because \(\kappa'\) is smaller than \(\kappa_0\), \(\min\{1,sp\}\), \(1+b_0(p-1)\) and \(sp\), and \(b_i\ge b_0\) for every \(i\). Absorbing the logarithms, \eqref{eq:expansion} holds with
		\begin{equation}\label{eq:theta}
			\theta\coloneqq\frac{\kappa'}2,
		\end{equation}
		which depends only on \(s,p,b_0\). For \(d_+^\tau\) take \(m=0\), \(c=1\), \(g_0=|\tau|\) and \(M_0=\delta_\Omega^\tau\).
	\end{proof}

\subsection{Variable coefficients}
	For non-constant boundary data we need a variable coefficient in front of one of the profiles. This is the counterpart of \cite[Lemma 3.1]{DQTH}, where the product \(d^\tau\xi_\alpha\) is treated by the product rule for linear operators. That rule is not available here, so we argue by perturbation.

		\begin{prop}[Product estimate]\label{prop:product}
		Let \(g_0>0\), \(M_0\ge0\), \(a^*>0\), \(\varpi_0\in(0,1]\) and \(\varsigma\in(0,1]\), and let \(\rho_0\) and \(\theta\) be as in Proposition \ref{prop:dist}. There are \(\theta_1=\theta_1(s,p,b_0)\in(0,1)\), \(c_*\in(0,1]\) and \(C>0\), independent of the size of the coefficients, with the following property.
		
		Let \(c^1,c^2\in\R^{m+1}\), and let \(w_1,w_2\colon\R^N\to\R\) be measurable with
		\[
		w_j=\Psi_{c^j}(d)\ \text{in }\Omega_{\delta_\Omega},\qquad
		|w_j|\le M_0\textstyle\sum_i|c_i^j|\ \text{in }\Omega\setminus\Omega_{\delta_\Omega},\qquad
		w_j=0\ \text{in }\R^N\setminus\Omega.
		\]
		Let \(x\in\Omega_{\rho_0}\) with \(\rho=d(x)\le\varsigma\), and let \(a\colon\Omega\to\R\) be an \(L\)-Lipschitz function such that
		\[
		|a|\le a^*\ \text{in }\Omega,
		\qquad
		a(x)>0,
		\qquad
		a\in C^2(B_{\rho/2}(x)),
		\qquad
		|D^2a|\le\frac L\varsigma\ \text{in }B_{\rho/2}(x).
		\]
		Set
		\[
		\Lambda\coloneqq\frac L{a(x)},
		\qquad
		\mu\coloneqq\frac{a^*}{a(x)},
		\qquad
		c\coloneqq c^1+\frac{c^2}{a(x)},
		\]
		and assume that
		\[
		\Lambda\rho\le c_*,
		\qquad
		\Nn_{c^1}\le\Nn_c,
		\qquad
		\Nn_c^\sharp(\rho)\ge\varpi_0\Nn_c(\rho),
		\qquad
		\rho|\Psi_c'(\rho)|\ge g_0\Nn_c^\sharp(\rho).
		\]
		Then \(u\coloneqq a\,w_1+w_2\) satisfies
		\[
		\left|(-\Delta_p)^su(x)-a(x)^{p-1}\kappa\,\F[\Psi_c](\rho)\right|
		\le
		C\,a(x)^{p-1}
		\left(
		\mu^{p-1}(\Lambda\rho)^{\theta_1}
		+\rho^\theta
		\right)
		\rho^{-sp}\Nn_c(\rho)^{p-1}.
		\]
		In particular, if \(a(x)\ge a_*>0\) and \(L\rho\le c_*a_*\), then
		\[
		\left|(-\Delta_p)^su(x)-a(x)^{p-1}\kappa\,\F[\Psi_c](\rho)\right|
		\le
		C'\left((L\rho)^{\theta_1}+\rho^\theta\right)
		\rho^{-sp}\Nn_c(\rho)^{p-1}.
		\]
		The constants \(c_*\) and \(C\) depend only on \(N\), \(s\), \(p\), \(\Omega\), the exponents \(b_i\) and the parameters \(g_0\), \(M_0\), \(\varpi_0\), \(a^*\) and \(\varsigma\), and \(C'\) depends in addition on \(a_*\). None of them depends on \(c^1\), \(c^2\), \(x\) or \(a\).
	\end{prop}

	\begin{proof}
		Let \(W\coloneqq w_1+w_2/a(x)\), so that \(W=\Psi_c(d)\) in \(\Omega_{\delta_\Omega}\). For \(y\in\Omega\),
		\[
			u(x)-u(y)=a(x)\left[W(x)-W(y)+\tilde e(y)\right],\qquad \tilde e(y)=-\frac{(a(y)-a(x))\,w_1(y)}{a(x)},
		\]
		and the same identity holds with \(\tilde e=0\) for \(y\notin\Omega\). By \eqref{eq:homog},
		\[
			(-\Delta_p)^su(x)=a(x)^{p-1}\left[(-\Delta_p)^sW(x)+\mathcal D\right],
		\]
		where
		\[
			\mathcal D\coloneqq2\,\PV\!\int\left[J_p(W(x)-W(y)+\tilde e)-J_p(W(x)-W(y))\right]\frac{dy}{|x-y|^{N+sp}}.
		\]
		Proposition \ref{prop:dist} applies to \(W\), since \(W=\Psi_c(d)\) in \(\Omega_{\delta_\Omega}\) and 
		\[
			|W|\le|w_1|+|w_2|/a(x)\le C\sum_i|c_i| \quad \text{ in } \Omega\setminus\Omega_{\delta_\Omega}.
		\] 
		For the second term we use 
		\[
			\frac{|c^2_i|}{a(x)}\le|c_i|+|c^1_i|\quad\text{ and } \quad \Nn_{c^1}\le\Nn_c.
		\] 
		Moreover \(|w_1|\le C\Nn_{c^1}(d)\le C\Nn_c(d)\) in all of \(\Omega\). In \(\Omega\setminus\Omega_{\delta_\Omega}\) this uses \(\Nn_c(d)\ge\min\{1,\diam(\Omega)^{b_0}\}\sum|c_i|\). Hence, since \(|a(y)-a(x)|\le\min\{L|x-y|,2a^*\}\) and \(\mu\ge1\),
		\[
			|\tilde e(y)|\le C\mu\min\{\Lambda|x-y|,1\}\,\Nn_c(d(y)) .
		\]

		\medskip

		\noindent\emph{Local part.} Rescale as in Step 1 of the previous proof and let
		\[
			\hat e(z)\coloneqq\frac{\tilde e(x+\rho z)}{\Nn}.
		\]
		Since \(a(x+\rho z)-a(x)=O(L\rho)\), \(|\nabla w_1|\le C\Nn/\rho\) and \(|D^2w_1|\le C\Nn/\rho^2\) on \(B_{\rho/2}(x)\), differentiation of the product defining \(\tilde e\) gives
		\[
			\hat e(0)=0,
			\qquad
			\|\nabla\hat e\|_{L^\infty(B_{1/2})}
			+\|D^2\hat e\|_{L^\infty(B_{1/2})}
			\le C\left(\Lambda\rho+\frac{\Lambda\rho^2}{\varsigma}\right)
			\le C\Lambda\rho,
		\]
		because \(\rho\le\varsigma\). The constant part of \(\hat W\) cancels in all differences. By the nondegeneracy condition and \(\Nn^\sharp_c(\rho)\ge\varpi_0\Nn_c(\rho)\),
		\[
			|\nabla\hat W(0)|
			=\frac{\rho|\Psi_c'(\rho)|}{\Nn}
			\ge g_0\varpi_0.
		\]
		Moreover \(|\nabla\hat W(0)|\) and \(\|D^2\hat W\|_{L^\infty(B_{1/2})}\) are bounded by a constant depending only on the exponents. Choose \(c_*\) so small that, whenever \(\Lambda\rho\le c_*\),
		\[
			C\Lambda\rho\le1,
			\qquad
			C\Lambda\rho\le\frac12g_0\varpi_0.
		\]
		To match the sign in the definition of \(\mathcal D\), we apply Lemma \ref{lem:local} to
		\[
			F_1=\hat W-\hat e,
			\qquad
			F_2=\hat W.
		\]
		Indeed, since \(\hat e(0)=0\),
		\[
			F_1(0)-F_1(z)=\hat W(0)-\hat W(z)+\hat e(z).
		\]
		Both gradients at the origin are bounded below by \(g_0\varpi_0/2\), and the hypotheses of Lemma \ref{lem:local} hold with \(\varepsilon=C\Lambda\rho\). Hence the contribution of \(B_{\rho/2}(x)\) is bounded by
		\[
			C(\Lambda\rho)^{\kappa_1}\rho^{-sp}\Nn^{p-1}.
		\]
		When \(p\le2/(2-s)\), the restriction \(\Lambda\rho\le c_*\) is essential here: it prevents the perturbation from creating a critical point at which the principal value need not exist.

		\medskip

		\noindent\emph{Far part.} By \eqref{eq:Jp},
		\[
			|J_p(\mathcal A+e)-J_p(\mathcal A)|\le C|e|^{\kappa_0}(|\mathcal A|+|e|)^{p-1-\kappa_0}.
		\]
		Also \(|W(x)-W(y)|\le \Nn+\Nn_c(d(y))\), and \(|\tilde e|\le C\mu(\Nn+\Nn_c(d(y)))\), so that the right-hand side is at most
		\[
			C\mu^{p-1}\min\{\Lambda|x-y|,1\}^{\kappa_0}(\Nn+\Nn_c(d(y)))^{p-1}.
		\]
		After the scaling \(y=x+\rho z\), and with \(\hat d(z)=d(x+\rho z)/\rho\), the contribution is at most \(C\mu^{p-1}\rho^{-sp}\Nn^{p-1}\) times
		\[
			\int_{|z|\ge1/2}\min\{\Lambda\rho|z|,1\}^{\kappa_0}\max\{1,\hat d(z)^{b_0(p-1)}\}\frac{dz}{|z|^{N+sp}} .
		\]
		We claim that \(\int_{B_R}\max\{1,\hat d^{\,b_0(p-1)}\}\,dz\le CR^N\) for \(R\ge1\), with \(C\) independent of \(\rho\), where \(\hat d\) is extended by \(1\) outside the rescaled domain. Let \(\alpha_0\coloneqq b_0(p-1)\in(-1,0]\). Where \(d\ge\delta_\Omega\) we have \(\hat d\ge1\), so the integrand equals \(1\). In \(B_R\cap\{d(x+\rho z)<\delta_\Omega\}\) we have \(d(x+\rho z)\le\rho(1+R)\). As in the proof of Lemma \ref{lem:tail}, the coordinates \(y=z_0+t\nu(z_0)\) and the bound \(\mathcal H^{N-1}(\partial\Omega\cap B_{3\rho R}(x))\le C(\rho R)^{N-1}\) give
		\[
			\int_{B_R\cap\{d(x+\rho z)<\delta_\Omega\}}\hat d^{\,\alpha_0}\,dz
			=\rho^{-N-\alpha_0}\int_{B_{\rho R}(x)\cap\Omega_{\delta_\Omega}}d^{\alpha_0}\,dy
			\le C\rho^{-N-\alpha_0}(\rho R)^{N-1}\big(\rho(1+R)\big)^{1+\alpha_0}
			\le CR^N .
		\]
		This proves the claim. A dyadic decomposition then bounds the integral by
		\[
			C\sum_{j\ge0}\min\{\Lambda\rho2^j,1\}^{\kappa_0}2^{-jsp}
			\le C(\Lambda\rho)^{\min\{\kappa_0,sp\}}(1+|\log(\Lambda\rho)|),
		\]
		by Lemma \ref{lem:dyadic}. Here the \(j\)-th term comes from the annulus \(\{2^{j-1}\le|z|<2^j\}\), whose contribution is at most \(C2^{jN}2^{-j(N+sp)}\) times \(\min\{\Lambda\rho2^j,1\}^{\kappa_0}\) by the claim. So the far part is at most
		\[
			C\mu^{p-1}(\Lambda\rho)^{\min\{\kappa_0,sp\}}(1+|\log(\Lambda\rho)|)\rho^{-sp}\Nn^{p-1}.
		\]
		The factor \(\mu^{p-1}\) comes only from the bound on \(|\tilde e|\), and \(\Lambda\) enters only through \(\Lambda\rho\) in the dyadic sum. Neither depends on a lower bound for \(a(x)\), and this is what allows \(a(x)\) to be small in Lemma \ref{lem:sublocal}.
		Recalling the factor \(a(x)^{p-1}\) in front of \(\mathcal D\), we conclude with \(\theta_1\coloneqq\frac12\min\{\kappa_1,\kappa_0,sp\}\), where \(\kappa_1\) is the exponent of Lemma \ref{lem:local} under the nondegeneracy assumption, the factor \(\frac12\) absorbing the logarithm. The last statement follows from \(\Lambda\le L/a_*\) and \(\mu\le a^*/a_*\), which also give \(\Lambda\rho\le c_*\) when \(L\rho\le c_*a_*\).
	\end{proof}

	Proposition \ref{prop:product} is applied five times below, twice in Proposition \ref{prop:local}, once in Lemma \ref{lem:sublocal} and twice in Lemma \ref{lem:subsign}. To make these applications easy to check, we always verify its hypotheses in the same order.
	\begin{enumerate}[label=\textup{(V\arabic*)}]
		\item \label{V1} The coefficient. \(a(x)>0\) and \(|a|\le a^*\) in \(\Omega\).
		\item \label{V2} Regularity. \(a\) is \(L\)-Lipschitz in \(\Omega\), it is \(C^2\) in \(B_{\rho/2}(x)\) with \(|D^2a|\le L/\varsigma\) there, and \(\rho\le\varsigma\). We always take \(\varsigma=\eta\), the scale of the weights introduced in Section \ref{sec:exist}.
		\item \label{V3} Smallness. \(\Lambda\rho\le c_*\).
		\item \label{V4} The coefficient vectors. \(\Nn_{c^1}\le\Nn_c\) and \(\Nn_c^\sharp(\rho)\ge\varpi_0\Nn_c(\rho)\).
		\item  \label{V5} Nondegeneracy of \(\Psi_c\) at \(\rho\).
	\end{enumerate}
	After these checks we compute the sign of the main term with Lemma \ref{lem:fold}, and then we absorb the error. The constants of Proposition \ref{prop:product} do not depend on the size of \(c^1\) and \(c^2\), in particular on \(K_1\) or \(K_2\).

%=====================================================================
\section{Barriers with the exact rate \texorpdfstring{$d^{\bs}$}{d\^beta*}}\label{sec:barriers}

	From now on we fix
	\begin{equation}\label{eq:tau}
		\tau\in(\bs,0),\qquad \delta\coloneqq\tau-\bs<\theta,
	\end{equation}
	where \(\theta\) is given by \eqref{eq:theta} with \(b_0=\bs\). It depends only on \(s\) and \(p\), and we set
	\begin{equation}\label{eq:delta0}
		\delta_0\coloneqq\min\left\{\theta,|\bs|\right\} .
	\end{equation}
	This is the exponent in Theorem \ref{thm:B}. Sections \ref{sec:barriers} and \ref{sec:comp} and the case of constant data in Section \ref{sec:exist} use only \eqref{eq:tau}. A second restriction on \(\delta\), needed for variable data, is imposed at the beginning of Section \ref{sec:exist}.

\subsection{Profile functions}
	We use profiles that become constant away from \(\partial\Omega\), so that the exterior part of the operator dominates in the interior. Fix an integer \(k\ge3\) with \(k(p-1)>sp\), and \(r_0\in(0,\delta_\Omega)\). For \(b\in\{\bs,\tau\}\) choose \(\zeta_b\in C^2((0,\infty))\) such that
	\begin{itemize}
		\item \(\zeta_b(t)=t^b\) on \((0,\delta_\Omega]\).
		\item \(\zeta_b'<0\) on \((0,2\delta_\Omega)\).
		\item \(\zeta_b(t)=\zeta_b(2\delta_\Omega)+(2\delta_\Omega-t)^k\) on \([2\delta_\Omega-r_0,2\delta_\Omega]\), with the same \(r_0\) for both values of \(b\).
		\item \(\zeta_b\) is equal to a positive constant on \([2\delta_\Omega,\infty)\), so that \(\inf\zeta_b>0\).
	\end{itemize}
	Then \(\zeta_b\circ d\in C^2(\Omega)\): \(d\) is \(C^2\) where \(d<3\delta_\Omega\), and \(\zeta_b\circ d\) is constant elsewhere. The flatness of order \(k\) at the edge of the plateau guarantees that the operator is defined pointwise everywhere, also when \(p\le\frac2{2-s}\), see Lemma \ref{lem:core}.

	\medskip

	\begin{lema}[Interior estimate]\label{lem:core}
		Let \(Z\coloneqq(\zeta_{\bs}+\zeta_\tau)\circ d\) in \(\Omega\), \(Z=0\) outside, and
		\[
			c_{\rm ext}(x)=2\int_{\R^N\setminus\Omega}\frac{dy}{|x-y|^{N+sp}}\ \ge\ c_0\coloneqq\frac{2|S^{N-1}|}{sp}\,\diam(\Omega)^{-sp}\qquad(x\in\Omega).
		\]
		For every \(r\in(0,\delta_\Omega)\) there is \(C_r\) such that, for \(0<\varepsilon\le1\),
		\[
			\sup_{x\in\Omega,\ d(x)\ge r}\left|(-\Delta_p)^s(\chi_\Omega+\varepsilon Z)(x)-c_{\rm ext}(x)\right|\le C_r(\varepsilon+\varepsilon^{p-1}),
		\]
		where the principal value converges at every such \(x\).
	\end{lema}

	\begin{proof}
		The lower bound for \(c_{\rm ext}\) follows from \(\{|y-x|\ge\diam\Omega\}\subset\R^N\setminus\Omega\). Write \((-\Delta_p)^s(\chi_\Omega+\varepsilon Z)(x)\) as an exterior part plus an interior part.

		\medskip

		\noindent\emph{Exterior part.} It equals \((1+\varepsilon Z(x))^{p-1}c_{\rm ext}(x)\), which differs from \(c_{\rm ext}(x)\) by \(O(\varepsilon)\) uniformly on \(\{d\ge r\}\), since \(Z\) is bounded there.

		\medskip

		\noindent\emph{Interior part.} It equals
		\[
			\varepsilon^{p-1}\,2\PV\!\int_\Omega J_p(Z(x)-Z(y))|x-y|^{-N-sp}\,dy.
		\]
		The integral over \(\Omega\setminus B_{r/2}(x)\) is bounded because \(Z\in L^{p-1}(\Omega)\), which holds since \(\bs(p-1)>-1\). It remains to bound the integral over \(B_{r/2}(x)\) uniformly. Let \(t_x\coloneqq2\delta_\Omega-d(x)\). We distinguish three cases.

		\smallskip

		If \(t_x\ge r_0/4\) and \(d(x)\ge r\), then \(|\nabla Z|\ge g(r)>0\) and \(|D^2Z|\le C\) on \(B_{r'}(x)\) for a small \(r'=r'(r)\). Lemma \ref{lem:local}, with \(F_2\) the affine part of \(F_1\), whose integral vanishes by oddness, bounds the integral over \(B_{r'}(x)\). On the annulus \(B_{r/2}(x)\setminus B_{r'}(x)\) the function \(Z\) is \(C^2\) and bounded, so the integrand is bounded.

		\smallskip

		If \(0<t_x<r_0/4\), that is, near the edge of the plateau, then \(Z=\mathrm{const}+2(2\delta_\Omega-d)_+^k\) on \(B_{r_0/4}(x)\), with \(|\nabla Z(x)|=2kt_x^{k-1}\) and \(|D^2Z|\le Ct_x^{k-2}\) on \(B_{t_x/2}(x)\). The rescaling \(y=x+t_x w\) and Lemma \ref{lem:local} bound the integral over \(B_{t_x/2}(x)\) by \(Ct_x^{k(p-1)-sp}\le C\). On \(B_{r/2}(x)\setminus B_{t_x/2}(x)\) we use 
		\[
			|Z(x)-Z(y)|\le C(t_x+|x-y|)^{k-1}|x-y|\le C|x-y|^k \quad \text{ and } \quad  k(p-1)>sp.
		\]

		\smallskip

		Finally, if \(t_x\le0\), that is, on the plateau, the same bound \(|Z(x)-Z(y)|\le C|x-y|^k\) applies.
	\end{proof}

\subsection{Global barriers}

	We now build barriers with the exact rate \(d^{\bs}\) in the whole of \(\Omega\). We start with a subsolution, which is supported near \(\partial\Omega\).

	\medskip

	\begin{prop}[Global subsolution]\label{prop:sub}
		There is \(A_0\ge1\) such that, for every \(A\ge A_0\), the function
		\[
			U\coloneqq
			\begin{cases}
				(d^{\bs}-Ad^\tau)_+ & \text{in }\Omega_{\delta_\Omega},\\
				0 & \text{elsewhere},
			\end{cases}
		\]
		is a weak subsolution in \(\Omega\). Moreover \(U=0\) on \(\{d\ge A^{-1/\delta}\}\), and
		\[
			d^{\bs}(1-Ad^{\delta})\le U\le d^{\bs}\qquad\text{in }\Omega_{\delta_\Omega}.
		\]
	\end{prop}

	\begin{proof}
		\noindent\emph{Points where \(U(x)=0\).} Here \(U\) need not be \(C^2\) near \(x\), and we verify the viscosity inequality directly. Let \(\varphi\) touch \(U\) from above at \(x\) in \(B_r(x)\), and let \(\varphi_r=\varphi\) in \(B_r(x)\) and \(\varphi_r=U\) outside. Then \(\varphi_r(x)=0\) and \(\varphi_r\ge U\ge0\), so \(\varphi_r(x)-\varphi_r(y)\le0\) for every \(y\), and \((-\Delta_p)^s\varphi_r(x)\le0\).

		\medskip

		\noindent\emph{Points where \(U(x)>0\).} Then \(\rho=d(x)<A^{-1/\delta}\), that is, \(\varepsilon\coloneqq A\rho^\delta<1\). Let
		\[
			\tilde U\coloneqq(d^{\bs}-Ad^\tau)\chi_{\Omega_{\delta_\Omega}}.
		\]
		Since \(\tilde U\le U\) with equality at \(x\), we have \((-\Delta_p)^sU(x)\le(-\Delta_p)^s\tilde U(x)\). We apply Proposition \ref{prop:dist} with \(c=(1,-A)\), exponents \((\bs,\tau)\), \(M_0=0\) and \(g_0=\delta/2\). The nondegeneracy holds because
		\[
			\rho|\Psi'(\rho)|=|\bs|\rho^{\bs}-A|\tau|\rho^\tau\ge(|\bs|-|\tau|)\rho^{\bs}=\delta\rho^{\bs}\ge\tfrac\delta2\Nn(\rho),
		\]
		using \(A\rho^\tau=\varepsilon\rho^{\bs}\le\rho^{\bs}\) and \(\Nn(\rho)\le2\rho^{\bs}\). By \eqref{eq:scaling} and Lemma \ref{lem:fold}(b),
		\[
			(-\Delta_p)^s\tilde U(x)\le\kappa\rho^{-sp}\Nn^{p-1}\left(-c_-\frac\varepsilon{1+\varepsilon}+C\rho^\theta\right)\le\kappa\rho^{-sp}\Nn^{p-1}\left(-\frac{c_-}2\rho^\delta+C\rho^\theta\right),
		\]
		where we used \(A\ge1\). Since \(\delta<\theta\), we can fix \(\rho_1\in(0,\rho_0]\), depending only on \(N,s,p,\Omega\), such that \(C\rho^\theta\le\frac14\min\{c_+,c_-\}\rho^\delta\) for \(\rho<\rho_1\), where \(C\) is the larger of the constants of Proposition \ref{prop:dist} for this proof and for the next one. Then the right-hand side is negative for \(\rho<\rho_1\). Take \(A_0=\max\{1,\rho_1^{-\delta}\}\). Then \(U\) is a viscosity subsolution, hence a weak subsolution by (\hyperref[F2]{F2}).
	\end{proof}

	For the supersolution we add a large constant \(A\) on \(\Omega\).

	\medskip

	\begin{prop}[Global supersolution]\label{prop:super}
		There is \(A_1\ge A_0\) such that, for every \(A\ge A_1\), the function
		\[
			V\coloneqq
			\begin{cases}
				A+(\zeta_{\bs}+\zeta_\tau)\circ d & \text{in }\Omega,\\
				0 & \text{in }\R^N\setminus\Omega,
			\end{cases}
		\]
		satisfies \((-\Delta_p)^sV>0\) pointwise in \(\Omega\). In particular \(V\) is a weak supersolution. Moreover \(V=d^{\bs}+d^\tau+A\) in \(\Omega_{\delta_\Omega}\), so that
		\[
			1\le d^{-\bs}V\le1+(1+A)d^{\delta}\qquad\text{in }\Omega_{\delta_\Omega}.
		\]
	\end{prop}

	\begin{proof}
		Let \(\rho_1\) be as in the previous proof.

		\medskip

		\noindent\emph{Boundary layer, \(d(x)<\rho_1\).} Apply Proposition \ref{prop:dist} with \(c=(1,1,A)\), exponents \((\bs,\tau,0)\), \(g_0=|\tau|\) and \(M_0=C(\delta_\Omega)\). This choice of \(g_0\) is allowed because all coefficients are positive, so 
		\[
			\rho|\Psi'|=|\bs|\rho^{\bs}+|\tau|\rho^\tau\ge|\tau|\Nn^\sharp.
		\] 
		Write
		\[
			\hat c=\frac{(\rho^{\bs},\rho^\tau,A)}{\Nn(\rho)} .
		\]
		Factoring out \(\hat c_0^{p-1}\), Lemma \ref{lem:fold}(a) gives \(\F[\Psi_{\hat c}](1)\ge c_+(\hat c_1+\hat c_2)\). For \(\rho\le1\),
		\[
			\hat c_1+\hat c_2=\frac{\rho^\tau+A}{\rho^{\bs}+\rho^\tau+A}\ \ge\ \frac{\rho^\tau}{\rho^{\bs}+\rho^\tau}\ \ge\ \frac{\rho^\delta}2 .
		\]
		Hence
		\[
			(-\Delta_p)^sV(x)\ge\kappa\rho^{-sp}\Nn^{p-1}\left(\frac{c_+}2\rho^\delta-C\rho^\theta\right)>0,
		\]
		uniformly in \(A\ge1\).

		\medskip

		\noindent\emph{Interior, \(d(x)\ge\rho_1\).} Here \(V=A(\chi_\Omega+A^{-1}Z)\). By \eqref{eq:homog} and Lemma \ref{lem:core},
		\[
			(-\Delta_p)^sV(x)\ge A^{p-1}\left(c_0-C_{\rho_1}(A^{-1}+A^{1-p})\right)>0
		\]
		for \(A\ge A_1\).

		\smallskip

		The pointwise operator is defined everywhere, so (\hyperref[F2]{F2}) applies. The last assertion follows from \(V=d^{\bs}(1+d^\delta+Ad^{-\bs})\) and \(d^{-\bs}\le d^{\delta}\), which holds because \(\delta\le|\bs|\) and \(d\le1\).
	\end{proof}

	We compare these barriers with those of \cite{DQTH}.

	\medskip

	\begin{remark}
		Both barriers vanish outside \(\Omega\), belong to \(\Lt\) because \(\bs(p-1)>-1\), and satisfy \(U\le d^{\bs}\le V\) in \(\Omega_{\delta_\Omega}\). In the linear setting of \cite{DQTH} the role of the term \(A\) is played by \(C_2w_2\), where \(w_2\) solves \(\mathcal M^+w_2\le-d^{\tau-2s}\). Here \(A\) is a \emph{constant on \(\Omega\)}, and its effect on the boundary layer is controlled by Lemma \ref{lem:fold} with the exponent \(b=0\), which is exactly the borderline case of \eqref{eq:keyineq}.
	\end{remark}

%=====================================================================
\section{Comparison of large solutions and rigidity}\label{sec:comp}

	In this section we prove a comparison principle for large solutions, and then Theorem \ref{thm:rigidity}. The difficulty is that large solutions do not belong to \(W^{s,p}(\R^N)\). Indeed, let \(u\) vanish outside \(\Omega\) and satisfy \(|u|\ge c\,d^{\bs}\) near \(\partial\Omega\). For \(x\in\Omega\) close to \(\partial\Omega\),
	\[
		\int_{\R^N\setminus\Omega}\frac{|u(x)-u(y)|^p}{|x-y|^{N+sp}}\,dy=|u(x)|^p\int_{\R^N\setminus\Omega}\frac{dy}{|x-y|^{N+sp}}\ge c\,d(x)^{\bs p-sp},
	\]
	and \(d^{\bs p-sp}\) is not integrable near \(\partial\Omega\), because \(\bs<s-\frac1p\). If \(sp\ge1\) this follows from \(\bs<0\le\frac{sp-1}p\). If \(sp<1\) it follows from \(\bs<\frac{sp-1}{p-1}<\frac{sp-1}p\). So the comparison principle (\hyperref[F1]{F1}) cannot be applied directly on \(\Omega\), and we reduce everything to compact subsets of \(\Omega\) by a scaling argument.

	\medskip

	\begin{prop}[Comparison]\label{prop:compLarge}
		Let \(u,v\in W^{s,p}_{loc}(\Omega)\cap\Lt\) be, respectively, a weak subsolution and a weak supersolution in \(\Omega\), with \(u\le0\le v\) in \(\R^N\setminus\Omega\). Assume there is \(h\in C(\partial\Omega)\) with \(\min h>0\) such that, for every \(x_0\in\partial\Omega\),
		\[
			\limsup_{x\to x_0}d(x)^{-\bs}u(x)\ \le\ h(x_0)\ \le\ \liminf_{x\to x_0}d(x)^{-\bs}v(x).
		\]
		Then \(u\le v\) in \(\Omega\).
	\end{prop}

	\begin{proof}
		Fix \(\lambda>1\) and set \(\mu\coloneqq\frac{(\lambda-1)\min h}{2(\lambda+1)}\). By compactness of \(\partial\Omega\) and continuity of \(h\) there is \(\varepsilon>0\) such that
		\[
			d^{-\bs}u\le h\circ\proj+\mu\quad\text{and}\quad d^{-\bs}v\ge h\circ\proj-\mu\qquad\text{in }\Omega_\varepsilon .
		\]
		This follows by contradiction, using a sequence \(x_k\to\partial\Omega\). Then, in \(\Omega_\varepsilon\),
		\[
			u-\lambda v\le d^{\bs}\left((1-\lambda)h\circ\proj+(1+\lambda)\mu\right)\le-\tfrac{\lambda-1}2\,\min h\ d^{\bs}<0 .
		\]
		By \eqref{eq:homog}, \(\lambda v\) is a weak supersolution. Thus \(u\le\lambda v\) in \(\R^N\setminus D\), where \(D=\{d>\varepsilon\}\subset\subset\Omega\). This exterior ordering includes the boundary layer \(\Omega_\varepsilon\), where \(u\) and \(v\) may blow up, and it is the reason why no global finite energy is needed. Decreasing \(\varepsilon\) if necessary, we may assume \(\varepsilon<\delta_\Omega\). Then \(D\) and \(D'\coloneqq\{d>\varepsilon/2\}\) are bounded open sets with \(C^2\) boundary, \(D\subset\subset D'\subset\subset\Omega\), and \(u,v\in W^{s,p}(D')\) by the definition of \(W^{s,p}_{loc}(\Omega)\). Therefore (\hyperref[F1]{F1}) gives \(u\le\lambda v\) in \(D\). Hence \(u\le\lambda v\) everywhere, and we let \(\lambda\downarrow1\).
	\end{proof}

	The proof above rests on a scaling argument, which we now comment on.

	\medskip

	\begin{remark}
		This kind of scaling argument is classical in the theory of large solutions of local equations, see for instance \cite{BMar,MV}. The only property it uses is \(\min h>0\), which makes \((\lambda-1)h\,d^{\bs}\) dominate the error near \(\partial\Omega\). If \(h\) vanishes somewhere, the traces of \(u\) and \(\lambda v\) may coincide there, and the argument gives no information about the order between \(u\) and \(v\).
	\end{remark}

	\begin{proof}[Proof of Theorem \ref{thm:rigidity}]
		Let \(V\) be the supersolution of Proposition \ref{prop:super} and \(\varepsilon>0\). Since \(V\ge d^{\bs}\) near \(\partial\Omega\), the hypothesis gives
		\[
			u-\varepsilon V\le d^{\bs}(o(1)-\varepsilon)\to-\infty\qquad\text{as }d\to0 .
		\]
		As in the proof of Proposition \ref{prop:compLarge}, \(u\le\varepsilon V\) in \(\Omega\). Letting \(\varepsilon\to0\), and using that \(V\) is locally bounded in \(\Omega\), we get \(u\le0\).

		\smallskip

		For a solution with \(u=o(d^{\bs})\), apply this to \(u\) and \(-u\). A bounded solution satisfies \(u=O(1)=o(d^{\bs})\) because \(\bs<0\).
	\end{proof}

	As a first consequence we obtain uniqueness for positive data.

	\medskip

	\begin{cor}[Uniqueness]\label{cor:uniq}
		For each \(h\in C(\partial\Omega)\) with \(\min h>0\) there is at most one weak solution of \eqref{eq:mainproblem}.
	\end{cor}

	\begin{proof}
		Apply Proposition \ref{prop:compLarge} twice.
	\end{proof}

%=====================================================================
\section{Existence}\label{sec:exist}

	In this section we prove Theorem \ref{thm:B}, first for constant data and then for general positive data, and then Theorem \ref{thm:exist}.

\subsection{Constant data}

	For constant data the barriers of Section \ref{sec:barriers} are enough.

	\medskip

	\begin{prop}\label{teo:const}
		There is a weak solution \(u_1\in W^{s,p}_{loc}(\Omega)\cap C(\Omega)\cap\Lt\) of \eqref{eq:mainproblem} with \(h\equiv1\). It satisfies
		\[
			U\le u_1\le V\qquad\text{and}\qquad 1-A\,d^{\delta}\le d^{-\bs}u_1\le1+(1+A)\,d^{\delta}\quad\text{in }\Omega_{\delta_\Omega},
		\]
		and \(u_1>0\) in \(\Omega\). For \(\lambda\in\R\), \(\lambda u_1\) is the unique solution with \(\lim d^{-\bs}u=\lambda\).
	\end{prop}

	\begin{proof}
		Let \(D_k\coloneqq\{d>1/k\}\), which is a \(C^2\) domain for \(k\) large, and let \(u_k\) be the weak solution of \((-\Delta_p)^su_k=0\) in \(D_k\) with \(u_k=V\) in \(\R^N\setminus D_k\), given by (\hyperref[F3]{F3}). Since \(V\) is \(C^2\) near \(\partial D_k\) and \(V\in\Lt\), (\hyperref[F3]{F3}) applies.

		\medskip

		\noindent\emph{Ordering.} We have \(U\le u_k\le V\) in \(D_k\): \(U\) and \(V\) are a sub- and a supersolution in \(\Omega\supset\supset D_k\), and \(U\le V=u_k\) off \(D_k\), so (\hyperref[F1]{F1}) applies. Moreover \(u_{k+1}\le u_k\): both are solutions in \(D_k\), and off \(D_k\) we have \(u_{k+1}\le V=u_k\).

		\medskip

		\noindent\emph{Limit.} So \(u_k\downarrow u_1\) pointwise in \(\Omega\), with \(U\le u_1\le V\). The functions \(u_k\) are locally uniformly bounded, and \(|u_k|\le V+|U|\le Cd_+^{\bs}\). Hence Lemma \ref{lem:tail} gives uniformly bounded tails. By (\hyperref[F4]{F4}), with the majorant \(Cd_+^{\bs}\), which belongs to \(\Lt\) by Lemma \ref{lem:tail}, \(u_1\) is a locally H\"older continuous weak solution in \(\Omega\), and \(u_1=0\) outside \(\Omega\).

		\medskip

		\noindent\emph{Boundary behaviour.} The two-sided bounds for \(d^{-\bs}u_1\) follow from Propositions \ref{prop:sub} and \ref{prop:super}.

		\medskip

		\noindent\emph{Positivity, uniqueness, scaling.} Positivity follows from \(u_1\ge U\ge0\), \(u_1\not\equiv0\), and 
		(\hyperref[F5]{F5}). For \(\lambda>0\), uniqueness is Corollary \ref{cor:uniq}, and \(\lambda u_1\) is a solution by \eqref{eq:homog}. The case \(\lambda<0\) follows by oddness, and \(\lambda=0\) by Theorem \ref{thm:rigidity}.
	\end{proof}

\subsection{Weights and local barriers}
	Let now \(h\in C(\partial\Omega)\), \(h_-=\min h>0\), \(h^+=\max h\), and let \(\omega_h\) be a modulus of continuity of \(h\). We fix \(A\ge A_1\), so that \(U\) and \(V\) are available. From now on we assume, in addition to \eqref{eq:tau}, that
	\begin{equation}\label{eq:tau2}
		\delta<\frac{\theta_1}{p+2},
	\end{equation}
	where \(\theta_1\) is given by Proposition \ref{prop:product} with \(b_0=\bs\). It depends only on \(s\) and \(p\).

	 In \cite{DQTH}, following \cite{CDLP}, the barriers are
	\[
		\left(h(y)+\omega_h(\eta)+\tfrac{\omega_h(\eta)}\eta|x-y|\right)d^{s-1}+C_2^\eta w_2 ,
	\]
	and the interior is again controlled by the superposition with \(w_2\). We replace the superposition by a cut-off with a global barrier, which confines the weighted barrier to the boundary layer.

	Given \(x_0\in\partial\Omega\) and \(\varepsilon\in(0,h_-/4)\), choose \(\eta\in(0,\rho_0]\) with \(\omega_h(\eta)\le\varepsilon/4\), and set
	\[
		\phi(x)\coloneqq\sqrt{|x-x_0|^2+\eta^2}-\eta,\qquad L\coloneqq\frac{h^++2\varepsilon}{(\sqrt2-1)\eta},\qquad a_\pm(x)\coloneqq h(x_0)\pm\left(\varepsilon+L\phi(x)\right).
	\]
	Note that \(\eta\) and \(L\) depend on \(\varepsilon\) and \(\omega_h\) but not on \(x_0\). Since \(\phi\) is \(1\)-Lipschitz, \(|D^2\phi|\le1/\eta\), and \(\phi\ge(\sqrt2-1)\eta\) when \(|x-x_0|\ge\eta\), we obtain:
	\begin{enumerate}[label=\textup{(W\arabic*)}]
		\item \label{W1} \(a_+(z)\ge h(z)+\frac34\varepsilon\) and \(a_-(z)\le h(z)-\frac34\varepsilon\) for every \(z\in\partial\Omega\).
		\item \label{W2} if \(a_+(x)<h^++\varepsilon\) or \(a_-(x)>0\), then \(|x-x_0|<\eta\).
		\item \label{W3} \(a_\pm\) are \(L\)-Lipschitz, and \(|D^2a_\pm|\le L/\eta\).
		\item \label{W4} \(a_+(x)\ge a_+(\proj(x))-Ld(x)\) and \(a_-(x)\le a_-(\proj(x))+Ld(x)\) in \(\Omega_{\delta_\Omega}\).
	\end{enumerate}
	For  (\hyperref[W1]{W1}): if \(|z-x_0|\le\eta\) then \(|h(z)-h(x_0)|\le\varepsilon/4\). Otherwise \(|a_\pm(z)-h(x_0)|\ge h^++2\varepsilon\).

	We can now define the local barriers.

	\medskip

	\begin{prop}[Local barriers]\label{prop:local}
		There are \(d_*,K_1,K_2>0\), depending on \(\varepsilon,h,\Omega,N,s,p\) but not on \(x_0\), such that the functions
		\[
			W_+=\min\left\{\tilde V,\ (h^++\varepsilon)V\right\},\qquad \tilde V=a_+V+K_1\,\zeta_\tau(d),
		\]
		\[
			W_-=\max\left\{\tilde U,\ (h_--\varepsilon)U\right\},\qquad \tilde U=
			\begin{cases}
				\left[(a_-)_+\,U-K_2d^\tau\right]_+ & \text{in }\Omega_{\delta_\Omega},\\
				0 & \text{elsewhere},
			\end{cases}
		\]
		extended by \(0\) outside \(\Omega\), are, respectively, a weak supersolution and a weak subsolution in \(\Omega\). Moreover:
		\begin{enumerate}[label=\textup{(\alph*)}]
			\item \(\displaystyle\limsup_{x\to x_0}d^{-\bs}W_+\le h(x_0)+\varepsilon\) and \(\displaystyle\liminf_{x\to x_0}d^{-\bs}W_-\ge h(x_0)-\varepsilon\).
			\item \(W_-\le(h\circ\proj-\frac\varepsilon2)d^{\bs}\) and \(W_+\ge(h\circ\proj+\frac\varepsilon2)d^{\bs}\) in \(\Omega_{r_\varepsilon}\), where \(r_\varepsilon=\min\{\frac\varepsilon{4L},\delta_\Omega\}\).
		\end{enumerate}
	\end{prop}

	The constants depend on \(h\) only through \(h_-\), \(h^+\) and \(\omega_h\). The uniformity in \(x_0\) is what gives a uniform boundary trace in the proof of Theorem \ref{thm:B}.

	\begin{proof}
		Let \(c_\pm\) be the constants of Lemma \ref{lem:fold}, and let \(C\) be the constant \(C'\) in the last statement of Proposition \ref{prop:product} for the exponents \((\bs,\tau,0)\), with \(g_0=\min\{|\tau|,\delta/2\}\), \(\varpi_0=\frac1{1+A}\), \(a_*=\frac{h_-}2\), \(a^*=h^++\varepsilon+L\,\diam(\Omega)\) and \(\varsigma=\eta\).
		Choose \(d_*\le\min\{\rho_0,\eta,c_*a_*/L,h_-/(2L)\}\), with \(c_*\) the constant of Proposition \ref{prop:product}, so small that
		\begin{equation}\label{eq:dstar}
			C\left((L\rho)^{\theta_1}+\rho^\theta\right)\le\tfrac14\,a_*^{p-1}\kappa\,\min\{c_+,c_-\}\,\rho^\delta\qquad\text{for }\rho<d_* .
		\end{equation}
		This is possible by \eqref{eq:tau} and \eqref{eq:tau2}. Here \(C\) already contains the normalization of Proposition \ref{prop:product}. We keep the factor \(a_*^{p-1}\kappa\) explicit because the main term there is \(a(x)^{p-1}\kappa\F\) with \(a(x)\ge a_*\).

		\smallskip
		\medskip

		\noindent\emph{\(W_+\) is a supersolution.} The function \((h^++\varepsilon)V\) is a global supersolution by \eqref{eq:homog}. Let
		\[
			K_1\coloneqq(h^++\varepsilon)\sup_{\{d\ge d_*\}}V/\inf\zeta_\tau.
		\]
		Then \(\tilde V\ge K_1\zeta_\tau(d)\ge(h^++\varepsilon)V\) on \(\{d\ge d_*\}\), and by  (\hyperref[W2]{W2}) we also have \(\tilde V\ge a_+V\ge(h^++\varepsilon)V\) on \(\{|x-x_0|\ge\eta\}\). Thus
		\[
			\mathcal S_+\coloneqq\{\tilde V<(h^++\varepsilon)V\}\subset\{d<d_*\}\cap B_\eta(x_0).
		\]
		Let \(x\in\mathcal S_+\) and \(\rho=d(x)<d_*\). We apply Proposition \ref{prop:product} with \(a=a_+\), \(w_1=V\) and \(w_2=K_1\zeta_\tau(d)\), that is, \(c^1=(1,1,A)\), \(c^2=(0,K_1,0)\) and \(c=(1,1+K_1/a_+(x),A)\).

		\smallskip

		For (\hyperref[V1]{V1}), \(a_+(x)\ge h_->0\) and \(0<a_+\le a^*\) in \(\Omega\). For (\hyperref[V2]{V2}), \(a_+\) is smooth and \(L\)-Lipschitz, with \(|D^2a_+|\le L/\eta\) by (\hyperref[W3]{W3}), and \(\rho<d_*\le\eta\). For (\hyperref[V3]{V3}), \(a_+(x)\ge a_*\) and \(\rho<d_*\le c_*a_*/L\), so that \(\Lambda\rho\le c_*\). For (\hyperref[V4]{V4}), all coefficients are positive, so \(\Nn_{c^1}\le\Nn_c\), and for \(\rho\le1\)
		\[
			\frac{\Nn_c^\sharp(\rho)}{\Nn_c(\rho)}\ge\frac{\rho^{\bs}}{\rho^{\bs}+A}\ge\frac1{1+A}=\varpi_0 .
		\]
		For (\hyperref[V5]{V5}), all coefficients are positive, so \(\rho|\Psi_c'(\rho)|\ge|\tau|\Nn_c^\sharp(\rho)\) and the nondegeneracy holds with \(g_0\).

		\smallskip

		As in the proof of Proposition \ref{prop:super}, Lemma \ref{lem:fold}(a) gives
		\[
			\F[\Psi_{\hat c}](1)\ge c_+(1-\hat c_0)\ge\frac{c_+}2\rho^\delta.
		\]
		By the last statement of Proposition \ref{prop:product} and \eqref{eq:dstar},
		\[
			(-\Delta_p)^s\tilde V(x)\ge\kappa\rho^{-sp}\Nn^{p-1}\rho^\delta\,c_+\left(\frac{a_+(x)^{p-1}}2-\frac{a_*^{p-1}}4\right)>0 .
		\]

		\smallskip

		Now let \(x\in\Omega\) be arbitrary. If \(x\in\mathcal S_+\), then \(W_+(x)=\tilde V(x)\), and the branch \(\tilde V\) satisfies the pointwise inequality at \(x\). Otherwise \(W_+(x)=(h^++\varepsilon)V(x)\). This includes the tie points, and there we use the branch \((h^++\varepsilon)V\), which satisfies the pointwise inequality at every point of \(\Omega\) by Proposition \ref{prop:super}. In both cases, by (\hyperref[F2]{F2}), the active branch satisfies the viscosity inequality at \(x\). Both branches are of class \(C^2\) in \(\Omega\), hence locally Lipschitz, and (\hyperref[F6]{F6}) shows that \(W_+\) is a weak supersolution.

		\smallskip
		\medskip

		\noindent\emph{\(W_-\) is a subsolution.} The function \((h_--\varepsilon)U\) is a global subsolution. Let \(K_2\coloneqq h^+d_*^{-\delta}\). Since \((a_-)_+\le h^+\) on \(\Omega\) and \(U\le d^{\bs}\), for \(d\ge d_*\) we have
		\[
			(a_-)_+U-K_2d^\tau\le d^\tau\left(h^+d^{-\delta}-K_2\right)\le0 .
		\]
		On the other hand \(\tilde U=0\) where \(a_-\le0\), in particular outside \(B_\eta(x_0)\) by  (\hyperref[W2]{W2}). So \(\tilde U=0\) on \(\{d\ge d_*\}\cup(\Omega\setminus B_\eta(x_0))\), and \(\tilde U\) is locally Lipschitz in \(\Omega\).

		\smallskip

		Let \(x\) be a point where \(W_-(x)=\tilde U(x)>0\), and \(\rho=d(x)<d_*\). Then \(U(x)>0\) and
		\[
			a_-(x)U(x)>\tilde U(x)\ge(h_--\varepsilon)U(x),
		\]
		so \(a_-(x)>h_--\varepsilon\ge\frac34h_-\). Let
		\[
			\tilde U_0\coloneqq(a_-)_+\,w_1+w_2,\qquad w_1\coloneqq(d^{\bs}-Ad^\tau)\chi_{\Omega_{\delta_\Omega}},\qquad w_2\coloneqq-K_2d^\tau\chi_{\Omega_{\delta_\Omega}} .
		\]
		Since \(U\ge w_1\) and \((a_-)_+\ge0\), we have \(\tilde U\ge(a_-)_+U-K_2d^\tau\ge\tilde U_0\), with equality at \(x\). Hence \((-\Delta_p)^s\tilde U(x)\le(-\Delta_p)^s\tilde U_0(x)\).

		\smallskip

		We apply Proposition \ref{prop:product} to \(\tilde U_0\), with \(a=(a_-)_+\), so that \(c^1=(1,-A)\), \(c^2=(0,-K_2)\) and \(c=(1,-(A+K_2/a_-(x)))\).

		\smallskip

		For  (\hyperref[V1]{V1}), \(a(x)=a_-(x)>\frac34h_->0\) and \(0\le(a_-)_+\le h^+\le a^*\) in \(\Omega\). For  (\hyperref[V2]{V2}), \((a_-)_+\) is \(L\)-Lipschitz in \(\Omega\). Since \(a_-\) is \(L\)-Lipschitz, \(a_-(x)>\frac34h_-\) and \(\rho<d_*\le h_-/(2L)\), we have \(a_->\frac{h_-}2>0\) in \(B_{\rho/2}(x)\). Hence \((a_-)_+=a_-\) in this ball, so it is \(C^2\) there with \(|D^2a|\le L/\eta\) by  (\hyperref[W3]{W3}), and \(\rho<\eta\). For  (\hyperref[V3]{V3}), \(a(x)\ge a_*\) and \(\rho<c_*a_*/L\), so that \(\Lambda\rho\le c_*\). For  (\hyperref[V4]{V4}), the entries of \(c\) dominate those of \(c^1\) in absolute value, so \(\Nn_{c^1}\le\Nn_c\), and \(c\) has no constant term, so \(\Nn_c^\sharp=\Nn_c\). For  (\hyperref[V5]{V5}), \(\varepsilon_{\rm eff}\coloneqq(A+K_2/a_-(x))\rho^\delta<1\), because \(\tilde U_0(x)=\tilde U(x)>0\). As in the proof of Proposition \ref{prop:sub}, this gives the nondegeneracy with \(g_0\).

		\smallskip

		Lemma \ref{lem:fold}(b) gives
		\[
			\F[\Psi_{\hat c}](1)\le-c_-\frac{\varepsilon_{\rm eff}}{1+\varepsilon_{\rm eff}}\le-\frac{c_-}2\rho^\delta,
		\]
		since \(A\ge1\). By the last statement of Proposition \ref{prop:product} and \eqref{eq:dstar},
		\[
			(-\Delta_p)^s\tilde U_0(x)\le-\kappa\rho^{-sp}\Nn^{p-1}\rho^\delta\,c_-\left(\frac{a_-(x)^{p-1}}2-\frac{a_*^{p-1}}4\right)<0 .
		\]

		\smallskip

		Now let \(x\in\Omega\) be arbitrary. If \(W_-(x)=\tilde U(x)>0\), the branch \(\tilde U\) satisfies the pointwise inequality at \(x\), as we have just shown. Otherwise \(W_-(x)=(h_--\varepsilon)U(x)\ge\tilde U(x)\), and this includes the points where \(\tilde U(x)=0\). There we use the branch \((h_--\varepsilon)U\), which satisfies the subsolution inequality at every point of \(\Omega\) by Proposition \ref{prop:sub}. Both branches are locally Lipschitz in \(\Omega\), and (\hyperref[F6]{F6}) shows that \(W_-\) is a weak subsolution.

		\smallskip
		\medskip

		\noindent\emph{Proof of (a).} Near \(x_0\),
		\[
			d^{-\bs}\tilde V=a_+(1+d^\delta+Ad^{-\bs})+K_1d^{\delta}\to a_+(x_0)=h(x_0)+\varepsilon,
		\]
		and \(W_+\le\tilde V\). Similarly, near \(x_0\) we have \(a_->0\), \(U=d^{\bs}(1-Ad^\delta)\) and
		\[
			d^{-\bs}\tilde U=a_-(1-Ad^\delta)-K_2d^\delta\to a_-(x_0)=h(x_0)-\varepsilon>0,
		\]
		while \(W_-\ge\tilde U\).

		\smallskip
		\medskip

		\noindent\emph{Proof of (b).} In \(\Omega_{r_\varepsilon}\),  (\hyperref[W4]{W4}) and  (\hyperref[W1]{W1}) give
		\[
			a_+(x)\ge h(\proj(x))+\tfrac34\varepsilon-Ld(x)\ge h(\proj(x))+\tfrac\varepsilon2 ,
		\]
		and similarly \(a_-(x)\le h(\proj(x))-\frac\varepsilon2\). Since \(V\ge d^{\bs}\),
		\[
			W_+\ge\min\{a_+,h^++\varepsilon\}\,d^{\bs}\ge\left(h(\proj(x))+\tfrac\varepsilon2\right)d^{\bs}.
		\]
		Also
		\[
			\tilde U\le(a_-)_+U\le(h\circ\proj-\frac\varepsilon2)_+d^{\bs}=(h\circ\proj-\frac\varepsilon2)d^{\bs}
		\]
		because \(h\ge h_->\varepsilon\), and \((h_--\varepsilon)U\le(h\circ\proj-\varepsilon)d^{\bs}\).
	\end{proof}

\subsection{Positive data}
	With the local barriers at hand we can treat general positive data.

	\begin{proof}[Proof of Theorem \ref{thm:B}]
		Uniqueness is Corollary \ref{cor:uniq}, and the case of constant \(h\) is Proposition \ref{teo:const}. Since \(u_1\) does not depend on \(\tau\), applying Proposition \ref{teo:const} with \(\tau=\bs+\delta\) for each \(\delta\in(0,\delta_0)\) gives the estimate of Theorem \ref{thm:B} for every such \(\delta\). This uses only \eqref{eq:tau}, and the rest of the proof uses a fixed \(\tau\) that satisfies also \eqref{eq:tau2}. Let \(h\in C(\partial\Omega)\) with \(h_-=\min h>0\).

		\medskip

		\noindent\emph{Approximate problems.} Let \(h_k\) be Lipschitz on \(\partial\Omega\) with \(\|h_k-h\|_\infty\le1/k\), and let
		\[
			g_k=(h_k\circ\proj)\,d^{\bs}\ \text{ in }\Omega_{\delta_\Omega},\qquad g_k=0\ \text{ in }\R^N\setminus\Omega ,
		\]
		and \(g_k\) is extended to a locally Lipschitz function in \(\Omega\). Only its values in \(\Omega_{\delta_\Omega}\) matter below. Since \(\proj\in C^1(\Omega_{\delta_\Omega})\), \(g_k\) is locally Lipschitz near \(\overline{D_k}\), where \(D_k=\{d>1/k\}\). Also \(g_k\in\Lt\). For \(k\) large, \(\Omega\setminus D_k\subset\Omega_{\delta_\Omega}\), and we let \(u_k\) be the solution given by (\hyperref[F3]{F3}) in \(D_k\) with datum \(g_k\).

		\medskip

		\noindent\emph{Global bounds.} For \(k\ge2/h_-\), on \(\Omega\setminus D_k\),
		\[
			\tfrac{h_-}2U\le\tfrac{h_-}2d^{\bs}\le g_k\le(h^++1)d^{\bs}\le(h^++1)V .
		\]
		By (\hyperref[F1]{F1}), \(\frac{h_-}2U\le u_k\le(h^++1)V\) in \(\Omega\).

		\medskip

		\noindent\emph{Local bounds.} Fix \(x_0\in\partial\Omega\) and \(\varepsilon\in(0,h_-/4)\), and let \(k>\max\{1/r_\varepsilon,2/\varepsilon\}\). On \(\Omega\setminus D_k\subset\Omega_{r_\varepsilon}\), Proposition \ref{prop:local}(b) and \(|h_k-h|\le\varepsilon/2\) give
		\[
			W_-\le(h\circ\proj-\tfrac\varepsilon2)d^{\bs}\le g_k\le(h\circ\proj+\tfrac\varepsilon2)d^{\bs}\le W_+ .
		\]
		Hence \(W_-\le u_k\le W_+\) in \(D_k\) by (\hyperref[F1]{F1}).

		\medskip

		\noindent\emph{Passage to the limit.} The global bounds give \(|u_k|\le Cd_+^{\bs}\), hence local uniform bounds and, by Lemma \ref{lem:tail}, uniformly bounded tails. 
		By (\hyperref[F4]{F4}), with the majorant \(Cd_+^{\bs}\in\Lt\), and Arzel\`a--Ascoli, a subsequence converges locally uniformly in \(\Omega\) to a weak solution \(u\), with \(u=0\) outside \(\Omega\). The limit inherits \(\frac{h_-}2U\le u\le(h^++1)V\) and \(W_-\le u\le W_+\) for every \(x_0\) and \(\varepsilon\). Proposition \ref{prop:local}(a) then gives
		\[
			h(x_0)-\varepsilon\le\liminf_{x\to x_0}d^{-\bs}u\le\limsup_{x\to x_0}d^{-\bs}u\le h(x_0)+\varepsilon .
		\]
		Since \(\varepsilon\) is arbitrary, \(d^{-\bs}u\to h(x_0)\). By uniqueness the whole sequence converges.

		\medskip

		\noindent\emph{Uniformity and positivity.} The limit is automatically uniform: the function \(d^{-\bs}u-h\circ\proj\), extended by \(0\) on \(\partial\Omega\), is continuous on \(\overline{\Omega_{r}}\) for \(r\) small, hence \(\sup\limits_{\Omega_r}|d^{-\bs}u-h\circ\proj|\to0\) as \(r\to0\). Positivity follows from \(u\ge\frac{h_-}2U\) and (\hyperref[F5]{F5}).
	\end{proof}

\subsection{Nonnegative data}
	When \(h\ge0\) vanishes somewhere, Proposition \ref{prop:compLarge} gives no uniqueness. However, we can still obtain a solution, and in fact the largest one, as the limit of the solutions with data \(h+\frac1n\). This is the first part of Theorem \ref{thm:exist}.

	The only new ingredient in the proof is a local subsolution which does not use \(\min h>0\). In Proposition \ref{prop:local} the maximum with \((h_--\varepsilon)U\) was used to keep the weight away from zero. Without it, the weight may be small where the barrier is positive, but not too small, and the general form of Proposition \ref{prop:product} is enough.

	\medskip

	\begin{lema}\label{lem:sublocal}
		Let \(h\in C(\partial\Omega)\), \(h\ge0\), \(x_0\in\partial\Omega\) with \(h(x_0)>0\), and \(\varepsilon\in(0,\frac14h(x_0))\). Let \(\eta,L,\phi\) and \(a_-\) be as in the construction preceding Proposition \ref{prop:local}. That construction, and  (\hyperref[W1]{W1})-- (\hyperref[W3]{W3}), use only \(\varepsilon>0\) and not the restriction \(\varepsilon<\frac14h_-\). Let
		\[
			\tilde U\coloneqq
			\begin{cases}
				\left[(a_-)_+\,U-K_2d^\tau\right]_+ & \text{in }\Omega_{\delta_\Omega},\\
				0 & \text{elsewhere},
			\end{cases}
			\qquad K_2=h^+d_*^{-\delta}.
		\]
		If \(d_*\in(0,\min\{\rho_0,\eta\}]\) is small enough, depending on \(\varepsilon,h,\Omega,N,s,p\) but not on \(x_0\), then \(\tilde U\) is a weak subsolution in \(\Omega\). Moreover \(\limsup\limits_{x\to z}d^{-\bs}\tilde U(x)\le h(z)\) for every \(z\in\partial\Omega\), and 
		\(\lim\limits_{x\to x_0}d^{-\bs}\tilde U(x)=h(x_0)-\varepsilon\).
	\end{lema}

	\begin{proof}
		As in the proof of Proposition \ref{prop:local}, \(\tilde U=0\) on \(\{d\ge d_*\}\) and outside \(B_\eta(x_0)\), and \(\tilde U\) is locally Lipschitz in \(\Omega\). Since \(\tilde U\ge0\) in \(\R^N\), the subsolution inequality holds at every point where \(\tilde U\) vanishes, because there \(\tilde U(x)-\tilde U(y)\le0\) for all \(y\).

		\smallskip

		Let \(x\) be a point with \(\tilde U(x)>0\), and \(\rho=d(x)<d_*\). Then \(U(x)>0\), \(a_-(x)>0\), and, since \(U\le d^{\bs}\),
		\begin{equation}\label{eq:smallweight}
			a_-(x)\,\rho^{\bs}\ \ge\ a_-(x)U(x)\ >\ K_2\rho^\tau,\qquad\text{that is,}\qquad a_-(x)>K_2\rho^\delta .
		\end{equation}
		As in Proposition \ref{prop:local}, \(\tilde U\ge\tilde U_0\coloneqq(a_-)_+w_1+w_2\), with \(w_1=(d^{\bs}-Ad^\tau)\chi_{\Omega_{\delta_\Omega}}\) and \(w_2=-K_2d^\tau\chi_{\Omega_{\delta_\Omega}}\), and equality holds at \(x\). Hence \((-\Delta_p)^s\tilde U(x)\le(-\Delta_p)^s\tilde U_0(x)\). We apply Proposition \ref{prop:product} to \(\tilde U_0\), with \(a=(a_-)_+\), \(a^*=h^+\), \(c^1=(1,-A)\), \(c^2=(0,-K_2)\) and \(c=(1,-(A+K_2/a_-(x)))\).

		\smallskip

		For  (\hyperref[V1]{V1}), \(a(x)=a_-(x)>0\) and \(0\le(a_-)_+\le h^+\) in \(\Omega\). For  (\hyperref[V2]{V2}), \((a_-)_+\) is \(L\)-Lipschitz in \(\Omega\). Since \(a_-\) is \(L\)-Lipschitz, \eqref{eq:smallweight} gives \(a_->K_2\rho^\delta-L\rho/2\) in \(B_{\rho/2}(x)\), and this is positive as soon as \(L\rho^{1-\delta}<2K_2\). This holds if \(d_*\) is small, because \(K_2=h^+d_*^{-\delta}\) increases as \(d_*\) decreases. Hence \((a_-)_+=a_-\) in \(B_{\rho/2}(x)\), so it is \(C^2\) there with \(|D^2a|\le L/\eta\) by  (\hyperref[W3]{W3}), and \(\rho<d_*\le\eta\). For  (\hyperref[V3]{V3}), \eqref{eq:smallweight} gives
		\[
			\Lambda\rho=\frac{L\rho}{a_-(x)}\le\frac L{K_2}\rho^{1-\delta},\qquad \mu=\frac{h^+}{a_-(x)}\le\frac{h^+}{K_2}\rho^{-\delta},
		\]
		so \(\Lambda\rho\le c_*\) for \(d_*\) small. For  (\hyperref[V4]{V4}), \(\Nn_{c^1}\le\Nn_c\), and \(c\) has no constant term, so \(\varpi_0=1\). For  (\hyperref[V5]{V5}), \(\varepsilon_{\rm eff}\coloneqq(A+K_2/a_-(x))\rho^\delta<1\) because \(\tilde U_0(x)>0\), and the nondegeneracy holds with \(g_0=\delta/2\), as in the proof of Proposition \ref{prop:sub}.

		\smallskip

		Since \(a(x)\) may be small, we use the general form of Proposition \ref{prop:product}. Its error term is at most
		\[
			C\,a_-(x)^{p-1}\left(\left(\frac{h^+}{K_2}\right)^{p-1}\left(\frac L{K_2}\right)^{\theta_1}\rho^{(1-\delta)\theta_1-(p-1)\delta}+\rho^\theta\right)\rho^{-sp}\Nn_c(\rho)^{p-1}.
		\]
		Both factors in front of the first power of \(\rho\) do not increase as \(d_*\) decreases. On the other hand, Lemma \ref{lem:fold}(b) gives
		\[
			a_-(x)^{p-1}\kappa\,\F[\Psi_c](\rho)\le-\frac{c_-}2\,\kappa\,a_-(x)^{p-1}\rho^{\delta}\rho^{-sp}\Nn_c(\rho)^{p-1},
		\]
		since
		\[
			\frac{\varepsilon_{\rm eff}}{1+\varepsilon_{\rm eff}}\ge\frac12\varepsilon_{\rm eff}\ge\frac12A\rho^\delta\ge\frac12\rho^\delta.
		\]
		By \eqref{eq:tau}, \(\delta<\theta\). Moreover
		\begin{equation}\label{eq:expcount}
			(1-\delta)\theta_1-(p-1)\delta-\delta=\theta_1-\delta(\theta_1+p)>0,
		\end{equation}
		because \(\delta<\frac{\theta_1}{p+2}<\frac{\theta_1}{\theta_1+p}\) by \eqref{eq:tau2}. Hence, for \(d_*\) small, \((-\Delta_p)^s\tilde U_0(x)<0\), and \(\tilde U\) satisfies the viscosity inequality at \(x\). Since \(\tilde U\) is locally Lipschitz, (\hyperref[F2]{F2}) shows that \(\tilde U\) is a weak subsolution.

		\smallskip

		Finally, \(\tilde U\le(a_-)_+U\le(a_-)_+d^{\bs}\), and by  (\hyperref[W1]{W1}), \((a_-(z))_+\le(h(z)-\frac34\varepsilon)_+\le h(z)\) for \(z\in\partial\Omega\). Together with the continuity of \(a_-\) this gives the bound for the \(\limsup\). Near \(x_0\), \(a_->0\), \(U=d^{\bs}(1-Ad^\delta)\), and
		\[
			d^{-\bs}\tilde U=a_-(1-Ad^\delta)-K_2d^\delta\to a_-(x_0)=h(x_0)-\varepsilon.
		\]
	\end{proof}

	\begin{proof}[Proof of the first part of Theorem \ref{thm:exist}]
		If \(h\equiv0\), Theorem \ref{thm:rigidity}, applied to any solution \(w\) and to \(-w\), gives \(w\equiv0\), so \(u\equiv0\) is the only solution, and hence the maximal one. Let \(h\not\equiv0\), and for \(n\in\mathbb N\) let \(u_n\) be the solution given by Theorem \ref{thm:B} with datum \(h+\frac1n\).

		\medskip

		\noindent\emph{Monotonicity and limit.} Applying Proposition \ref{prop:compLarge} with the datum \(h+\frac1n\), whose minimum is positive, we get \(u_{n+1}\le u_n\), since \(\limsup d^{-\bs}u_{n+1}=h+\frac1{n+1}\le h+\frac1n\). Also \(0<u_n\le u_{(1)}\le CV\), where \(u_{(1)}\) denotes the solution with datum \(h+1\). Hence \(u_n\downarrow u\) in \(\Omega\), and, since \(CV\le C'd^{\bs}\) in \(\Omega\), the functions \(u_n\) are locally uniformly bounded and have uniformly bounded tails by Lemma \ref{lem:tail}. By (\hyperref[F4]{F4}), \(u\) is a locally H\"older continuous weak solution in \(\Omega\), \(u=0\) outside \(\Omega\), and \(0\le u\le u_n\).

		\medskip

		\noindent\emph{Upper bound for the trace.} For every \(x_0\in\partial\Omega\) and every \(n\),
		\[
			\limsup_{x\to x_0}d^{-\bs}u\le\lim_{x\to x_0}d^{-\bs}u_n=h(x_0)+\frac1n.
		\]
		Hence \(\limsup_{x\to x_0}d^{-\bs}u\le h(x_0)\).

		\medskip

		\noindent\emph{Lower bound for the trace.} If \(h(x_0)=0\), then \(\liminf_{x\to x_0}d^{-\bs}u\ge0=h(x_0)\), since \(u\ge0\). Let \(h(x_0)>0\), \(\varepsilon\in(0,\frac14h(x_0))\), which replaces the condition \(\varepsilon<\frac14h_-\) of Proposition \ref{prop:local}, and let \(\tilde U\) be given by Lemma \ref{lem:sublocal}. Since \(\limsup d^{-\bs}\tilde U\le h<h+\frac1n=\lim d^{-\bs}u_n\) at every boundary point, Proposition \ref{prop:compLarge}, with \(h+\frac1n\) as comparison function, gives \(\tilde U\le u_n\) for every \(n\), and therefore \(\tilde U\le u\). Notice that Proposition \ref{prop:compLarge} does not require equal traces. It only requires the upper trace of the subsolution and the lower trace of the supersolution to be separated by the comparison function. By the last statement of Lemma \ref{lem:sublocal}, \(\liminf_{x\to x_0}d^{-\bs}u\ge h(x_0)-\varepsilon\), and \(\varepsilon\) is arbitrary. So \(u\) solves \eqref{eq:mainproblem}.

		\medskip

		\noindent\emph{Maximality and positivity.} Let \(w\) be a solution of \eqref{eq:mainproblem}. Then \(\limsup d^{-\bs}w=h<h+\frac1n=\lim d^{-\bs}u_n\), and Proposition \ref{prop:compLarge} gives \(w\le u_n\) for every \(n\), hence \(w\le u\). Moreover \(-w\) is a subsolution with \(\limsup d^{-\bs}(-w)=-h\le0\), so \(w\ge0\) by Theorem \ref{thm:rigidity}. Finally, \(u\ge\tilde U\not\equiv0\) for some \(x_0\) with \(h(x_0)>0\), and 
		(\hyperref[F5]{F5}) gives \(u>0\) in \(\Omega\).
	\end{proof}

	As in the last step of the proof, Theorem \ref{thm:rigidity} shows that every solution with datum \(h\ge0\) is nonnegative, and (\hyperref[F5]{F5}) shows that it is positive if \(h\not\equiv0\). Hence the uniqueness question for \(h\ge0\) concerns only positive solutions below the maximal one. Since the limit in \eqref{eq:mainproblem} is automatically uniform, as shown at the end of the proof of Theorem \ref{thm:B}, Theorem \ref{thm:gradient} applies to the maximal solution and to any other solution. In particular, the two-sided gradient bounds hold near the boundary points where \(h>0\). 

	By oddness, the previous results also cover nonpositive data.

	\medskip

	\begin{remark}\label{rem:nonpositive}
		If \(\max h<0\), then \(-u_{-h}\) is the unique solution of \eqref{eq:mainproblem}, by Theorem \ref{thm:B}, and it is negative in \(\Omega\). If \(h\le0\), then \(-u\), where \(u\) is the maximal solution of Theorem \ref{thm:exist} with datum \(-h\), is the minimal solution with datum \(h\).
	\end{remark}

\subsection{Data that change sign}\label{sec:signchange}
	When \(h\) changes sign, the local subsolution near a point \(x_0\) with \(h(x_0)>0\) has to be negative where \(h<0\), so its weight has to cross zero. Near the zero set of the weight the term \(a\,d^{\bs}\) is no longer the leading one, and the profile \(t^{\bs}-\varepsilon t^\tau\) appears with every value of \(\varepsilon>0\). For one value of \(\varepsilon\) it has a critical point. This is where we need \(p>\frac2{2-s}\), so that Lemma \ref{lem:local}, and with it Proposition \ref{prop:dist}, hold without any lower bound on the gradient. Proposition \ref{prop:product} is used only under its original hypotheses, where the gradient is kept away from zero by the barrier itself.

	In this subsection \(M=\max|h|+1\), and in the construction preceding Proposition \ref{prop:local} we replace \(h^+\) by \(2\max|h|\) in the definition of \(L\). Then  (\hyperref[W1]{W1}),  (\hyperref[W3]{W3}) and  (\hyperref[W4]{W4}) hold, with the same proof, for any \(h\in C(\partial\Omega)\) and any \(\varepsilon\in(0,1)\), and \(|a_-|\le a^*\coloneqq M+L\,\diam(\Omega)\) in \(\Omega\).

	The construction below meets the profiles \(\lambda t_+^{\bs}-t_+^\tau\) with \(\lambda\) in a bounded interval. We first show that their operator is uniformly negative at \(t=1\).

	\medskip

	\begin{lema}\label{lem:caseB}
		Let \(p>\frac2{2-s}\) and \(\tau\in(\bs,0)\). There is \(c_B>0\), depending only on \(s\), \(p\) and \(\tau\), such that
		\begin{equation}\label{eq:caseB}
			\F\left[\lambda t_+^{\bs}-t_+^\tau\right](1)\le-c_B\qquad\text{for every }\lambda\in[-2,2].
		\end{equation}
	\end{lema}

	\begin{proof}
		\noindent\emph{The case \(\lambda\in(0,2]\).} By \eqref{eq:homog} and Lemma \ref{lem:fold}(b) with \(\varepsilon=\lambda^{-1}\),
		\[
			\F\left[\lambda t_+^{\bs}-t_+^\tau\right](1)=\lambda^{p-1}\F\left[t_+^{\bs}-\lambda^{-1}t_+^\tau\right](1)\le-c_-(1+\lambda)^{p-2}\le-\frac{c_-}3.
		\]
		The last inequality holds because \((1+\lambda)^{p-2}\ge1\) if \(p\ge2\), and \((1+\lambda)^{p-2}\ge3^{p-2}>\frac13\) if \(1<p<2\).
		Large values of \(\varepsilon\) appear only here, and here the profile may have a critical point at \(t=1\). This is why we need \(p>\frac2{2-s}\).

		\medskip

		\noindent\emph{The case \(\lambda\in[-2,0]\).} By oddness,
		\[
			-\F\left[\lambda t_+^{\bs}-t_+^\tau\right](1)=\Phi(\lambda)\coloneqq\F[\Psi_\lambda](1),\qquad \Psi_\lambda\coloneqq t_+^\tau+|\lambda|t_+^{\bs}.
		\]
		We have \(\Phi(0)=\Cs(\tau)/\kappa>0\) by Theorem \ref{thm:A}, since \(\tau\in(\bs,s)\), and \(\Phi(\lambda)>0\) for \(\lambda\neq0\) by Lemma \ref{lem:fold}(a). It remains to show that \(\Phi\) is continuous on \([-2,0]\), so that it has a positive minimum there.

		\smallskip

		Let \(a_\lambda(q)\coloneqq\Psi_\lambda(1)-\Psi_\lambda(q)\) and \(b_\lambda(q)\coloneqq\Psi_\lambda(1)-\Psi_\lambda(\frac1q)\). The second derivatives of \(\Psi_\lambda\) are bounded on \([\frac12,2]\) uniformly in \(\lambda\in[-2,0]\). Taylor's formula at \(q=1\) gives, for \(q\in[\frac12,1)\),
		\[
			|a_\lambda(q)|+|b_\lambda(q)|\le C(1-q),
			\qquad
			|a_\lambda(q)+b_\lambda(q)|\le C(1-q)^2,
		\]
		with \(C\) independent of \(\lambda\). Moreover \(\Psi_\lambda'\le\tau2^{\tau-1}<0\) on \([\frac12,2]\), so \(a_\lambda\) and \(-b_\lambda\) are negative and \(|a_\lambda|,|b_\lambda|\ge c(1-q)\), with \(c>0\) independent of \(\lambda\). Hence, by the mean value theorem,
		\[
			\left|J_p(a_\lambda)+q^{sp-1}J_p(b_\lambda)\right|
			\le\left|J_p(a_\lambda)-J_p(-b_\lambda)\right|+\left|1-q^{sp-1}\right||b_\lambda|^{p-1}
			\le C(1-q)^{p}.
		\]
		For \(q\in(0,\frac12)\), the bracket is bounded by \(C(1+q^{\bs(p-1)}+q^{sp-1})\), uniformly in \(\lambda\), as in the proof of Proposition \ref{prop:Cformula}. Therefore the integrand of \eqref{eq:foldid} for \(\Psi_\lambda\) is dominated on \((0,1)\) by
		\[
			C\left(1+q^{\bs(p-1)}+q^{sp-1}\right)\chi_{(0,\frac12)}(q)+C(1-q)^{p-1-sp}\chi_{[\frac12,1)}(q),
		\]
		which is integrable because \(\bs(p-1)>-1\) and \(p>sp\). The limit in \eqref{eq:foldid} is then an absolutely convergent integral, and dominated convergence shows that \(\Phi\) is continuous on \([-2,0]\).

		\smallskip

		Thus the conclusion is uniform in \(\lambda\in[-2,2]\). The condition \(p>\frac2{2-s}\) was used only for \(\lambda\in(0,2]\), where the profile may have a critical point at \(t=1\).
	\end{proof}

	The next lemma gives the local subsolutions for data that change sign.

	\medskip

	\begin{lema}\label{lem:subsign}
		Let \(p>\frac2{2-s}\), \(h\in C(\partial\Omega)\), \(x_0\in\partial\Omega\) and \(\varepsilon\in(0,1)\), and let
		\[
			\tilde U\coloneqq
			\begin{cases}
				a_-\,\zeta_{\bs}(d)-K_2\,\zeta_\tau(d) & \text{in }\Omega,\\
				0 & \text{in }\R^N\setminus\Omega,
			\end{cases}
			\qquad W_-\coloneqq\max\{\tilde U,-MV\}.
		\]
		There are \(d_*,K_2>0\), depending on \(\varepsilon,h,\Omega,N,s,p\) but not on \(x_0\), such that \(W_-\) is a weak subsolution in \(\Omega\), \(W_-\le(h\circ\proj-\frac\varepsilon2)d^{\bs}\) in \(\Omega_{r_\varepsilon}\), and \(\lim_{x\to x_0}d^{-\bs}\tilde U=h(x_0)-\varepsilon\).
	\end{lema}

	\begin{proof}
		We show that, for \(d_*\) small and \(K_2\ge\max\{1,a^*\}\), \((-\Delta_p)^s\tilde U(x)<0\) at every \(x\in\Omega_{d_*}\), with \(d_*\) independent of \(K_2\). Let \(\rho\coloneqq d(x)<d_*\le\min\{\rho_0,\eta\}\), so that \(\tilde U=a_-d^{\bs}-K_2d^\tau\) near \(x\). We distinguish two cases.

		\medskip

		\noindent\emph{Case 1.} \(|a_-(x)|\ge2K_2\rho^\delta\). If \(a_-(x)>0\), we apply Proposition \ref{prop:product} with \(a=a_-\), \(w_1=\zeta_{\bs}(d)\) and \(w_2=-K_2\zeta_\tau(d)\), so that \(c^1=(1,0)\), \(c^2=(0,-K_2)\) and \(\Psi_c=t^{\bs}-\frac{K_2}{a_-(x)}t^\tau\).

		\smallskip

		For  (\hyperref[V1]{V1}), \(a_-(x)>0\) and \(|a_-|\le a^*\) in \(\Omega\). The weight may vanish or be negative elsewhere, and Proposition \ref{prop:product} does not require more. For  (\hyperref[V2]{V2}), \(a_-\) is smooth and \(L\)-Lipschitz, with \(|D^2a_-|\le L/\eta\) by  (\hyperref[W3]{W3}), and \(\rho<d_*\le\eta\). For  (\hyperref[V3]{V3}), \(a_-(x)\ge2K_2\rho^\delta\) gives
		\[
			\Lambda\rho\le\frac L{2K_2}\rho^{1-\delta},\qquad \mu\le\frac{a^*}{2K_2}\rho^{-\delta},
		\]
		so \(\Lambda\rho\le c_*\) for \(d_*\) small, independently of \(K_2\ge1\). For  (\hyperref[V4]{V4}), \(\Nn_{c^1}\le\Nn_c\), and \(c\) has no constant term, so \(\varpi_0=1\). For  (\hyperref[V5]{V5}),
		\[
			\varepsilon_{\rm eff}\coloneqq\frac{K_2}{a_-(x)}\rho^\delta\le\frac12,
		\]
		so
		\[
			\rho|\Psi_c'(\rho)|\ge\frac{|\bs|}2\rho^{\bs}\ge\frac{|\bs|}3\Nn_c^\sharp(\rho),
		\]
		and the nondegeneracy holds with \(g_0=\frac{|\bs|}3\).

		\smallskip

		The error of Proposition \ref{prop:product}, divided by \(a_-(x)^{p-1}\rho^{-sp}\Nn_c(\rho)^{p-1}\), is at most
		\[
			C((a^*)^{p-1}L^{\theta_1}\rho^{(1-\delta)\theta_1-(p-1)\delta}+\rho^\theta),
		\]
		since \(K_2\ge1\). Lemma \ref{lem:fold}(b) gives
		\[
			\F[\Psi_{\hat c}](1)\le-\frac{c_-}2\varepsilon_{\rm eff}\le-\frac{c_-}2\rho^\delta,
		\]
		since \(K_2\ge a^*\ge a_-(x)\). As \(\theta>\delta\) and \eqref{eq:expcount} holds, we get \((-\Delta_p)^s\tilde U(x)<0\) if \(d_*\) is small. If \(a_-(x)<0\), we apply the same argument to \(-\tilde U=|a_-|d^{\bs}+K_2d^\tau\), with the weight \(-a_-\), and Lemma \ref{lem:fold}(a) instead of (b). Now all coefficients are positive, so the nondegeneracy holds with \(g_0=|\tau|\), and we take for both signs the constants of Proposition \ref{prop:product} corresponding to \(g_0=\min\{|\tau|,\frac{|\bs|}3\}\). This gives \((-\Delta_p)^s(-\tilde U)(x)>0\), and we conclude by oddness.

		\medskip

		\noindent\emph{Case 2.} \(|a_-(x)|<2K_2\rho^\delta\). Now the term \(K_2d^\tau\) is the leading one near \(x\). Let \(W\coloneqq a_-(x)\zeta_{\bs}(d)-K_2\zeta_\tau(d)\), with constant coefficients, and
		\[
			\Nn=|a_-(x)|\rho^{\bs}+K_2\rho^\tau\in[K_2\rho^\tau,3K_2\rho^\tau].
		\]
		Write \(\lambda\coloneqq a_-(x)\rho^{-\delta}/K_2\in(-2,2)\). The normalized profile of \(W\) at \(\rho\) is \((1+|\lambda|)^{-1}(\lambda t_+^{\bs}-t_+^\tau)\), and Lemma \ref{lem:caseB} gives \(\F[\lambda t_+^{\bs}-t_+^\tau](1)\le-c_B\). By the last statement of Proposition \ref{prop:dist}, which needs no nondegeneracy since \(p>\frac2{2-s}\), and by \eqref{eq:scaling},
		\[
			(-\Delta_p)^sW(x)\le\kappa\rho^{-sp}\Nn^{p-1}\left(-3^{1-p}c_B+C\rho^\theta\right).
		\]
		It remains to compare \(\tilde U\) with \(W\). We have \(\tilde U-W=\tilde e\coloneqq(a_--a_-(x))\zeta_{\bs}(d)\) in \(\Omega\), \(\tilde e=0\) outside, and \(|\tilde e(y)|\le\min\{L|x-y|,2a^*\}\,\zeta_{\bs}(d(y))\).

		\medskip

		\noindent\emph{Local part.} With \(y=x+\rho z\) and \(\hat e(z)=\tilde e(x+\rho z)/\Nn\) we have \(\hat e(0)=0\) and, since \(|D^2a_-|\le L/\eta\) and \(\rho\le\eta\), \(|\nabla\hat e|+|D^2\hat e|\le C\frac L{K_2}\rho^{1-\delta}\) on \(B_{1/2}\). By the last statement of Lemma \ref{lem:local}, which needs no lower bound on the gradients since \(p>\frac2{2-s}\), the contribution of \(B_{\rho/2}(x)\) to \((-\Delta_p)^s\tilde U(x)-(-\Delta_p)^sW(x)\) is at most \(C(L\rho^{1-\delta})^{\kappa_1'}\rho^{-sp}\Nn^{p-1}\).

		\medskip

		\noindent\emph{Far part.} By \eqref{eq:Jp}, with \(\kappa_0=\min\{1,p-1\}\),
		\[
			|J_p(\mathcal A+e)-J_p(\mathcal A)|\le C(|e|^{p-1}+|e|^{\kappa_0}|\mathcal A|^{p-1-\kappa_0}).
		\]
		Here \(\mathcal A=W(x)-W(y)\) and \(e=\tilde e(y)\). With \(y=x+\rho z\) and \(\hat d(z)=d(y)/\rho\), we have \(|\mathcal A|\le C\Nn\max\{1,\hat d^{\bs}\}\), because \(\hat d^\tau\le\max\{1,\hat d^{\bs}\}\), and, since \(\zeta_{\bs}(d)\le Cd^{\bs}\) in \(\Omega\), \(|e|\le C\Nn\,t(z)\max\{1,\hat d^{\bs}\}\), where \(t(z)=\min\{L\rho|z|,2a^*\}\rho^{-\delta}/K_2\). Hence the contribution of \(\R^N\setminus B_{\rho/2}(x)\) is at most
		\[
			C\rho^{-sp}\Nn^{p-1}\int_{|z|\ge1/2}\left(t^{p-1}+t^{\kappa_0}\right)\max\{1,\hat d^{\bs(p-1)}\}\frac{dz}{|z|^{N+sp}} .
		\]
		As in the proof of Proposition \ref{prop:product}, a dyadic decomposition bounds the integral by \(C\sum_{j\ge0}(t_j^{p-1}+t_j^{\kappa_0})2^{-jsp}\), with \(t_j=\min\{L\rho2^j,2a^*\}\rho^{-\delta}/K_2\). Let \(\alpha\in\{\kappa_0,p-1\}\), and let \(J\ge0\) be the integer with \(2^J\le\frac{2a^*}{L\rho}<2^{J+1}\), which exists for \(\rho\) small. For \(j\le J\) the Lipschitz bound is active and, since \(K_2\ge1\), \(t_j\le L\rho^{1-\delta}2^j\). For \(j>J\) the bound saturates and \(t_j\le2a^*\rho^{-\delta}\). Hence
		\[
			\sum_{j\le J}t_j^\alpha2^{-jsp}\le(L\rho^{1-\delta})^\alpha\sum_{j\le J}2^{j(\alpha-sp)}
			\le C(L\rho^{1-\delta})^\alpha\left(1+J+2^{J(\alpha-sp)_+}\right),
		\]
		and
		\[
			\sum_{j>J}t_j^\alpha2^{-jsp}\le(2a^*)^\alpha\rho^{-\alpha\delta}\sum_{j>J}2^{-jsp}\le C(a^*)^\alpha\rho^{-\alpha\delta}\left(\frac{L\rho}{a^*}\right)^{sp}.
		\]
		If \(\alpha>sp\), then \((L\rho^{1-\delta})^\alpha2^{J(\alpha-sp)}\le C(a^*)^{\alpha-sp}\rho^{-\alpha\delta}(L\rho)^{sp}\), which is of the same form as the second sum. Since \(J\le C(1+|\log\rho|)\), we obtain
		\[
			\sum_jt_j^\alpha2^{-jsp}\le C\left((L\rho^{1-\delta})^\alpha+(a^*)^\alpha\rho^{-\alpha\delta}\left(\frac{L\rho}{a^*}\right)^{sp}\right)(1+|\log\rho|)\le C\rho^{\theta_2},
		\]
		where we used \(\kappa_0\le\alpha\le p-1\) and
		\[
			\theta_2\coloneqq\frac12\min\{\kappa_0(1-\delta),\,sp-(p-1)\delta\}.
		\]
		The exponent \(\theta_2\) is positive because \(\delta<\frac{\theta_1}{p+2}\le\frac{sp}{2(p+2)}\) by \eqref{eq:tau2}, and \(C\) depends on \(L\) and \(a^*\) but not on \(K_2\ge1\).

		\smallskip

		All the constants of Case 2 are independent of \(K_2\ge1\). Indeed \(K_2\) enters only through the normalization \(\Nn\ge K_2\rho^\tau\) and through factors \(1/K_2\le1\) in \(\hat e\) and in \(t_j\).

		\smallskip

		Unlike Case 1, these errors only need to tend to zero, because after normalization the main term is bounded away from zero by \(3^{1-p}c_B\). They do not need to be small compared with \(\rho^\delta\). Collecting,
		\[
			(-\Delta_p)^s\tilde U(x)\le\kappa\rho^{-sp}\Nn^{p-1}(-3^{1-p}c_B+C\rho^{\theta}+C\rho^{\kappa_1'(1-\delta)}+C\rho^{\theta_2})<0
		\]
		if \(d_*\) is small.

		\medskip

		\noindent\emph{Choice of \(K_2\) and conclusion.} Fix \(d_*\) as above. Since \(d_*\) does not depend on \(K_2\ge\max\{1,a^*\}\), we can then choose \(K_2\ge\max\{1,a^*\}\) so large that \(\tilde U\le-MV\) on \(\{d\ge d_*\}\). This is possible because \(\inf\zeta_\tau>0\) and \(|a_-|\zeta_{\bs}(d)\) and \(V\) are bounded there. Then \(W_-=-MV\) on \(\{d\ge d_*\}\), and \(-MV\) is a pointwise strict subsolution in \(\Omega\) by Proposition \ref{prop:super} and oddness. Let \(x\in\Omega\). If \(W_-(x)=\tilde U(x)>-MV(x)\), then \(x\in\Omega_{d_*}\), and the branch \(\tilde U\) is \(C^2\) near \(x\) with \((-\Delta_p)^s\tilde U(x)<0\). Otherwise \(W_-(x)=-MV(x)\), and this includes the tie points. There we use the branch \(-MV\), which satisfies the strict inequality at every point of \(\Omega\). Both branches are \(C^2\) in \(\Omega\), and (\hyperref[F6]{F6}) shows that \(W_-\) is a weak subsolution. Finally, in \(\Omega_{r_\varepsilon}\),  (\hyperref[W1]{W1}) and  (\hyperref[W4]{W4}) give \(a_-\le h\circ\proj-\frac\varepsilon2\), hence
		\[
			\tilde U\le a_-d^{\bs}\le(h\circ\proj-\frac\varepsilon2)d^{\bs},
		\]
		and \(-MV\le-Md^{\bs}\le(h\circ\proj-\frac\varepsilon2)d^{\bs}\). Near \(x_0\), \(d^{-\bs}\tilde U=a_--K_2d^\delta\to h(x_0)-\varepsilon\).
	\end{proof}

	We can now prove the second part of Theorem \ref{thm:exist}. Recall that the condition \(p>\frac2{2-s}\) holds, in particular, for every \(p\ge2\).

	\begin{proof}[Proof of the second part of Theorem \ref{thm:exist}]
		We repeat the proof of Theorem \ref{thm:B}, with two changes. The global bounds are \(-MV\le u_k\le MV\), since \(|g_k|\le Md^{\bs}\le MV\) on \(\Omega\setminus D_k\). As local barriers at \(x_0\) we use \(W_-\) from Lemma \ref{lem:subsign} and \(W_+\coloneqq-W_-[-h]\), the function obtained from Lemma \ref{lem:subsign} with datum \(-h\). By oddness \(W_+\) is a weak supersolution, \(W_+\ge(h\circ\proj+\frac\varepsilon2)d^{\bs}\) in \(\Omega_{r_\varepsilon}\), and 
		\(\limsup\limits_{x\to x_0}d^{-\bs}W_+\le h(x_0)+\varepsilon\). The rest of the proof is the same, except that we only claim convergence of a subsequence. The limit satisfies \(|u|\le(\max|h|+1)V\), and the boundary limit is uniform.
	\end{proof}

	For \(p\le\frac2{2-s}\) the same construction works as long as the profile in Case 2 has no critical point, that is, away from the set where \(a_-(x)\rho^{-\delta}/K_2=|\tau|/|\bs|\). We do not know how to handle this set in the singular range. Thus the restriction \(p>\frac2{2-s}\) in Theorem \ref{thm:exist} is a limitation of the method, not a nonexistence threshold.

%=====================================================================
\section{Gradient asymptotics}\label{sec:grad}

	The gradient estimate of \cite[Theorem 1.2]{DQTH} rests on interior \(C^{1,\alpha}\) regularity, which for Bellman--Isaacs operators is provided by Kriventsov \cite{K}. For \((-\Delta_p)^s\) such estimates are much less understood, and this is why we work under (\hyperref[ass:H]{H}). By \cite[Theorem 1.1]{GJS}, this hypothesis holds for \(2\le p<\frac2{1-s}\). Outside this range only weaker results are available. For \(1<p\le2\), the gradient of a solution belongs to \(L^q_{loc}\) for every \(q\ge p\), see \cite{BDLMS}, and hence solutions are H\"older continuous of every order less than \(1\). For \(p\ge2\), they are H\"older continuous of every order less than \(\min\{1,\frac{sp}{p-1}\}\), see \cite{BLS}. Biswas and Topp proved that solutions are locally Lipschitz when \(p<\frac1{1-s}\), see \cite{BT}.

	We now prove Theorem \ref{thm:gradient}. The solutions of Theorems \ref{thm:B} and \ref{thm:exist} satisfy its hypotheses, since their boundary limit is uniform.

	\begin{proof}[Proof of Theorem \ref{thm:gradient}]
		By hypothesis and the local H\"older continuity of weak solutions \cite{DKP16}, \(|u|\le C_0d^{\bs}\) in \(\Omega\). Applying (\hyperref[ass:H]{H}) after a translation and a dilation on every ball \(B_{2r}(x)\subset\subset\Omega\), where \(u\) is bounded and has finite tail since \(u\in\Lt\), we obtain \(u\in C^1(\Omega)\).

		\medskip

		\noindent\emph{The upper bound.} Fix \(x\) with \(\rho=d(x)<\rho_0\) and let \(v(z)\coloneqq\rho^{-\bs}u(x+\frac\rho4z)\). By \eqref{eq:homog}, \(v\) is a weak solution in \(B_2\). Since \(d\ge\rho/2\) on \(B_{\rho/2}(x)\), \(\|v\|_{L^\infty(B_2)}\le C_02^{-\bs}\). For the tail, the change of variables \(y=x+\frac\rho4z\) and Lemma \ref{lem:tail} with \(r=\rho/2\) give
		\[
			\Tail(v;0,2)^{p-1}
			=2^{sp}\left(\frac\rho4\right)^{sp}\rho^{-\bs(p-1)}\int_{\R^N\setminus B_{\rho/2}(x)}\frac{|u(y)|^{p-1}}{|x-y|^{N+sp}}\,dy
			\le CC_0^{p-1}.
		\]
		By (\hyperref[ass:H]{H}), \(|\nabla u(x)|=4\rho^{\bs-1}|\nabla v(0)|\le C\rho^{\bs-1}\).

		\medskip

		\noindent\emph{The asymptotic formula.} Suppose it fails. Then, passing to a subsequence and using the compactness of \(\partial\Omega\), there are \(\varepsilon_0>0\) and \(x_k\) with \(\rho_k=d(x_k)\to0\), \(y_k=\proj(x_k)\to x_0\in\partial\Omega\) and
		\[
			\left|\rho_k^{1-\bs}\nabla u(x_k)-\bs h(y_k)\nu(y_k)\right|\ge\varepsilon_0 .
		\]
		Let \(\mathcal{R}_k\) be rotations with \(\mathcal{R}_ke_N=\nu(y_k)\) and
		\[
			v_k(z)\coloneqq\rho_k^{-\bs}u(y_k+\rho_k\mathcal{R}_kz),
		\]
		so that \(z=e_N\) corresponds to \(x_k\).

		\medskip

		\noindent\emph{Identification of the limit.} Let \(K\subset\{z_N>0\}\) be compact, and for \(z\in K\) 
		put \(y\coloneqq y_k+\rho_k\mathcal{R}_kz\). Since \(\partial\Omega\) is \(C^2\) and \(\mathcal{R}_ke_N=\nu(y_k)\), we have \(d(y)=\rho_kz_N+O(\rho_k^2)\) uniformly for \(z\in K\). Hence \(d(y)/\rho_k\to z_N\) and \(d(y)\to0\) uniformly on \(K\). Moreover \(|\proj(y)-y_k|\le|y-y_k|+d(y)\le C\rho_k\), so \(\proj(y)\to x_0\) uniformly on \(K\). Since \(d^{-\bs}u-h\circ\proj\to0\) as \(d\to0\) and \(h\) is uniformly continuous, we obtain
		\[
			v_k(z)=\left(\frac{d(y)}{\rho_k}\right)^{\bs}\,d(y)^{-\bs}u(y)\ \longrightarrow\ h(x_0)\,z_N^{\bs}
		\]
		uniformly on \(K\).

		\medskip
		\noindent\emph{Conclusion.} As in the proof of the upper bound, the \(v_k\) have uniformly bounded sup norm on \(B_{1/4}(e_N)\), 
		and Lemma \ref{lem:tail} applied at \(x_k\) with \(r=\rho_k/4\) gives uniformly bounded tails. Let \(w_k(\xi)\coloneqq v_k(e_N+\frac\xi8)\). By \eqref{eq:homog}, 
		\(w_k\) is a weak solution in \(B_2\), and the change of variables \(z=e_N+\frac\xi8\) gives
		\[
			\|w_k\|_{L^\infty(B_2)}=\|v_k\|_{L^\infty(B_{1/4}(e_N))},\qquad\Tail(w_k;0,2)=\Tail\left(v_k;e_N,\tfrac14\right).
		\]
		By (\hyperref[ass:H]{H}), the \(w_k\) are bounded in \(C^{1,\alpha}(B_1)\), that is, the \(v_k\) are bounded in \(C^{1,\alpha}(B_{1/8}(e_N))\), and 
		therefore
		\[
			\nabla v_k(e_N)\to\nabla\left(h(x_0)z_N^{\bs}\right)(e_N)=\bs h(x_0)e_N .
		\]
		But \(\nabla v_k(e_N)=\rho_k^{1-\bs}\mathcal{R}_k^{T}\nabla u(x_k)\), so
		\[
			\rho_k^{1-\bs}\nabla u(x_k)\to\bs h(x_0)\nu(x_0).
		\]
		Since \(\bs h(y_k)\nu(y_k)\to\bs h(x_0)\nu(x_0)\), this contradicts the choice of \(x_k\).

		\medskip

		\noindent\emph{The lower bound.} If \(h(x_0)\neq0\), the continuity of \(h\) and the asymptotic formula give
		\[
			|\nabla u|\ge\tfrac12|\bs|\,|h(x_0)|\,d^{\bs-1}\qquad\text{in }\Omega\cap B_r(x_0)
		\]
		for \(r\) small. If \(\min|h|>0\), the same argument with \(\min|h|\) in place of \(|h(x_0)|\) gives the bound in \(\Omega_r\).
	\end{proof}

	We end this section with two comments on Theorem \ref{thm:gradient}.

	\medskip

	\begin{remark}\label{rem:holder}
		The first one concerns the lower bound, and the second one the case where (\hyperref[ass:H]{H}) is not available.
		\begin{enumerate}[label=\textup{(\arabic*)}]
			\item No Liouville theorem in the half space is needed for the lower bound, in contrast with \cite{DQTH}: the blow-up limit is identified by the boundary condition and is the explicit function \(h(x_0)(x_N)_+^{\bs}\). Since \(\bs<0\), for \(h>0\) the gradient points towards \(\partial\Omega\).
			\item Without (\hyperref[ass:H]{H}), the same rescaling and the interior H\"older estimates of \cite{DKP16,BLS} or \cite{BDLMS} give
			\[
				[u]_{C^\sigma(B_{d(x)/4}(x))}\le C\,d(x)^{\bs-\sigma}
			\]
			for the corresponding range of \(\sigma\), together with the local uniform convergence of the blow-ups to \(h(x_0)(x_N)_+^{\bs}\). Any interior \(C^{1,\alpha}\) estimate of the form (\hyperref[ass:H]{H}) in a larger range of \((s,p)\) extends Theorem \ref{thm:gradient} verbatim. The upper bound uses only an interior Lipschitz bound with tail for the rescaled functions. If the estimates of \cite{BT} hold in this form, the upper bound becomes unconditional for \(p<\frac1{1-s}\). For \(p<2\), \(C^{1,\alpha}\) estimates for globally bounded solutions are announced in the recent preprint \cite{Zh}, but they are not yet of the form (\hyperref[ass:H]{H}), since our rescaled functions are only bounded in a ball and have a nonzero tail.
		\end{enumerate}
	\end{remark}

%=====================================================================
\section{Further remarks and open problems}\label{sec:final}

	We close with some comments on the results and with the questions that we could not answer.

	\medskip

	\emph{The linear case.} For \(p=2\) our results give a proof by barriers, without Green functions or Martin kernels, of existence for every \(h\in C(\partial\Omega)\), since \(2>\frac2{2-s}\), and of uniqueness for every \(h\), by the remark after Theorem \ref{thm:exist}. These conclusions are contained in \cite{DQTH}, which treats Bellman--Isaacs operators, and the theory of \cite{aba,grubb} is much more general, since it covers measure data, sources, exterior data and sharp regularity. What our approach adds is that no step uses linearity.

	\medskip

	\emph{Uniqueness.} This is the main open problem. When \(h\ge0\) vanishes somewhere, Theorem \ref{thm:exist} gives a maximal solution, and every other solution lies between \(0\) and it. The comparison of Proposition \ref{prop:compLarge} works near the points where \(h>0\), so the difficulty is concentrated near the relative boundary of \(\{h>0\}\) in \(\partial\Omega\). When \(h\) changes sign, \(u-\lambda v\) behaves like \((1-\lambda)h\,d^{\bs}\), which has different signs on different parts of \(\partial\Omega\). A comparison principle that orders two large solutions differently near different parts of the boundary, for instance a boundary Harnack principle for large solutions, would settle both cases.

	\medskip

	\emph{The singular range.} Existence for sign-changing data when \(p\le\frac2{2-s}\) is open. In our construction the only obstruction is the critical point of the profile \(\lambda t_+^{\bs}-t_+^\tau\) in Lemma \ref{lem:caseB}, as explained at the end of Section \ref{sec:exist}. A version of Lemma \ref{lem:local} at critical points in this range, for instance with the restricted class of test functions of \cite{KKL}, might remove it.

	\medskip

	\emph{Classification and singular data.} For \(p=2\), positive \(s\)-harmonic functions that vanish outside \(\Omega\) are represented through the Martin kernel, and some of them blow up faster than \(d^{s-1}\) at a single boundary point. For \(p\neq2\) a natural candidate for such a solution is, in the half space, the solution of \cite{BQcone} which is singular at the vertex. We do not know whether every positive solution with \(u\le Cd^{\bs}\) has a continuous trace, nor which traces beyond continuous functions can be prescribed.

	\medskip

	\emph{Regularity and finer asymptotics.} Theorem \ref{thm:gradient} is conditional on (\hyperref[ass:H]{H}), which is known for \(2\le p<\frac2{1-s}\). Any interior \(C^{1,\alpha}\) estimate with tail in a larger range extends it, see Remark \ref{rem:holder}. For constant data Theorem \ref{thm:B} gives the rate \(d^{\delta}\) for every \(\delta<\delta_0\), but \(\delta_0\) is not optimal, and the next term in the expansion of \(u\) beyond \(h\,d^{\bs}\) is unknown.

	\medskip

	\emph{Other operators.} The method uses only a half-line function with a negative root, the folding identity and expansions near the boundary, and this suggests a possible extension to anisotropic kernels. Operators like \((-\Delta_p)^s+(-\Delta_q)^t\) are less clear, because the sum destroys homogeneity and a new balance between the two scales would be needed. Nonhomogeneous problems would require Lemma \ref{lem:fold} for exponents \(b\in(0,s)\), which we do not know, see Remark \ref{rem:sharp}.

	\emph{The exponent \(\bs\).} Beyond the comparison with \(-\frac1p\) in Theorem \ref{thm:A}, little is known about the qualitative behaviour of \(\bs\). By Remark \ref{rem:gamma} it is not monotone in \(p\), and the set \(\{\bs=s-1\}\) contains points with \(p\neq2\). Its structure, and the monotonicity of \(\bs\) in \(s\), remain open.

\section*{Acknowledgments}
	L.\,M. Del Pezzo was partially supported by ANII (Agencia Nacional de Investigaci\'on e Innovaci\'on, Uruguay) grant FCE\_3\_2024\_1\_181302.

	A. Quaas was partially supported by FONDECYT grant 1231585.

	Both authors were partially supported by grant PID2023-148028NB-I00, funded by \\
	MICIU/AEI/10.13039/501100011033 and by ERDF/EU.

\end{document}